\documentclass[11pt,letterpaper]{amsart}

\usepackage[tmargin=3cm,lmargin=3cm,rmargin=3cm,bmargin=3cm,headheight=1cm,footskip=1.5cm]{geometry}

\usepackage{graphicx} %
\usepackage{amssymb}

\usepackage[colorlinks=true, pdfstartview=FitV, urlcolor=blue, citecolor=red, linkcolor=blue, unicode, backref=page]{hyperref}

\usepackage{tikz}
\usepackage{float}
\usepackage{mathtools}
\usepackage{algorithm}
\usepackage{algpseudocode}
\usetikzlibrary{arrows.meta}
\usepackage{xcolor}
\usepackage{csquotes}

\usepackage{amsthm}
\usepackage{cleveref}
\usepackage{aliascnt}
\usepackage{todonotes}

\newtheorem{theorem}{Theorem}[section]
\crefname{theorem}{theorem}{theorems}
\Crefname{theorem}{Theorem}{Theorems}

\numberwithin{equation}{section}

\newcommand{\newsharedtheorem}[4]{%
  \newaliascnt{#1}{theorem}%
  \newtheorem{#1}[#1]{#2}%
  \aliascntresetthe{#1}%
  \crefname{#1}{#1}{#3}%
  \Crefname{#1}{#2}{#4}%
}

\newsharedtheorem{assumption}{Assumption}{assumptions}{Assumptions}
\newsharedtheorem{conjecture}{Conjecture}{conjectures}{Conjectures}
\newsharedtheorem{definition}{Definition}{definitions}{Definitions}
\newsharedtheorem{proposition}{Proposition}{propositions}{Propositions}
\newsharedtheorem{lemma}{Lemma}{lemmas}{Lemmas}
\newsharedtheorem{corollary}{Corollary}{corollaries}{Corollaries}
\newsharedtheorem{example}{Example}{examples}{Examples}
\newsharedtheorem{remark}{Remark}{remarks}{Remarks}

\DeclareMathAlphabet{\mathpzc}{OT1}{pzc}{m}{it}

\newcommand{\NE}{\mathsf{NE}}
\newcommand{\NW}{\mathsf{NW}}
\newcommand{\SE}{\mathsf{SE}}
\newcommand{\SW}{\mathsf{SW}}

\newcommand{\south}{\mathsf{s}}
\newcommand{\west}{\mathsf{w}}
\newcommand{\north}{\mathsf{n}}
\newcommand{\east}{\mathsf{e}}

\newcommand{\sfp}{\mathsf{p}}
\newcommand{\sfP}{\mathsf{P}}
\newcommand{\sfC}{\mathsf{C}}
\newcommand{\sfA}{\mathsf{A}}
\newcommand{\sfB}{\mathsf{B}}
\newcommand{\sfR}{\mathsf{R}}
\newcommand{\sff}{\mathsf{f}}
\newcommand{\sfg}{\mathsf{g}}

\newcommand{\pzca}{\mathpzc{a}}
\newcommand{\pzcb}{\mathpzc{b}}
\newcommand{\pzcc}{\mathpzc{c}}
\newcommand{\pzcq}{\mathpzc{q}}

\newcommand{\wt}{\mathrm{wt}}

\newcommand{\diff}{\mathrm{d}}

\usepackage[most]{tcolorbox}

\newtcolorbox{aideclaration}{
    colback=gray!5,
    colframe=gray!50,
    boxrule=0.5pt,
    arc=0pt,
    left=8pt,
    right=8pt,
    top=6pt,
    bottom=6pt,
    before skip=10pt,
    after skip=10pt,
    fontupper=\small
}

\title[Arctic Curves of the DWBC 6VM via the Tangent Method]{Arctic Curves of the Six-Vertex Model with Domain-Wall Boundary Conditions via the Tangent Method}

\author{Matteo Mucciconi}
\address[M.~Mucciconi]{ 
 Department of Mathematics, National University of Singapore,
 S17, 10 Lower Kent Ridge Road, 119076, Singapore.}
\email{matteomucciconi@gmail.com}

\author{Arya Vijay}

\address[A.~Vijay]{ 
 Department of Mathematics, National University of Singapore,
 S17, 10 Lower Kent Ridge Road, 119076, Singapore.}

\email{aryabvijay@gmail.com}

\begin{document}

\maketitle

\begin{abstract}
    We prove the arctic curve phenomenon for the six-vertex model with domain-wall boundary conditions and Boltzmann weights satisfying $\pzca, \pzcb\le \pzcc$. Extending Aggarwal's rigorous implementation at the ice point ($\pzca=\pzcb=\pzcc$), we establish the tangent method of Colomo and Sportiello recovering the curves first predicted by Colomo, Pronko and Zinn-Justin. Our proof combines monotonicity properties of the six-vertex Gibbs measure and asymptotic analysis of the one-point boundary correlation function.
\end{abstract}

\bigskip

\begin{aideclaration}
\textbf{Declaration of AI use.}
    The main mathematical ideas and the proof strategy presented in this paper were developed independently by the authors. ChatGPT was subsequently used during the preparation and revision of the manuscript, including to improve the exposition, produce figures, check mathematical arguments and assist with small technical corrections.
\end{aideclaration}

\setcounter{tocdepth}{1}
\tableofcontents

\begin{figure}
    \centering
    \fbox{\includegraphics[width=0.45\linewidth]{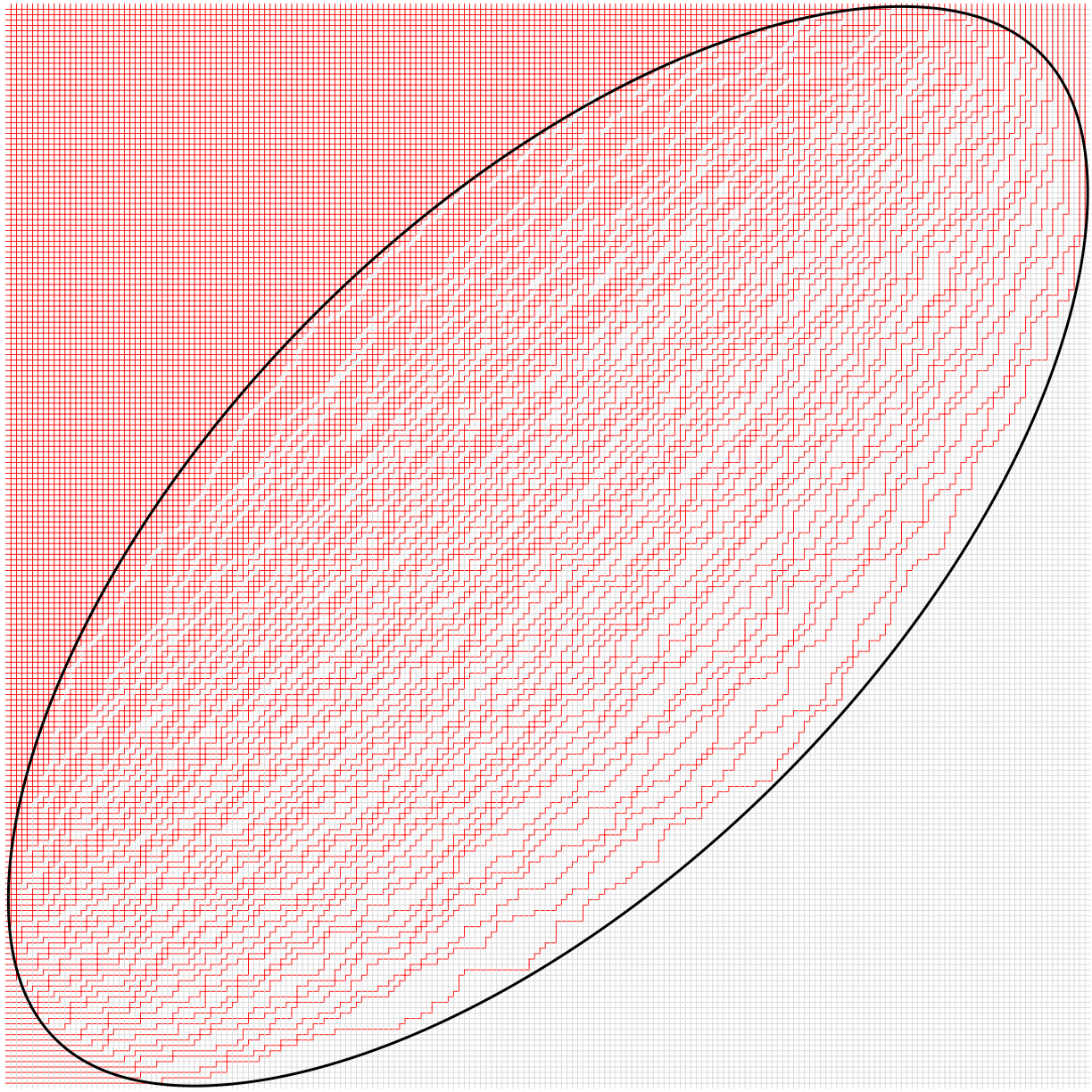}}
    \fbox{\includegraphics[width=0.45\linewidth]{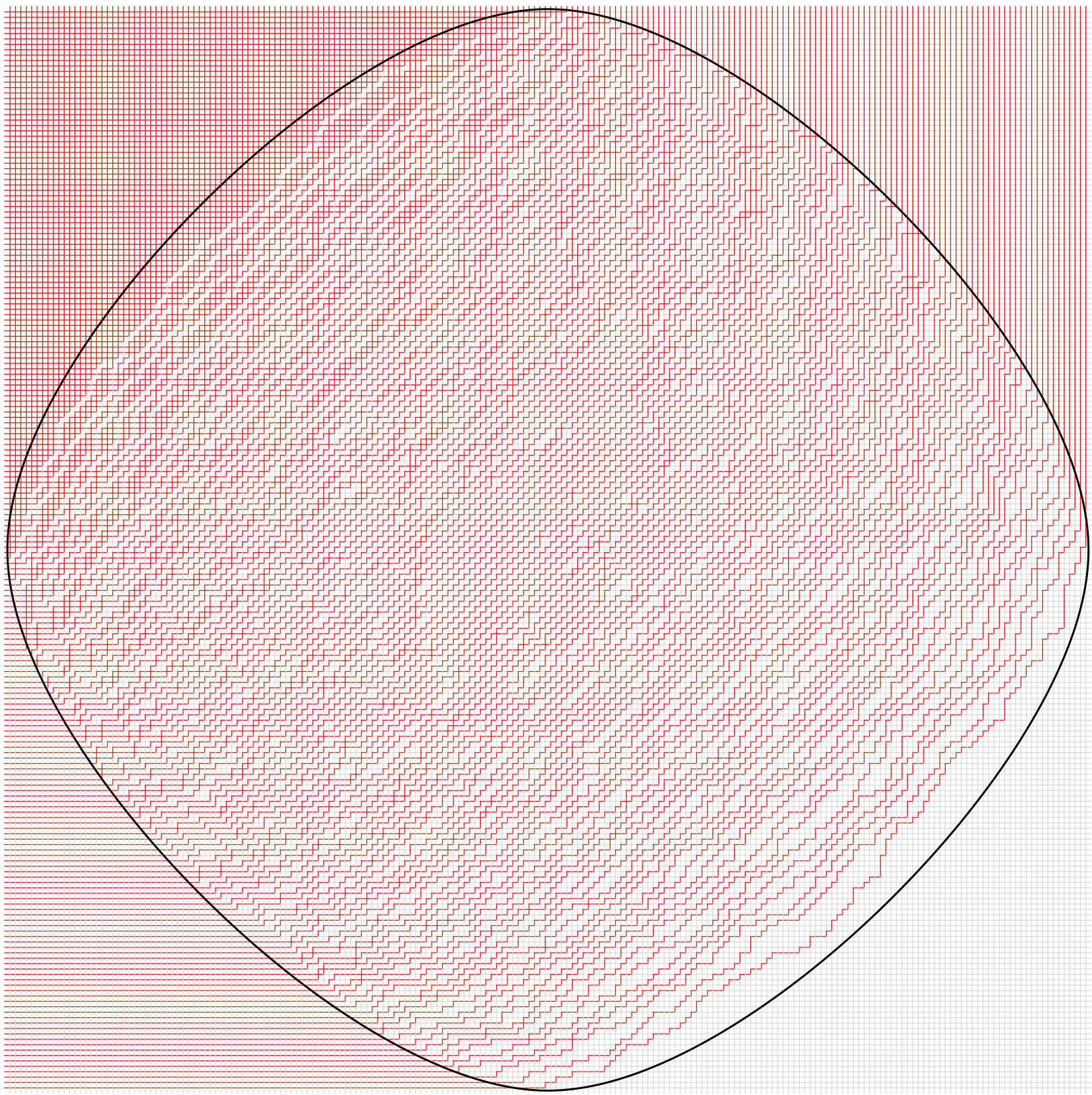}}
    \caption{Two samples of the six vertex model with domain wall boundary conditions on an $N$ by $N$ lattice with $N=200$. In the left panel, Boltzmann weights are $\pzca=1,\pzcb=\frac{1}{2},\pzcc=1$. In the right panel, Boltzmann weights are $\pzca=1,\pzcb=1,\pzcc=3$. The overlaid black curves are the arctic curves, given in \Cref{def:arctic_curve}.}
    \label{fig:examples_arctic_boundaries}
\end{figure}

\section{Introduction}

\subsection{Background}

\begin{figure}[h]
    \centering
    \includegraphics[width=.95\linewidth]{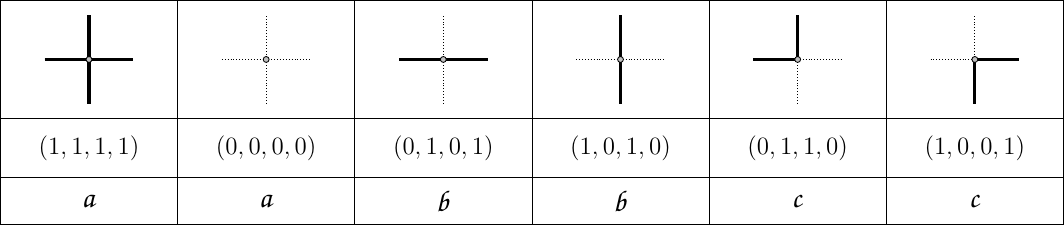}
    \caption{Boltzmann weights of the six vertex configurations.}
    \label{fig:vertex_weghts}
\end{figure}

\begin{figure}
    \centering
    \includegraphics[width=0.75\linewidth]{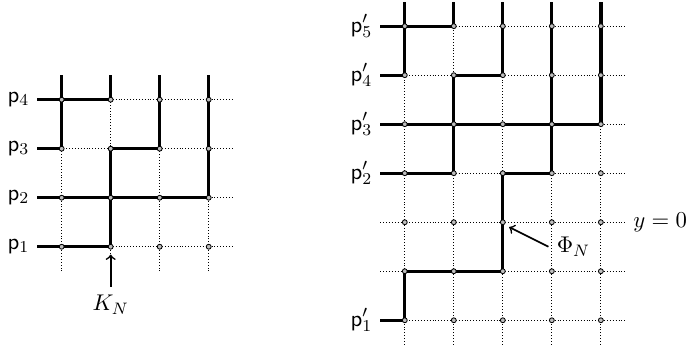}
    \caption{In the left panel a six-vertex model configuration on $\Lambda_N$ with domain wall boundary conditions. In the right panel a six-vertex model configuration on $\Lambda_{N,L}$ with augmented domain wall boundary conditions. Here $N=4,L=2$.}
    \label{fig:dwbc_and_augdwbc}
\end{figure}

The six vertex model is one of the classical exactly solvable models in two-dimensional statistical mechanics. It appears in literature for the first time in 1935, in a work of Pauling \cite{pauling1935structure} on the residual entropy of ice. Since then several equivalent formulations have been proposed. We view the six vertex model on a rectangular lattice $\sfR \subset \mathbb{Z}^2$ as an ensemble $(\sfp_1,\dots,\sfp_N)$ of up-right directed paths which may touch, but cannot cross or share edges and which originate on the south-west boundary of $\sfR$ and terminate on its north-east boundary; see \Cref{fig:dwbc_and_augdwbc}. Since as many paths enter a vertex as leave it, there are six possible arrangements of edge occupations around a vertex of $\sfR$ and to each of these configurations we assign a Boltzmann weight as shown in \Cref{fig:vertex_weghts}. Then, the probability of a path ensemble $\sfP=(\sfp_1,\dots,\sfp_N)$ is given by
\[
    \mathbb{P}_\sfR[\sfP] \propto \mathrm{wt}(\sfP),
\]
where $\mathrm{wt}(\sfP)$ is the product of Boltzmann vertex weights of configurations at all vertices of $\sfR$. 
In Pauling's ice model the six vertex configurations encode the possible arrangements of hydrogen atoms along bonds between neighbouring oxygen atoms and the Boltzmann weights are $\pzca=\pzcb=\pzcc=1$. In a square lattice this model is commonly called ``square ice'' and its residual entropy was first computed in Lieb's famous paper \cite{Lieb1967SixVertex}. The study of unequal weights $\pzca, \pzcb, \pzcc$ was initiated later in the work of Slater \cite{Slater1941} on ferroelectricity and Rys \cite{Rys1963} on antiferroelectricity. It is known that the phase of the six-vertex model is governed by the \emph{anisotropy parameter} 
\begin{equation}
    \Delta = \frac{\pzca^2 + \pzcb^2 - \pzcc^2}{2 \pzca \pzcb}.
\end{equation}
The model is \emph{ferroelectric} for $\Delta>1$, \emph{antiferroelectric} for $\Delta<-1$ and \emph{disordered} when $-1<\Delta<1$. The six-vertex model is also intimately related to the theory of the XXZ spin chain, whose Hamiltonian can be obtained as a special limit of the six-vertex row transfer matrix. For an introduction to the six-vertex model we refer the reader to the classical book by Baxter \cite{baxter2007exactly} and to the recent book by Gorin, Ferrari and Borodin \cite{GorinFerrariBorodin2026}.

\medskip

In this paper we consider the six vertex model on the $N \times N$ square lattice $\Lambda_N = [\![1,N]\!]^2$ and with \emph{domain-wall boundary conditions}, which were first considered by Korepin in 1982 \cite{Korepin1982Norms}. This means that in $\Lambda_N$ there are $N$ up-right paths originating at the west boundary of $\Lambda_N$ and terminating at the north boundary. No path enters or exits the lattice from south or east; see \Cref{fig:dwbc_and_augdwbc}, left panel. We denote the corresponding Gibbs measure by $\mathbb{P}_N^{\mathrm{DW}}$ and adopt the convention that paths $\sfp_1,\dots, \sfp_N$ are enumerated from south-east to north-west. The two samples of \Cref{fig:examples_arctic_boundaries} show that, when the size of the lattice gets large, the up-right paths of a domain-wall boundary conditions six-vertex model acquire nontrivial limit shapes. Numerical evidence of this phenomenon goes back at least to the work by Eloranta \cite{Eloranta1999} for the ice model and by Sylju{\aa}sen and Zvonarev \cite{SyljuasenZvonarev2004} for more general choices of weights. Simulations by Allison and Reshetikhin \cite{allison2005numerical} showed that the antiferroelectric model develops also an ordered phase inside the liquid region; this is visible from \Cref{fig:examples_arctic_boundaries}, right panel. In this paper we will only discuss the outer arctic curve, separating the liquid region from the outer frozen regions.

For the choice of parameters $\Delta=0$, the \emph{free fermion} six vertex model can be sampled through projection of a suitably weighted random domino tilings of the Aztec diamond; see \cite{FerrariSpohn2006}. For $\pzca = \pzcb$ the domino tiling is uniform and in this case Jockusch, Propp and Shor proved, in their celebrated paper \cite{jockusch1998random}, that the boundary between the liquid and the frozen region is a circle. For $\pzca \neq \pzcb$ the arctic curve turns out to be an ellipse; see \cite{cohn-elki-prop-96,ColomoPronkoCircle}.

A decisive step towards the understanding of the geometry of the arctic curve was made by Colomo and Pronko \cite{ColomoPronkoEFP,colomo2010arctic}. Starting from the Izergin-Korepin determinant evaluation of the partition function of the six-vertex model \cite{Korepin1982Norms,Izergin1987,AGIzergin_1992}, they were able to write multiple integral formulas for the so-called \emph{emptiness formation probability}. This is the probability that none of the $N$ up-right paths of the ensemble enters the rectangle of vertices $(x,1), (x,y), (N,y), (N,1)$ cut out of the bottom right corner of $\Lambda_N$. When $x,y$ grow proportionally to $N$ so does the number of integrations. Colomo and Pronko argued that, when $(x,y)$ approaches the arctic curve all but a vanishing fraction of the roots of the saddle points equations condense at $z=1$. Then, the coupled equations governing these roots reduce to an equation $F(z;x,y)=0$ so that, assuming the existence of a double real root $z>1$, yields two linear equations in $x,y$ of the form
\begin{equation} \label{eq:colomo_pronko_envelope}
    F(z;x,y)=0,
    \qquad
    \frac{\diff}{\diff z}F(z;x,y)=0.    
\end{equation}
At the ice point, Colomo and Pronko used this argument to predict the limit shape of large alternating sign matrices \cite{ColomoPronkoASM2010}.
In \cite{colomo2010arctic} they found a trigonometric parameterization of the arctic curve in the full \emph{disordered phase}. Subsequently Colomo, Pronko and Zinn-Justin obtained a parameterization of the (outer) arctic curve through elliptic functions \cite{ColomoPronkoZinnJustin2010}. In the ferroelectic phase, as discussed in \cite{BleherLiechty2009}, the picture is different and it is expected that the entire configuration is frozen, with no macroscopic liquid region.

In 2016 Colomo and Sportiello \cite{colomo2016arctic} proposed a remarkably simple geometric interpretation of the analysis of \cite{colomo2010arctic,ColomoPronkoZinnJustin2010}. They considered an ensemble of $N+1$ up-right paths $(\sfp_1',\sfp_2',\dots,\sfp_{N+1}')$ on the rectangular lattice $\Lambda_{N,L} = [\![1,N+1]\!] \times [\![-L,N]\!]$ as depicted in \Cref{fig:dwbc_and_augdwbc}, right panel.
Paths $\sfp_2',\dots,\sfp_{N+1}'$ originate at the top $N$ rows of the left boundary of $\Lambda_{N,L}$ and terminate at the first $N$ columns of the top boundary of $\Lambda_{N,L}$, as in a domain-wall configuration. The outlier path $\sfp_1'$ on the other hand enters the lattice at the vertex $(1,-L)$ and terminates at the last column of the top boundary of $\Lambda_{N,L}$. We call these \emph{augmented domain-wall boundary conditions} and we denote the corresponding Gibbs measure by $\mathbb{P}_{N,L}^{\mathrm{augDW}}$. Colomo and Sportiello's intuition was that the outlier path moves in a straight line until it meets the path $\sfp_2'$ and after that it remains close to $\sfp_2'$. On a macroscopic scale the straight portion of $\sfp_1'$ should then be tangent to the arctic curve. Then, to determine  such tangent line it suffices to know the starting location $(1,-L)$ and the point $(\Phi_N,0)$ where the path $\sfp_1'$ steps from row at $y=0$ to $y=1$. The family of such tangent lines, parameterized by $L$ recovers the arctic curve through a convex envelope. This method, called \emph{geometric tangent method}, also provides a drastic simplification of the saddle point analysis of Colomo and Pronko, since the distribution of $\Phi_N$ can be recovered through a single contour integral, as we explain below. Their calculation also derived independently the system \eqref{eq:colomo_pronko_envelope} as the envelope of the tangent lines parameterized by $z$.

\medskip

The first rigorous implementation of the geometric tangent method was given by Aggarwal in \cite{aggarwal2020arctic}, for the ice model on a three-bundle domain, which is a generalization of our domain wall boundary conditions on a square lattice. Aggarwal's insight was to combine the explicit calculations by Colomo and Sportiello with probabilistic arguments on Gibbsian line ensembles. A fundamental ingredient in these probabilistic arguments is the \emph{monotonicity} of the ice model Gibbs measure with respect to its boundary conditions. In the introductory section of \cite{aggarwal2020arctic}, he suggested that the same strategy could be used to study the arctic curve of the six-vertex model with more general choices of Boltzmann weights, for which monotonicity holds. In this paper, we follow this suggestion. It turns out that the range of weights for which monotonicity holds is
\begin{equation} \label{eq:monotonic_parameters}
    \pzca, \pzcb \le \pzcc
\end{equation}
and for such choices of parameters we prove that the boundary between ordered and disordered region in a domain-wall configuration concentrates around the arctic curves first predicted by Colomo, Pronko and Zinn-Justin; see \Cref{thm:main_intro} below. The same monotonicity condition \eqref{eq:monotonic_parameters}, in the slightly less general case $\pzca=\pzcb=1$, was exploited by Duminil-Copin, Karrila, Manolescu and Oulamara \cite{Duminil_copin_et_al_Delocalization_6VM} in their study of delocalization of the six-vertex model height function. Earlier, in \cite{GlazmanPeled}, Glazman and Peled used the monotonocity to study existence, convergence and classification of infinite-volume Gibbs measures in the antiferroelectric phase when $\pzca+\pzcb<\pzcc$.

There are two challenges in generalizing Aggarwal's approach to general weights \eqref{eq:monotonic_parameters}. At ice point the position $K_N$ of the unique $\pzcc$-vertex in the first row of a domain wall configuration is given explicitly in terms binomial coefficients by Zeilberger's refined enumeration of alternating sign matrices \cite{ZeilbergerRefined}. An analogous formula for the three-bundle domain is given in the work of Cantini and Sportiello \cite{CantiniSportiello2014}. For general weights such sharp combinatorial formulas are not available, yet the generating function $h_N(z)$ of $K_N$ admits, in all phases, expressions in terms of orthogonal polynomials related to the Izergin-Korepin determinant. The asymptotic analysis of these orthogonal polynomials was studied, through Riemann-Hilbert method by Bleher, Fokin, Liechty and Bothner in \cite{BleherFokin2006,bleher2010exact,bleher2012exact}. We use their estimates to carry out a, rather involved, saddle point analysis that establishes the asymptotics of $h_N$ across the region $\Delta<1$; see \Cref{subs:intro_asymptotics} and \Cref{sect: asymptotics in the disordered phase,sect: asymptotics in crit line,sect: asymptotics af} in the text.

The second difficulty is dealing with the law of reweighted random walk bridges. Even in presence of a single path $\sfp$ the six-vertex model measure assigns an extra factor $\pzcc/\pzcb$ to each turn the path takes; when other paths are present the measure of the trajectory of $\sfp$ depends also on the number of times two paths touch. For these systems of random walk bridges we establish rectilinearity in absence of barriers and tangency in presence of curvature, adapting the strategy of \cite{aggarwal2020arctic}. The comparison between path ensembles in $\Lambda_N$ and $\Lambda_{N,L}$ respectively with domain wall and augmented domain wall boundary conditions is handled through a coupling that preserves \emph{interlacing}; we discuss this further in \Cref{subs:intro_monotonicity}.

\medskip

In the weeks preceding the finalization of this paper several results related to the the limit shape \Cref{thm:main_intro} have become available. In \cite{BufetovObukhov2026} Bufetov and Obukhov obtained concentration of the full limit shape (i.e. the macroscopic density of paths anywhere in the square $\Lambda_N$) for the ice model with domain-wall boundary conditions. Their approach is different than the one we consider in this paper and, instead of the tangent method, it combines a variational principle for the height function developed by Lammers and Tassy \cite{LammersTassy2024} with a rigorous Bethe ansatz analysis of the ice model with periodic boundary conditions and external fields. The latter builds on works by Kozlowski \cite{Kozlowski2018} and Duminil-Copin, Kozlowski, Krachun, Manolescu, Tikhonovskaia \cite{DuminilCopinEtAl2022}.  
Bufetov \cite{BufetovAnnouncement2026} has announced that the same techniques extend to the broader region of parameters \eqref{eq:monotonic_parameters} (the announcement excludes the critical line $\Delta=-1$). In particular, in the antiferroelectric region, this strategy provides an explicit parameterization of the boundary between the liquid region and the inner ordered region.

For choices of Boltzmann weights satisfying \eqref{eq:monotonic_parameters}, Liao and Zhang proved convergence of the edge of the liquid region to the Airy process; this also generalizes a result by Liao \cite{liao2026airy} on alternating sign matrices. For that they made use of the \emph{doubly refined tangent method} introduced by Colomo and Sportiello \cite{colomo2016arctic} and further developed by Sportiello \cite{Sportiello2019}. This is different than the geometric tangent method briefly discussed above as the limit shape is probed by moving the most external path (which we denoted by $\sfp_1'$) at both endpoints.

During the preparation of our manuscript we also became aware, by using ChatGPT, of a use of the doubly refined tangent method that allows to prove arctic boundary phenomenon for all Boltzmann weights. As we have not digested these results, they will not be discussed in this text. The interested reader can find them at the link \url{https://matteomucciconi.github.io/live-projects/}.

\subsection{The arctic curve} \label{subs:intro_arctic_curve}

We now come to the explicit description of the arctic curve of the six vertex model with domain wall boundary conditions, which we denote by $\Gamma$, in terms of the Boltzmann vertex weights $\pzca,\pzcb,\pzcc$. For reasons of continuity with the relevant literature on the subject \cite{colomo2010arctic,ColomoPronkoZinnJustin2010} the parameterization of the arctic curve will be different depending on the phase of the model. For each of these phases we will introduce a pair of functions $\varphi, \Psi$, which enter the parameterization of the south-east branch of the arctic curve $\Gamma_\SE$. The description of the full curve $\Gamma$ can then be obtained from $\Gamma_\SE$ through reflections as we will discuss in \Cref{def:arctic_curve}.

\medskip

\emph{Disordered phase: $-1 < \Delta < 1$.} Consider the following parameterization of the vertex weights
\begin{equation} \label{eq:weights_disordered}
    \pzca = \sin (\eta-\lambda),
    \qquad
    \pzcb = \sin(\eta + \lambda),
    \qquad
    \pzcc = \sin(2\eta),
    \qquad
    \text{for}
    \qquad
    |\lambda|< \eta < \frac{\pi}{2}.
\end{equation}
It can be checked that with the above choices we have $\Delta = - \cos (2\eta)$. Then, we define 
\begin{equation} \label{eq:varphi_Psi_disordered}
    \begin{split}
        \varphi(x) &= \frac{\sin(2\eta)}{\sin(\eta-x) \sin(\eta+x)},
        \\
        \Psi (\xi) & =  \cot(\xi) - \cot(\xi + \lambda - \eta) + \frac{\pi}{2 \eta} \left[ \cot \left( \frac{\pi (\xi + \lambda + \eta)}{2 \eta} \right) - \cot \left( \frac{\pi \xi}{2 \eta} \right) \right].
    \end{split}
\end{equation}

    \medskip

    \emph{Critical line: $\Delta = - 1$.} Rescaling $\lambda = \eta \zeta$, dividing the Boltzmann weights \eqref{eq:weights_disordered} by $\eta$ and taking the $\eta \to 0$ limit we obtain 
    \begin{equation} \label{eq:weights_critical}
        \pzca = 1- \zeta,
        \qquad
        \pzcb = 1+\zeta,
        \qquad
        \pzcc = 2,
        \qquad
        \text{for}
        \qquad
        |\zeta|< 1.
    \end{equation}
    With the above parameterization we have $\Delta = - 1$. Define
    \begin{equation} \label{eq:varphi_Psi_critical}
        \begin{split}
            \varphi(x) &= \frac{2}{1-x^2},
            \\
            \Psi (\xi) & =  \frac{1}{\xi} - \frac{1}{\xi + \zeta - 1} - \frac{\pi}{2} \left[ \tan \left( \frac{\pi (\xi + \zeta)}{2} \right) + \cot \left( \frac{\pi \xi}{2} \right)  \right].
        \end{split}
    \end{equation}
    One can see that the above functions are obtained by rescaling by $\eta$ the arguments of $\varphi, \Psi$ of \eqref{eq:varphi_Psi_disordered} and multiplying both functions by $\eta$ before taking the $\eta \to 0$ limit.

    \medskip

    \emph{Antiferroelectric phase: $\Delta < -1$.} In this case we parameterize the vertex weights as
    \begin{equation} \label{eq:weights_antiferroelectric}
        \pzca = \sinh (\eta-\lambda),
        \qquad
        \pzcb = \sinh(\eta + \lambda),
        \qquad
        \pzcc = \sinh(2\eta),
        \qquad
        \text{for}
        \qquad
        |\lambda|< \eta.
    \end{equation}
    In this case we have $\Delta = - \cosh (2\eta)$. We define
    \begin{equation} \label{eq:varphi_Psi_antiferroelectric}
        \begin{split}
            \varphi(x) &= \frac{\sinh(2\eta)}{\sinh(\eta-x) \sinh(\eta+x)},
            \\
            \Psi (\xi) & =  \coth(\xi) - \coth(\xi + \lambda - \eta) + \frac{\pi}{2 \eta} \left[ \frac{ \vartheta_1' \left( \frac{\pi (\xi+\lambda+\eta)}{2 \eta} \right) }{ \vartheta_1 \left( \frac{\pi (\xi+\lambda + \eta)}{2 \eta} \right) } - \frac{ \vartheta_1' \left( \frac{\pi \xi}{2 \eta} \right) }{ \vartheta_1 \left( \frac{\pi \xi}{2 \eta} \right) }\right],
        \end{split}
    \end{equation}
    where $\vartheta_1(z) = \vartheta_1(z|q)$ is the Jacobi elliptic theta function with nome $q= e^{-\pi^2/2\eta}$; for its definition see \eqref{eq:theta-functions} in the text.

    \begin{definition}[South east arc of the arctic boundary] \label{def:SE_arc}
        Let the vertex weights $\pzca, \pzcb, \pzcc$ be either in the disordered or antiferroelectric phase and fix $\lambda,\eta$ as in the parameterization \eqref{eq:weights_disordered} or \eqref{eq:weights_antiferroelectric}. We define the \emph{south east arc of the arctic boundary} $\Gamma_\SE \subset [0,1]^2$ as
        \begin{equation}
            \Gamma_\SE = \left\{ \bigl( x(\xi), y(\xi) \bigr) : \xi \in [0,\eta-\lambda] \right\},
        \end{equation}
        where, recalling functions $\varphi,\Psi$ as in \eqref{eq:varphi_Psi_disordered} or \eqref{eq:varphi_Psi_antiferroelectric}
        \begin{equation}\label{eq:intro_arc_dis_or_af}
            \begin{aligned}
                x(\xi)&=1-\frac{\varphi'(\xi-\eta)\Psi(\xi)-\varphi(\xi-\eta)\Psi'(\xi)}{\varphi(\xi+\lambda)\varphi'(\xi-\eta) -\varphi(\xi-\eta)\varphi'(\xi+\lambda)},\\
                y(\xi)&=
                \frac{\varphi(\xi+\lambda)\Psi'(\xi)-\varphi'(\xi+\lambda)\Psi(\xi)}{\varphi(\xi+\lambda)\varphi'(\xi-\eta)-\varphi(\xi-\eta)\varphi'(\xi+\lambda)} .
            \end{aligned}
        \end{equation}
        If weights $\pzca, \pzcb, \pzcc$ are in the critical phase, let $\zeta$ be as in \eqref{eq:weights_critical} and define
        \begin{equation}
            \Gamma_\SE = \left\{ \bigl( x(\xi), y(\xi) \bigr) : \xi \in [0,1-\zeta] \right\},
        \end{equation}
        where, letting functions $\varphi,\Psi$ be as in \eqref{eq:varphi_Psi_critical}
        \begin{equation}\label{eq:intro_arc_crit}
            \begin{aligned}
                x(\xi)&=1 - \frac{\varphi'(\xi-1) \Psi(\xi) - \varphi(\xi-1) \Psi'(\xi)}{\varphi(\xi+\zeta)\varphi'(\xi-1) - \varphi(\xi-1) \varphi'(\xi+\zeta)},\\
                y(\xi)&= \frac{\varphi(\xi+ \zeta) \Psi'(\xi) - \varphi'(\xi+\zeta) \Psi(\xi)}{\varphi(\xi+\zeta)\varphi'(\xi-1) - \varphi(\xi-1) \varphi'(\xi+\zeta)}.
            \end{aligned}
        \end{equation}
        In all three cases the endpoints of the curve are defined by continuity and they belong to the south and east side of the square $[0,1]^2$.
    \end{definition}
    \begin{definition}[Arctic curve]\label{def:arctic_curve}
        Let $\Gamma_\SE=\Gamma_\SE(\pzca,\pzcb,\pzcc)$ be the south-east arc of the arctic curve given in \Cref{def:SE_arc} and let $\widehat{\Gamma}_\SE=\Gamma_\SE(\pzcb,\pzca,\pzcc)$. Define $\Gamma_{\NW} = \Gamma_{\NW}(\pzca,\pzcb,\pzcc)$, $\Gamma_{\SW} = \Gamma_{\SW}(\pzca,\pzcb,\pzcc)$ and $\Gamma_{\NE} = \Gamma_{\NE}(\pzca,\pzcb,\pzcc)$ as
        \begin{equation}
            \begin{split}
                \Gamma_{\NW} &= \left\{ (1-x,1-y) : (x,y) \in \Gamma_{\SE} \right\},
                \\
                \Gamma_{\SW} &= \left\{ (1-x,y) : (x,y) \in \widehat{\Gamma}_{\SE} \right\},
                \\
                \Gamma_{\NE} &= \left\{ (x,1-y) : (x,y) \in \widehat{\Gamma}_{\SE} \right\}.
            \end{split}
        \end{equation}
        The (outer) arctic curve is then the union
        \[
            \Gamma = \Gamma_\SE \cup \Gamma_\NE \cup \Gamma_\NW \cup \Gamma_\SW.
        \]
    \end{definition}

    Following \cite{jockusch1998random} and \cite{aggarwal2020arctic} we define the frozen region of a six vertex model configuration. Below, for any point $v=(v_x,v_y) \in \mathbb{R}^2$ we define the south-east quadrant with origin in $v$ as
    \begin{equation}
        \SE(v) = \left\{ (u_x,u_y) \in \mathbb{R}^2 : u_x \ge v_x , u_y \le v_y \right\}.
    \end{equation}
    Similarly define the north-east south-west and north-west quadrants as $\NE(v) = \{ (u_x,u_y) \in \mathbb{R}^2:u_x \ge v_x , u_y \ge v_y \}$, $\SW(v) = \{ u \in \mathbb{R}^2:v\in \NE(u) \}$ and $\NW(v) = \{ u \in \mathbb{R}^2:v\in \SE(u) \}$

    \begin{definition}[Frozen and liquid region] \label{def:frozen_region}
        Let $\sfP = (\sfp_1,\dots,\sfp_N)$ be a an up-right path ensemble on $\Lambda_N$ with domain-wall boundary condition. We say that a vertex $v \in \Lambda_N$ belongs to the \emph{frozen region} of the six-vertex model configuration associated to $\sfP$ if at least one of the following conditions holds.
        \begin{enumerate}
            \item If $v' \in \SE(v) \cap \Lambda_N$, then the vertex configuration at $v'$ is $(0,0,0,0)$.
            \item If $v' \in \SW(v) \cap \Lambda_N$, then the vertex configuration at $v'$ is $(0,1,0,1)$.
            \item If $v' \in \NW(v) \cap \Lambda_N$, then the vertex configuration at $v'$ is $(1,1,1,1)$.
            \item If $v' \in \NE(v) \cap \Lambda_N$, then the vertex configuration at $v'$ is $(1,0,1,0)$.
        \end{enumerate}
        If $v$ is not in the frozen region, we will say it is in the liquid region.
    \end{definition}

    We are now ready to state the main result of this paper.

    \begin{theorem} \label{thm:main_intro}
        Let $0 < \pzca, \pzcb \le \pzcc$ and let $(\sfp_1,\dots,\sfp_N)$ be an up-right path ensemble sampled from $\mathbb{P}^{\mathrm{DW}}_N$. Fix $\delta>0$. Then, there exist $N_{\delta}$ and $c_\delta>0$ depending only on $\delta$ and on the Boltzmann weights such that the following holds.  For all $N \ge N_\delta$ and all $v\in \Lambda_N$ such that
        \[
            d(N^{-1}v,\Gamma) > \delta,
        \]
        we have
        \begin{enumerate}
            \item if $N^{-1}v$ is inside $\Gamma$, then $\mathbb{P}_N^{\mathrm{DW}}\left[ v \text{ is in the frozen region} \right] < e^{-N c_\delta}$;
            \item if $N^{-1}v$ is outside $\Gamma$, then $\mathbb{P}_N^{\mathrm{DW}}\left[ v \text{ is in the frozen region} \right] > 1-e^{-N c_\delta}$.
        \end{enumerate}
    \end{theorem}

        \Cref{thm:main_intro} gives exponential concentration at macroscopic scale of the boundary of the frozen region of a six-vertex model configuration around the arctic curve $\Gamma$. Here by macroscopic scale we mean that the parameter $\delta$ is fixed with respect to $N$. The proof we develop in this paper can be adapted to allow the parameter $\delta$ be infinitesimal in $N$. To achieve such improvement one would need to refine the asymptotic analysis of the moment generating function $h_N$ in \Cref{sect: asymptotics in the disordered phase,sect: asymptotics in crit line,sect: asymptotics af}. We opted to restrict ourselves to macroscopic concentration to simplify the presentation. At non-tangential points to the sides of the square, fluctuations of the frozen region of order $N^{1/3}$ are presented in \cite{liao2026airy} for the ice model and in \cite{liao2026arctic} for choices of weights \eqref{eq:monotonic_parameters}. At the points of tangency with the sides of the square, fluctuations of order $N^{1/2}$ were established by Gorin \cite{gorin2014alternating} at the ice point and by Gorin and Liechty \cite{GorinLiechty} for all $\Delta<1$.

\subsection{The boundary one-point function and its generating function} \label{subs:intro_asymptotics}

Some of the main quantities necessary to the proof of our main theorem are defined next. 

\begin{definition} \label{def:H_N_and_its_MGF}
    Let $(\sfp_1,\dots,\sfp_N)$ be an up-right path ensemble sampled from $\mathbb{P}_N^{\mathrm{DW}}$. We denote by $K_N$ the position of the unique $\pzcc$-vertex in the bottom row of $\Lambda_N$, namely
    \begin{equation}
        K_N = \max \{ k: (k,1) \in \sfp_1 \}.
    \end{equation}
    We also denote its moment generating function as
    \begin{equation}
        h_N (z) = \mathbb{E}^{\mathrm{DW}}_N \left[ z^{K_N-1} \right],
        \qquad
        \text{for } z\in \mathbb{C}.
    \end{equation}
\end{definition}

The probability $\mathbb{P}_N^{\mathrm{DW}}[K_N = k]$ is called the \emph{boundary one-point functions}. A determinantal formula for this probability was obtained by Bogoliubov, Pronko and Zvonarev in \cite{BogoliubovPronkoZvonarev2002}. Since the event $\{K_N \le k\}$ implies that the first path does not enter the last $N-k$ vertices of the bottom row, its probability $\mathbb{P}_N^{\mathrm{DW}}[K_N \le k]$ is a particular case of the \emph{emptiness formation probability} mentioned earlier. 

One reason for focusing on generating function $h_N$ is that it can be recovered from the partition function of a six-vertex model with domain-wall boundary conditions after perturbing the Boltzmann weights along the first row of $\Lambda_N$. In fact, when $K_N=k$, the first row has weight $\pzcb^{k-1} \pzcc \pzca^{N-k}$. Then, up to a factor independent of $k$, changing the first row's weights $\pzca,\pzcb$ to $\pzca',\pzcb'$ amounts to multiplying the weight of the configuration by $z^{k-1}$, where $z=\frac{\pzcb'\pzca}{\pzca' \pzcb}$. Zeilberger used this observation in \cite{ZeilbergerRefined} for his refined enumeration of alternating sign matrices (i.e. the ice model). For general choices of weights see \cite{ColomoPronko2006} and also \Cref{sect: Boundary correlation from IK} in the text. For this reason, for the purpose of asymptotic analysis, the most convenient parameterization of the moment generating function $h_N$ is by expressing the argument $z$ in terms of a ratio of Boltzmann weights. Writing $\pzca(\lambda),\pzcb(\lambda)$ for the weights \eqref{eq:weights_disordered} and \eqref{eq:weights_antiferroelectric}, suppressing the dependence from the parameter $\eta$, we define
\begin{equation} \label{eq:gamma_xi}
    \gamma(\xi) = 
        \begin{dcases}
            \frac{\pzca(\lambda) \pzcb(\lambda+\xi)}{\pzcb(\lambda) \pzca(\lambda+\xi)}
            \qquad
            & \text{if } \Delta \in (-\infty,1) \setminus \{-1\},
            \\
            \frac{(1-\zeta)(1+\zeta+\xi)}{(1+\zeta)(1-\zeta-\xi)} \qquad
            & \text{if } \Delta = -1.
        \end{dcases}
        \qquad
        \text{for } \xi \in (0,\xi_{\max}),
\end{equation}
where
\begin{equation} \label{eq:xi_max}
    \xi_{\max} =
    \begin{cases}
        \eta - \lambda
    \qquad
            & \text{if } \Delta \in (-\infty,1) \setminus \{-1\},
        \\
        1-\zeta 
    \qquad
            & \text{if } \Delta =-1.
    \end{cases}
\end{equation}
It can be easily seen that $\gamma(\xi) > 0$ for $\xi \in (0,\xi_{\max})$ and that
\[
    \lim_{\xi \to 0}\gamma(\xi) = 1
    \qquad
    \text{and}
    \qquad
    \lim_{\xi \to \xi_{\max}}\gamma(\xi) = +\infty.
\]

\begin{definition} \label{def:rate_fn_G}
    Fix positive vertex weights $\pzca,\pzcb,\pzcc$ such that $\Delta<1$.
    We define the function $\mathcal{G}(t)$, for $t\ge 0$, as
    \begin{equation} \label{eq:rate_fn_G}
        \mathcal{G} \bigl( \log \gamma(\xi) \bigr) = 
        \begin{dcases}
            \log \left(F_{\mathrm{d}}(\xi) \right)
            \qquad & \text{if } \Delta \in (-1,1),
            \\
            \log \left( F_{\mathrm{c}}(\xi) \right)
            \qquad & \text{if } \Delta = -1,
            \\
            \log \left( F_{\mathrm{af}}(\xi) \right)
            \qquad & \text{if } \Delta < -1,
        \end{dcases}
        \qquad
        \text{with } \xi \in (0,\xi_{\max}),
    \end{equation}
    where $F_{\mathrm{d}}$, $F_{\mathrm{c}}$, $F_{\mathrm{af}}$ are defined in \eqref{eq:rate_fn_dis}, \eqref{eq:rate_fn_crit}, \eqref{eq:F_af} in the text. At $\xi=0$, corresponding to $t=0$ we set $\mathcal{G}(0)=0$ by continuity.
\end{definition}

The asymptotic expansion of the generating function $h_N$ is reported next.

\begin{theorem} \label{thm:expansion_generating_function_intro}
    Let $\pzca,\pzcb,\pzcc$ be vertex weights such that $\Delta<1$. Then, the following expansion holds locally uniformly for $t \in ( 0, +\infty ) \setminus \{ \log(1+\pzcc/\pzcb) \}$
    \begin{equation} \label{eq:estimate_h_N_intro}
        h_N(e^t)= \mathcal{C}_N(t)\exp\left\{ (N-1) \mathcal{G}(t) \right\} \left( 1 + O(N^{-\mathfrak{d}}) \right),
    \end{equation}
    where $\mathfrak{d}>0$ depends only on the Boltzmann weights. The prefactor $\mathcal{C}_N(t)$ is only dependent on $N$ when $\Delta \le -1$ and it is bounded above and away from zero for any $t>0$ fixed. In particular, we have
    \begin{equation} \label{eq:rate_h_N_intro}
        \lim_{N \to +\infty} \frac{1}{N-1} \log h_N(e^t) = \mathcal{G}(t),
        \qquad
        \text{locally uniformly for } t\ge 0.
    \end{equation}
\end{theorem}

The result of \Cref{thm:expansion_generating_function_intro} is a combination of \Cref{thm:asympt_h_N_dis}, \Cref{thm: asympt_h_N_critical} and \Cref{thm:h_N_asympt_af}, where we consider the three phases separately. 
The result \eqref{eq:rate_h_N_intro} had appeared previously in the physics papers \cite{colomo2010arctic,ColomoPronkoZinnJustin2010}. It follows by extending the leading order of the finer asymptotics \eqref{eq:estimate_h_N_intro} to the exceptional point $t= \log(1+\pzcc/\pzcb)$. This is justified since the function $\frac{1}{N-1}\log h_N(e^t)$ is 1-Lipschitz in $t$ for any $N$, which follows purely by the fact that $1\le K_N \le N$.

Let us briefly describe how the orthogonal polynomials enter the proof of \Cref{thm:expansion_generating_function_intro}. The weight perturbation described earlier amounts, up to an explicit prefactor to replacing one row of the homegenous Izergin-Korepin determinant. As a result the asymptotic analysis of $h_N(\gamma(\xi))$ reduces, in the disordered phase, to that of the scalar product 
\begin{equation} \label{eq:scalar_prod_intro}
    \left \langle e^{\xi \theta} \middle| P_{N-1}(\theta) \right\rangle_\lambda = \int_\mathbb{R} e^{(\xi+\lambda )\theta} P_{N-1}(\theta) m( \theta) \diff \theta,
\end{equation}
where $m(\theta)$ is a function depending on the vertex weights (see \eqref{eq:measure}) and $P_k(\theta)$ are the monic orthogonal polynomials with respect to the measure $e^{\lambda\theta} m(\theta) \diff \theta$. On the critical line the scalar product is analogous and given in \eqref{eq:scalar_prod_crit}, while in the antiferroelectric phase the measure is discrete; see \eqref{eq:scalar_prod_af}. 

The asymptotic limit of the homogeneous domain-wall six-vertex model partition function was first studied by Korepin and Zinn-Justin \cite{korepin2000thermodynamic}. Zinn-Justin \cite{zinn2000six} later related the same partition function to a ``matrix model'' and used orthogonal polynomials to produce its correct asymptotics across all phases. The sharp asymptotics of these polynomials were evaluated first in the works by Bleher, Fokin, Liechty and Bothner \cite{BleherFokin2006,bleher2010exact,bleher2012exact} and these are a fundamental ingredients in our proofs. They are also a crucial ingredient in the work of Gorin-Liechty \cite{GorinLiechty} on fluctuation of the frozen region at edge of the square.
Our saddle point analysis also highlights the role of the special value $\log(1+\pzcc/\pzcb)$, which is excluded from the uniform estimate for $h_N(e^t)$ \eqref{eq:estimate_h_N_intro}. In fact, in each of the phases, the nature of the saddle depends on whether $e^t$ is larger or smaller than $1+\pzcc/\pzcb$. For $e^t>1+\pzcc/\pzcb$ the steepest descent contour is simply the real line and the saddle point analysis is simply an application of Laplace's principle. On the other hand, when $e^t \in (1, 1+\pzcc/\pzcb)$ the steepest descent contour crosses the critical point in the imaginary direction. In the case when $e^t = 1+\pzcc/\pzcb$ the critical point of the integrand in \eqref{eq:scalar_prod_intro} coincides with the rightmost point of the equilibrium measure associated with the orthogonal polynomial $P_{N-1}$ after rescaling. The analysis we develop in \Cref{sect: asymptotics in the disordered phase,sect: asymptotics in crit line,sect: asymptotics af} could, in principle, be improved to allow uniformity of the expansion \eqref{eq:estimate_h_N_intro} also at the special point $e^t = 1+\pzcc/\pzcb$, but that would come at the cost of importing from the Riemann-Hilbert analyses of \cite{BleherFokin2006,bleher2010exact,bleher2012exact} additional technical statements, which we have preferred to avoid.

\subsection{The geometric tangent method}

Let us shift our attention to up-right path ensembles with augmented domain-wall boundary conditions the rectangular lattice $\Lambda_{N,L}$.

\begin{definition}
    Let $N\ge1$, $L\ge 0$ and let $(\sfp_1',\dots,\sfp_{N+1}')$ be an up-right path ensemble sampled from $\mathbb{P}^{\mathrm{augDW}}_{N,L}$. We denote by
    \begin{equation} \label{eq:def_Phi_N}
        \Phi_N = \max \{ k: (k,0) \in \sfp_1' \}
    \end{equation}
     the position where the path $\sfp_1'$ moves from row 0 to row 1 of $\Lambda_{N,L}$.
\end{definition}

    The probability distribution of $\Phi_N$ can be easily expressed in terms of the quantity $K_N$, by splitting the trajectory of the path $\sfp_1'$ below and above the row at $y=1$ of $\Lambda_{N,L}$. We have
    \begin{equation} \label{eq:prob_Phi_N_intro}
         \mathbb{P}^{\mathrm{augDW}}_{N,L}[\Phi_N=k]
        =\frac{Z_{\pzcc/\pzcb}(k-1,L)\mathbb{P}^{\mathrm{DW}}_{N+1}[K_{N+1}=k]}
        {\sum_{m=1}^{N+1}Z_{\pzcc/\pzcb}(m-1,L)\mathbb{P}^{\mathrm{DW}}_{N+1}[K_{N+1}=m]},
    \end{equation}
    where 
    \begin{equation} \label{eq:partition_function_single_path_intro}
        Z_{\pzcc/\pzcb}(R,S) = \sum_{\ell = 0}^{\min(R,S)} \binom{R}{\ell} \binom{S}{\ell} \left( \frac{\pzcc}{\pzcb} \right)^{2 \ell}
    \end{equation}
    is, up to a global constant, the partition function of six-vertex model configurations consisting of a single path entering a $(R+1)\times (S+1)$ rectangle from the bottom left vertex and exiting at the top right vertex. See \Cref{def:reweighted_RWB} and \Cref{rem:equivalence_RWB_and_6vm} in the text.

    \medskip

    Let us quickly describe how the asymptotics for the moment generating function of $K_N$ of \Cref{thm:expansion_generating_function_intro}, combined with asymptotics of the partition function $Z_{\pzcc/\pzcb}$, yields an explicit description of the mean of the family tangent lines to the arctic curve.

    Observe that, by the generating function identity
    \begin{equation}
        \sum_{L \ge 0} Z_{\pzcc/\pzcb}(m-1,L) w^L = \frac{z(w)^{m-1}}{1-w},
        \qquad
        \text{where}
        \qquad
        z(w) = 1 + \frac{\left( \frac{\pzcc}{\pzcb} \right)^2 w}{1-w},
    \end{equation}
    we can express the denominator in \eqref{eq:prob_Phi_N_intro} as
    \begin{equation} \label{eq:denominator_prob_Phi_N}
        \sum_{m=1}^{N+1}Z_{\pzcc/\pzcb}(m-1,L)\mathbb{P}^{\mathrm{DW}}_{N+1}[K_{N+1}=m] = [w^L] \frac{h_{N+1}\bigl( z(w) \bigr)}{1-w}
        .
    \end{equation}
    Here $[w^L]$ denotes the extraction of the $L$-th coefficient of a Taylor series. A saddle point analysis then allows to determine, as a function of $L$ the dominating term in \eqref{eq:denominator_prob_Phi_N}, or equivalently the concentration value for $\Phi_N$. Setting
    \[
        L = u N,
        \qquad
        \text{for } u>0,
    \]
    the saddle point equation, by \eqref{eq:rate_h_N_intro}, is
     \begin{equation}
        \frac{\diff}{\diff w} \left[ \mathcal{G}\bigl( \log z(w) \bigr) - u \log w \right]=0,
    \end{equation}
    which implies, parameterizing $u$ though the variable $z \ge 1$,
    \begin{equation}\label{eq:u_z}
        u = \mathfrak{m}(z) \overline{\phi}(z),
    \end{equation}
    where
    \begin{equation}  \label{eq:tangent_lines_intro}
        \overline{\phi}(z) = \mathcal{G}'(\log z),
        \qquad
        \mathfrak{m}(z) = \frac{z-1}{z} + \frac{\pzcb^2}{\pzcc^2} \frac{(z-1)^2}{z}.
    \end{equation}
    Above the function $\mathfrak{m}$ satisfies $\mathfrak{m}(z(w))=w z'(w)/z(w)$, as can be readily checked. The following theorem gives a concentration result of $\Phi_N$ around $N \overline{\phi}(z)$ validating the heuristics of the saddle point analysis.
\begin{theorem} \label{thm:concentration_ineq_intro}
    Let $\pzca,\pzcb,\pzcc$ be positive Boltzmann vertex weights such that $\Delta<1$. Let $z \in (1,+\infty) \setminus \{1+ \pzcc/\pzcb\}$ and let
    \[
        L = \lfloor u N \rfloor,
        \qquad
        \text{with}
        \qquad
        u = \mathfrak{m}(z) \overline{\phi}(z).
    \]
    Then, for all $\sigma>0$ fixed, there exists $c_\sigma>0$ and $N_\sigma>0$ such that, for all $N \ge N_\sigma$ we have
    \begin{equation} \label{eq:large_deviation_bound_Phi_N}
        \begin{aligned}
            \mathbb{P}\left[
            \left|\frac{\Phi_N}{N}-\overline{\phi}(z) \right|\geq \sigma 
        \right]
        &\leq  e^{-c_\sigma N}. 
        \end{aligned}
    \end{equation}
\end{theorem}

\Cref{thm:concentration_ineq_intro} is an immediate corollary of \Cref{thm: concentration for Phi}, where, instead of the large deviation bound \eqref{eq:large_deviation_bound_Phi_N}, we prove a concentration of $\Phi_N$ around $N \overline{\phi}$ at scale $N^{3/4+\varepsilon}$ for any $\varepsilon>0$. Our proof uses G\"artner-Ellis techniques, borrowed from the theory of large deviations (e.g. \cite{dembozeitouni2010}) and adapted to accommodate bounds at the finer scale $N^{3/4+}$. As for the proof of \Cref{thm:expansion_generating_function_intro}, the reason to exclude $z=1+\pzcc/\pzcb$ from the statement of \Cref{thm:concentration_ineq_intro} is related to the saddle point asymptotics of \Cref{sect: asymptotics in the disordered phase,sect: asymptotics in crit line,sect: asymptotics af}. There, for the sake of brevity, we have decided not to include in the case the saddle point coincides with the edge of the equilibrium measure in the Riemann-Hilbert analysis.

Notice that the parametric expression of $\overline{\phi}(z)$ and $u(z)$ of \eqref{eq:u_z} and \eqref{eq:tangent_lines_intro} also implies the expression of arctic curve of \Cref{subs:intro_arctic_curve}. In fact imposing that, for fixed $z>1$, the line
\begin{equation}\label{eq:tangent_z_intro}
    y = \mathfrak{m}(z) [x- \overline{\phi}(z)]
\end{equation}
is tangent to $\Gamma_\SE$, we can recover $\Gamma_\SE$, solving in $(x,y)$ the equation \eqref{eq:tangent_z_intro} and its $z$-derivative, as
\begin{equation} \label{eq:envelope}
    x(z) = \overline{\phi}(z) + \frac{\mathfrak{m}(z) \overline{\phi}'(z)}{\mathfrak{m}'(z)},
    \qquad
    y(z) = \frac{\mathfrak{m}(z)^2 \overline{\phi}'(z)}{\mathfrak{m}'(z)}.
\end{equation}
This is a classical envelope construction. Then, the parameterization of \Cref{def:SE_arc} follows from that of \eqref{eq:envelope} after setting $z=\gamma(\xi)$ and using the explicit expression for the rate function $G$ of \eqref{eq:rate_fn_G}.

\subsection{The role of monotonicity} \label{subs:intro_monotonicity}

\Cref{thm:concentration_ineq_intro} gives concentration of the point $(\Phi_N,0)$ where the path $\sfp_1'$ crosses the horizontal axis in an augmented domain wall configuration. The remaining task is to use this information to describe the geometry of the most external path $\sfp_1$ in a domain-wall configuration. Following the strategy presented in \cite{aggarwal2020arctic}, we do this in two steps.

First we show that, in a certain sense, the outlier path $\sfp_1'$ is tangent to the path $\sfp_2'$. Let $\mathcal{L}'$ be the only line passing through $(0,-L)$, which intersects $\sfp_2'$ and such that $\sfp_2'$ is fully contained in the half plane north-west of $\mathcal{L}'$; see \Cref{fig:se_coupling} and \Cref{fig:nw_excursion}. We will show, in \Cref{prop:p_1'_approx_tangent_p_2'}, that, with high probability, the point $(\Phi_N,0)$ lies close to $\mathcal{L}'$ on the scale of $N$. 

It remains to relate the configuration $(\sfp_1',\sfp_2',\dots,\sfp_{N+1}')$ to $(\sfp_1,\sfp_2,\dots,\sfp_N)$. In the following statement we write $\sff\preceq\sfg$ if $\sfg$ lies weakly to the south-east of $\sff$, as in \Cref{subs:partial_order}.

\begin{theorem}[Interlacing coupling] \label{thm:interlacing_coupling_intro}
    Let $0<\pzca,\pzcb\le\pzcc$ and fix $N\ge1$ and $L\ge0$. There exists a coupling of the up-right path ensembles
    \[
        (\sfp_1,\dots,\sfp_N)\sim\mathbb P_N^{\mathrm{DW}},
        \qquad
        (\sfp_1',\dots,\sfp_{N+1}')\sim\mathbb P_{N,L}^{\mathrm{augDW}}
    \]
    such that, almost surely,
    \begin{equation}
        \sfp_{N+1}' \preceq \sfp_N \preceq \sfp_N' \preceq \cdots \preceq \sfp_{2}'\preceq\sfp_1\preceq\sfp_1'.
    \end{equation}
\end{theorem}

\Cref{thm:interlacing_coupling_intro} is a particular
case of \Cref{thm:paths_interlacing_preservation} which treats pairs of up-right paths ensembles with more general boundary conditions. Its proof follows from a monotonicity property of the Glauber dynamics whose stationary measure is the six-vertex model Gibbs measure; see \Cref{thm:monotonicity_Glauber}. 

Let us outline how \Cref{thm:interlacing_coupling_intro} is used in the proof of the limit shape \Cref{thm:main_intro} to show that $\sfp_1$ concentrates around the rescaled south-east arc of the arctic curve $N\Gamma_\SE$. Let $v \in \Lambda_N$ be a vertex at macroscopic distance from $N\Gamma_\SE$. Let $p \in N \Gamma_\SE$ be the closest point to $v$ and let $\mathcal{L}$ be the line tangent to $N \Gamma_\SE$ at $p$ as in \Cref{fig:se_coupling} and \Cref{fig:nw_excursion}. (Assume for simplicity that $p$ is away from the endpoints of $N \Gamma_\SE$.) Now, let $L$ be such that $(0,-L)$ is the lattice point on the $y$-axis closest to $\mathcal{L}$. Having determined $L$ we can sample the augmented domain-wall configuration $(\sfp_1',\dots,\sfp_{N+1}')$. Recall the line $\mathcal{L}'$ passing through $(0,-L)$ and ``tangent'' to $\sfp_2'$. By the tangency argument explained earlier in the subsection, the lines $\mathcal{L}$ and $\mathcal{L}'$ are close to each other within $\Lambda_{N,L}$ at scale $N$ with high probability. In particular $\mathcal{L}$ and $\mathcal{L}'$ have the same macroscopic slope with high probability. Consider now a sample of a domain-wall configuration $(\sfp_1,\dots,\sfp_N)$. By \Cref{thm:interlacing_coupling_intro} we can assume that almost surely
\[
    \sfp_2 \preceq \sfp_2' \preceq \sfp_1.
\]
We distinguish two cases.
\begin{enumerate}
    \item \emph{If $v$ lies far south-east of $N\Gamma_\SE$.} Under this assumption it is also the case that $v$ lies far south-east of the tangent $\mathcal{L}$; see \Cref{fig:se_coupling}. Consider the event that $\sfp_1$ visits $v$. We will show, in \Cref{prop:proximity_p1_p2}, that the paths $\sfp_1$ and $\sfp_2$ have trajectories close to each other with high probabilty. Then, since $\sfp_2 \preceq \sfp_2'$, also $\sfp_2'$ is forced to have a large excursion south-east of $\mathcal{L}$, which is impossible in the event that the lines $\mathcal{L}'$ and $\mathcal{L}$ have the same macroscopic slope. 
    \begin{figure}
    \centering
    \includegraphics[width=0.75\linewidth]{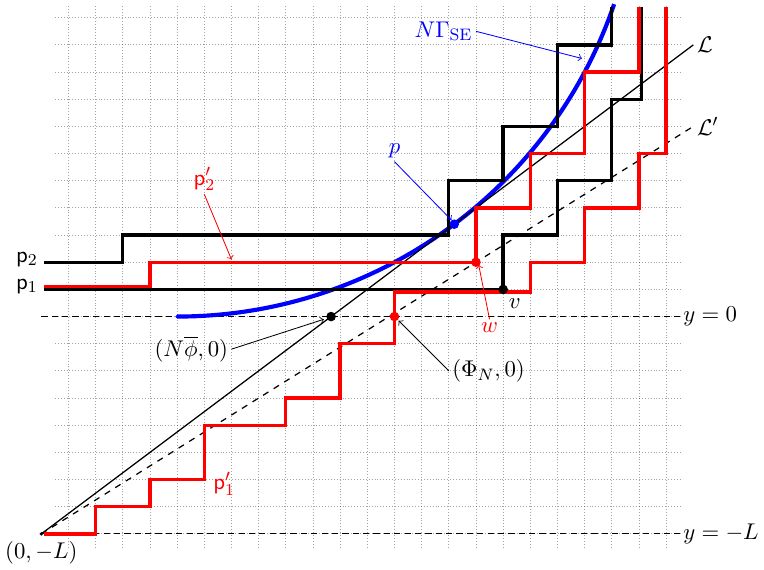}
    \caption{A depiction of an excursion of $\sfp_1$ south-east of $N\Gamma_\SE$. Here $v \in \sfp_1$, $(\Phi_N,0)$ is close to $\mathcal{L}'$, and $\sfp_1$ and $\sfp_2$ are close to each other. This forces $\Phi_N$ to be far from $N \overline{\phi}$.}
    \label{fig:se_coupling}
\end{figure}
    \item 
    \emph{If $v$ lies far north-west of $N\Gamma_\SE$.} Consider again the event that $\sfp_1$ visits $v$. In this case $v$ must lie south-east of $\sfp_2'$ and the trajectory of $\sfp_2'$ avoids a macroscopic neighborhood around $p$, since $p$ lies south-east of $v$; see \Cref{fig:nw_excursion}. Consider a point $w\in \sfp_2' \cap \mathcal{L}'$. Since $\Gamma_\SE$ is strictly convex and $\mathcal{L}$ and $\mathcal{L}'$ are close to each other, the vertex $w$ must lie macroscopically south-east of $N \Gamma_\SE$. Since $\sfp_2' \preceq \sfp_1$ this forces also $\sfp_1$ to have a macroscopic excursion south-east of $N\Gamma_\SE$, which was ruled out in the first case.
    \begin{figure}
    \centering
    \includegraphics[width=0.75\linewidth]{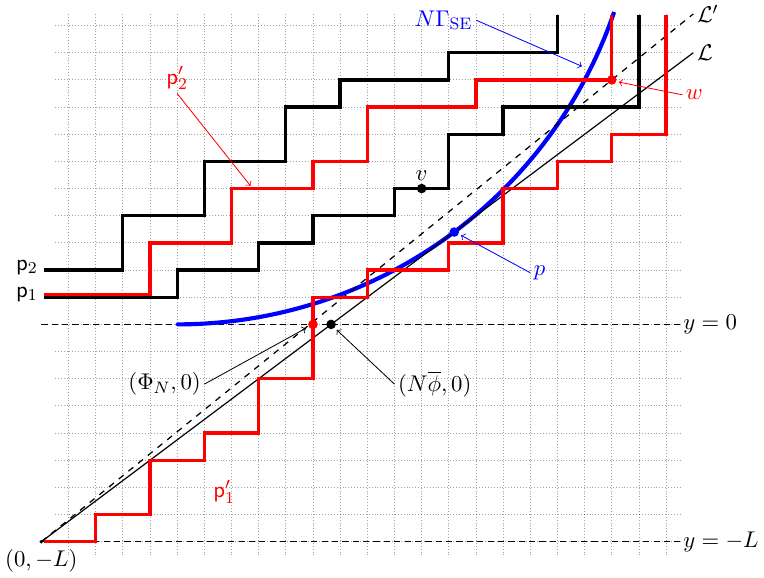}
    \caption{A depiction of an excursion of $\sfp_1$ north-west of $N\Gamma_\SE$. Here $v \in \sfp_1$, $(\Phi_N,0)$ is close to $\mathcal{L}'$, and $\Phi_N$ and $N\overline{\phi}$ are close to each other, which forces $\sfp_2'$ southeast of $N\Gamma_\SE$.}
    \label{fig:nw_excursion}
\end{figure}
\end{enumerate}
The above arguments are made precise in \Cref{prop:SE_convex_envelope,prop:NW_convex_envelope}. 

Once we have established concentration of the path $\sfp_1$ around the south-east arc $N\Gamma_\SE$, we  will conclude the proof \Cref{thm:main_intro} by using symmetries of the six-vertex model described in \Cref{prop:symmetries_of_curve}. Combining these symmetries one can transform bijectively each of the frozen regions into a south-east frozen region, possibly swapping the vertex weights $\pzca, \pzcb$. Importantly, such permutation of weights preserves our condition \eqref{eq:monotonic_parameters}. Then, concentration of $\sfp_1$ around $N\Gamma_\SE$ yields concentration of the boundaries of the frozen regions around the full arctic curve $N\Gamma$.

\section{Preliminaries on the six-vertex model} \label{sect:preliminaries}

\subsection{Generalities on lattices}

We view $\mathbb{Z}^2$ as a graph with up-right directed edges connecting vertices at Euclidean distance 1. For any vertex $v \in \mathbb{Z}^2$, its south, west, north and east edges are denoted by
\begin{equation}
    \south(v) = (v-\mathbf{e}_2,v),
    \quad
    \west(v) = (v-\mathbf{e}_1,v),
    \quad
    \north(v) = (v,v+\mathbf{e}_2),
    \quad
    \east(v) = (v,v+\mathbf{e}_1).
\end{equation}
The faces of $\mathbb{Z}^2$ will be identified with points in the dual lattice $(\mathbb{Z}')^2$, where $\mathbb{Z}' = \frac{1}{2}+\mathbb{Z}$. Given a face $f = v+ \frac{\mathbf{e}_1}{2} + \frac{\mathbf{e}_2}{2} \in (\mathbb{Z}')^2$ its south, west, north and east surrounding edges are denoted by
\begin{equation}\label{eq:edges_around_a_face}
    \begin{alignedat}{2}
        &e_\south(f) = (v,v+\mathbf{e}_1), 
        \qquad
        &&e_\west(f) = (v,v+\mathbf{e}_2),
        \\
        &e_\north(f) = (v+\mathbf{e}_2,v+\mathbf{e}_1+\mathbf{e}_2),
        \qquad
        &&e_\east(f) = (v+\mathbf{e}_1,v+\mathbf{e}_1+\mathbf{e}_2).
    \end{alignedat}
\end{equation}

For any subset $D \subset \mathbb{Z}^2$, the set of its edges with at least one endpoint in $D$ is denoted by
\[
    E(D) = \left\{ (u,v) \in \mathbb{Z}^2\times \mathbb{Z}^2 : v-u \in \{\mathbf{e}_1, \mathbf{e}_2\} \text{ and } \{u,v\} \cap D \neq \varnothing   \right\}.
\]
The boundary edges of $D$ are those having a single endpoint in $D$ and they are denoted by
\[
    \partial E(D) = E(D) \cap E(D^{\mathrm{c}}).
\]
The set of faces of $D$ consists of all faces of $\mathbb{Z}^2$ having one of the surrounding vertices in $D$. We identify this set by
\[
    F(D) = \left\{ f \in (\mathbb{Z}')^2 : \# \left( \left\{ f \pm \frac{\mathbf{e}_1}{2} \pm \frac{\mathbf{e}_2}{2}  \right\} \cap D \right) >0 \right\}.
\]
The set of boundary faces is defined as
\[
    \partial F(D) = F(D) \cap F(D^{\mathrm{c}}).
\]

Recall the notation introduced in \Cref{subs:intro_arctic_curve} for the quadrants $\SE(v), \NE(v), \NW(v), \SW(v)$ with origin a vertex $v \in \mathbb{R}^2$ For any $A\subseteq \mathbb{R}^2$ its south-east region is defined as
\[
    \SE(A) = \bigcup_{a\in A} \SE(a).  
\]
A similar definition is given for the regions $\SW(A), \NW(A), \NE(A)$.

Given two lattice points $u,v \in \mathbb{Z}^2$ with $v \in \NE(u)$ define the rectangular lattice
\[
    \mathsf{Rect}(u,v) = \NE(u) \cap \SW(v) \cap \mathbb{Z}^2.
\]
If $u=(u_x,u_y),v=(v_x,v_y)$, the \emph{width} $W$ of the rectangle $\sfR$ is $W=v_x-u_x+1$ and its \emph{height} is $H=v_y-u_y+1$: in other words the rectangle $\sfR$ has $W$ columns and $H$ rows. We divide the boundary edges $\partial E(\sfR)$ into two sets, each containing $H+W$ edges. The set $\partial_{\SW} E(\sfR)$ contains edges on the west and south side of $\sfR$, while the set $\partial_{\NE} E(\sfR)$ contains edges on the north and east side.

\subsection{Six-vertex model configurations, height functions and directed paths} \label{subs:6VM_height_paths}

Given a finite connected domain $D \subset \mathbb{Z}^2$, a six-vertex model configuration $\sfC$ on $D$ is an assignment
\[
     \sfC : E(D) \to \{0,1\},
\]
such that
\begin{equation} \label{eq:six_vertex_condition}
    \sfC\bigl( \south(v) \bigr) + \sfC\bigl( \west(v) \bigr) = \sfC\bigl( \north(v) \bigr) + \sfC\bigl( \east(v) \bigr),
    \qquad
    \text{for all } v \in D.
\end{equation}
With a slight abuse of notation we will use the shorthand
\begin{equation} \label{eq:vertex_conf}
    \mathsf{C}(v) = \Bigl( \sfC \bigl( \south(v) \bigr), \sfC \bigl( \west(v) \bigr), \sfC \bigr( \north(v) \bigl) , \sfC \bigl( \east(v) \bigr)  \Bigr)
\end{equation}
to denote the edge configuration around a vertex $v$. We denote the set of six-vertex model configuration on $D$ by 
\begin{equation}
    \mathrm{Conf}(D) = \left\{ \mathsf{C} : E(D) \to \{0,1\} \text{ such that } \eqref{eq:six_vertex_condition} \text{ holds} \right\}
\end{equation}
and for any $b: \partial E(D) \to \{0,1\}$ we denote the set of configurations with boundary conditions $b$ by 
\begin{equation}
    \mathrm{Conf}(D;b) = \left\{ \mathsf{C} \in \mathrm{Conf}(D) \text{ such that } \sfC(e) = b(e) \text{ for all } e\in \partial E(D)  \right\}.
\end{equation}

\medskip
A six-vertex model configuration $\mathsf{C}$ on a simply connected sublattice $D\subset \mathbb{Z}^2$ is equivalently encoded by a \emph{height function}
\begin{equation}
    h_{\sfC} : F(D) \to \mathbb{Z},
\end{equation}
defined imposing
\begin{equation}
    h_{\sfC}(f) - h_{\sfC}(f+\mathbf{e}_1) = \mathsf{C} \bigl(e_\east(f)\bigr)
    \qquad
    \text{and}
    \qquad
    h_{\sfC}(f+\mathbf{e}_2) - h_{\sfC}(f) = \mathsf{C} \bigl(e_\north(f) \bigr),
\end{equation}
with the first identity imposed whenever $e_\east(f)\in E(D)$ and the second whenever $e_\north(f) \in E(D)$. Clearly, any two height functions differing by a global shift encode the same six-vertex model configuration. When the six-vertex model configuration $\sfC$ is defined on a rectangular lattice $\sfR = \mathsf{Rect}(u,v)$ we will normalize the height function assigning to it value 0 at the bottom right face of the lattice 
\begin{equation} \label{eq:height_normalization}
    h_\sfC \left( v_x + \frac{1}{2}, u_y - \frac{1}{2} \right) = 0.
\end{equation}
In this way the height function $h_{\sfC}(f)$ simply counts the number of occupied edges along the path $f \to (v_x + \frac{1}{2},f_y) \to \left( v_x + \frac{1}{2}, u_y - \frac{1}{2} \right)$.

\medskip

When the domain $D$ is a rectangle $\sfR =\mathsf{Rect}(u,v) \subset \mathbb{Z}^2$, we can encode a six-vertex model configuration $\sfC$ by an ensemble of up-right directed paths originating at the south-west boundary and terminating at the north-east boundary of $\sfR$. An \emph{up-right directed path} on $\sfR$ is a sequence of vertices $\sfp = (v_0,\dots, v_L)$ such that $v_i - v_{i-1} \in \{ \mathbf{e}_1, \mathbf{e}_2 \}$ for all $i \in [\![1,\dots, L]\!]$, whose first edge $(v_0,v_1)$ belongs to $\partial_{\SW}E(D)$ and whose last edge $ (v_{L-1},v_L)$ belongs to $\partial_{\NE}E(D)$. Notice that our convention assumes $v_0,v_L\notin \sfR$. 

Let $h_\sfC : F(\sfR) \to \mathbb{Z}$ be the height function associated to $\sfC$ and normalized as in \eqref{eq:height_normalization}. From $h_\sfC$ we construct the path ensemble $\sfP = (\sfp_1,\dots,\sfp_n)$ corresponding to $\sfC$ taking $\sfp_k$ as the set directed edges separating the regions $\{f:h_\sfC(f) = k\}$ and $\{f:h_\sfC(f) = k-1\}$, for $k=1,\dots,n$. 

Such an ordered collection of paths $\sfP = (\sfp_1,\dots,\sfp_n)$ is called a \emph{directed up-right path configuration} on $\sfR$. It is clear that paths $\sfp_i$ and $\sfp_j$ can share vertices but not edges if $i\neq j$. 

\medskip

\begin{figure}
    \centering
    \includegraphics[width=0.35\linewidth]{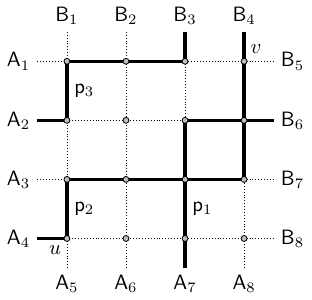}
    \qquad
    \includegraphics[width=0.35\linewidth]{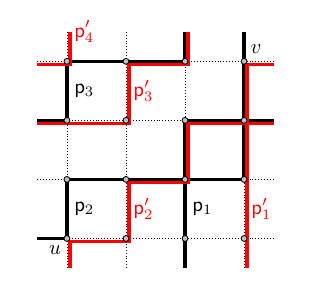}
    \caption{In the left panel an example of an up-right path ensemble $\sfP$ in $\mathsf{Rect}(u,v)$. The boundary values are $\sfA = (0,1,0,1,0,0,1,0)$ and $\sfB=(0,0,1,1,0,1,0,0)$. In the right panel two overlayed path ensembles $\sfP \preceq \sfP'$.}
    \label{fig:lattice_example}
\end{figure}

Boundary conditions for six-vertex model configurations $\sfC$ on the rectangle $\sfR$ can be encoded by two of arrays $\sfA,\sfB \in \{0,1\}^{W+H}$, where $W$ and $H$ are the width and height of $\sfR$; see \Cref{fig:lattice_example}, left panel. Enumerating boundary edges from north-west to south-east
\[
    \partial_\SW E(\sfR) = \{e_1,\dots,e_{H+W}\},
    \qquad
    \partial_\NE E(\sfR) = \{e_1',\dots,e_{H+W}'\},
\]
we set
\[
    \sfA = \bigl( \sfC(e_1),\dots, \sfC(e_{H+W}) \bigr)
    \qquad
    \text{and}
    \qquad
    \sfB = \bigl( \sfC(e_1'),\dots, \sfC(e_{H+W}') \bigr).
\]
The total number of paths in the ensemble is then $|\sfA|=|\sfB|$ where
\[
    |\sfA| = \sum_{i=1}^{W+H} \sfA_i. 
\]

The set of directed up-right path configurations $\sfP$ on $\sfR$ is denoted by
\begin{equation}
    \mathcal{P}(\sfR),
\end{equation}
while that of up-right path configurations with boundary conditions $(\sfA,\sfB)$ is denoted by
\[
    \mathcal{P}(\sfR; \sfA, \sfB).
\]
We say that the pair $(\sfA, \sfB)$ is admissible if $\mathcal{P}(\sfR; \sfA, \sfB)$ is non-empty.

\subsection{Six-vertex model Gibbs measure}

Fix parameters
\begin{equation}
    \pzca, \pzcb, \pzcc > 0
\end{equation}
and assign to local vertex configurations $(\south,\west,\north,\east)$ the Gibbs weights $\wt(\south,\west,\north,\east)$ as in \Cref{fig:vertex_weghts}. That is
\begin{equation}
    \begin{split}
        &\wt(1,1,1,1) = \wt(0,0,0,0) = \pzca,
        \\
        & \wt(0,1,0,1)= \wt(1,0,1,0) = \pzcb,
        \\
        & \wt(0,1,1,0)= \wt(1,0,0,1) = \pzcc.
    \end{split}
\end{equation}
Let $\sfR\subset \mathbb{Z}^2$ be a rectangular lattice. For admissible boundary data $(\sfA,\sfB)$ on $\sfR$ and any six-vertex model configuration $\sfC \in \mathrm{Conf}(\sfR;\sfA,\sfB)$, we define the weight
\begin{equation}
    \wt (\sfC) = \prod_{v \in \sfR} \wt \bigl( \sfC(v) \bigr)
\end{equation}
and the partition function
\begin{equation}
    Z(\sfR;\sfA,\sfB) = \sum_{\sfC \in \mathrm{Conf}(\sfR;\sfA,\sfB)} \wt(\sfC).
\end{equation}
The \emph{six-vertex model Gibbs measure} is the probability measure on random six-vertex model configurations with mass
\begin{equation}
    \mathbb{P}_{\sfR;\sfA,\sfB} \left[ \sfC \right] =\frac{\wt(\sfC)}{Z(\sfR;\sfA,\sfB)}, 
    \qquad
    \text{for all } \sfC\in \mathrm{Conf}(\sfR;\sfA,\sfB).
\end{equation}

The six-vertex model Gibbs measure satisfies the \emph{spatial Gibbs property}. Let $\sfR' \subseteq \sfR$ be two rectangular lattices and let $\sfC \sim \mathbb{P}_{\sfR;\sfA,\sfB}$. Then, we have
\begin{equation}
    \mathbb{P}_{\sfR;\sfA,\sfB}
    \left[
        \sfC\big|_{\sfR'} = \sfC'
        \,\middle|\,
         \sfC\big|_{\sfR\setminus \sfR'}
    \right]
    =
    \mathbb{P}_{\sfR';\sfA',\sfB'}[\sfC'],
\end{equation}
for all $\sfC' \in \mathrm{Conf}(\sfR';\sfA',\sfB')$, where $(\sfA',\sfB')$ are the boundary conditions induced on $\sfR'$ by the larger configuration $\sfC$. In other words, conditional on the configuration outside of $\sfR'$, the restriction of $\sfC$ to $\sfR'$ has the law of the six-vertex model with boundary conditions $(\sfA',\sfB')$.

By the correspondence between six vertex model configurations, height functions and up-right path ensembles described in \Cref{subs:6VM_height_paths}, the Gibbs measure $\mathbb{P}_{\sfR;\sfA,\sfB}$ induces a probability measure on height functions (normalized as in \eqref{eq:height_normalization}) as well as on up-right path ensembles. We will not introduce additional notation to denote these probability measures.

\subsection{Domain wall boundary conditions and symmetries}

\begin{definition}[Domain-wall boundary conditions]
    For $N \ge 1$ let $\Lambda_N$ denote the $N\times N$ square lattice as
    \begin{equation} \label{eq:Lambda_N}
        \Lambda_N = \mathsf{Rect}\bigl( (1,1), (N,N)  \bigr).
    \end{equation}
    A six-vertex model configuration has \emph{domain-wall boundary conditions} if all west and north boundary edges are occupied and all south and east boundary edges are empty. In such case the boundary occupation values $(\sfA,\sfB)$ are
    \[
        \sfA = \sfB = (1^N , 0^N).
    \]
    We denote the set of corresponding up-right path ensembles by 
    \[
        \mathcal{P}_{\mathrm{DW}} (\Lambda_N)
    \]
    and the Gibbs measure with Boltzmann vertex weights $\pzca, \pzcb, \pzcc$ by 
    \[
        \mathbb{P}^{\mathrm{DW}}_{N;\pzca,\pzcb,\pzcc}.
    \]
    We will often suppress the dependence on the weights from the notation.
\end{definition}

\begin{definition}[Augmented domain-wall boundary conditions]
    For integers $N \ge 1$ and $L\ge 0$ let $\Lambda_{N,L}$ be the rectangular lattice 
    \begin{equation} \label{eq:Lambda_N_L}
        \Lambda_{N,L} = \mathsf{Rect}\bigl( (1,-L), (N+1,N)  \bigr).
    \end{equation} 
    A six-vertex model configuration on $\Lambda_{N,L}$ has \emph{augmented domain wall boundary conditions} if the boundary occupation values $(\sfA,\sfB)$ are
    \[
        \sfA = (1^N,0^L,1,0^{N+1}),
        \qquad
        \sfB = (1^{N+1},0^{N+L+1}).
    \]
    See \Cref{fig:dwbc_and_augdwbc}, right panel, for an example. We denote the set of corresponding up-right path ensembles by 
    \[
        \mathcal{P}_{\mathrm{augDW}} (\Lambda_{N,L})
    \]
    and the Gibbs measure with Boltzmann vertex weights $\pzca, \pzcb, \pzcc$ by 
    \[
        \mathbb{P}^{\mathrm{augDW}}_{N,L;\pzca,\pzcb,\pzcc}.
    \]
    We will often suppress the dependence on the weights from the notation.
\end{definition}

Next we describe two transformations that preserve domain wall boundary conditions and that are well behaved with respect to the six-vertex model Gibbs measure. These will be relevant in \Cref{subs:remaining_branches} to transport statistical properties of six-vertex model configurations across sub-regions of the square lattice $\Lambda_N$.

\begin{definition} \label{def:antidiag_reflection}
    The \emph{anti-diagonal reflection} $\mathrm{AD}: \sfC \to \sfC'$ reflects the edge values of the configuration $\sfC$ across the line $x+y = N+1$. It is defined by
\[
    \sfC'(N+1-y,N+1-x) = (\east,\north,\west,\south),
    \quad
    \text{where}
    \quad
    \sfC(x,y) = (\south,\west,\north,\east),
    \quad
    \text{for all } (x,y) \in \Lambda_N.
\]
\end{definition}

\begin{definition} \label{def:hcvr}
    The \emph{horizontal complementation -- vertical reflection} map $\mathrm{HCVR}: \sfC \to \sfC'$ first complements the occupation of every horizontal edge and subsequently reflects the resulting configuration across the vertical line $x=\frac{N+1}{2}$. It is defined by
    \[
        \sfC'(N+1-x,y) = (\south,1-\east,\north,1-\west),
        \quad
        \text{where}
        \quad
        \sfC(x,y) = (\south,\west,\north,\east),
        \quad
        \text{for all } (x,y) \in \Lambda_N.
    \]
\end{definition}

\begin{figure}
    \centering
    \includegraphics[width=.8\linewidth]{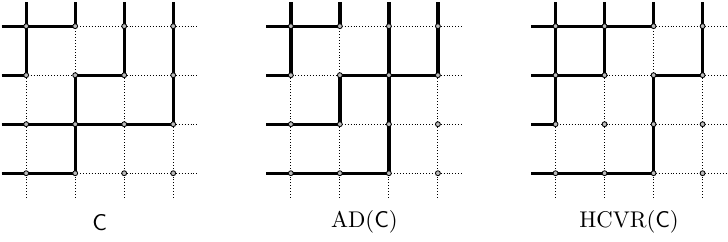}
    \caption{A six-vertex model configuration $\sfC$ on $\Lambda_4$ with domain-wall boundary conditions and its image under $\mathrm{AD}$ and $\mathrm{HCVR}$}
    \label{fig:lattice_symmetries}
\end{figure}

An example of the action of the maps $\mathrm{AD}$ and $\mathrm{HCVR}$ is given in \Cref{fig:lattice_symmetries}

\begin{proposition} \label{prop:symmetries_of_curve}
    For any six-vertex model configuration $\sfC$ on $\Lambda_N$ with domain-wall boundary conditions, we have 
    \begin{equation} \label{eq:symmetry_AD}
        \mathbb{P}^{\mathrm{DW}}_{N;\pzca,\pzcb,\pzcc}[ \mathrm{AD}(\sfC) ] = \mathbb{P}^{\mathrm{DW}}_{N;\pzca,\pzcb,\pzcc}[ \sfC ]
    \end{equation}
    and
    \begin{equation} \label{eq:symmetry_HCVR}
        \mathbb{P}^{\mathrm{DW}}_{N;\pzca,\pzcb,\pzcc} [ \mathrm{HCVR}(\sfC) ] = \mathbb{P}^{\mathrm{DW}}_{N;\pzcb,\pzca,\pzcc}[ \sfC ] .
    \end{equation}
\end{proposition}
\begin{proof}
    The maps $\mathrm{AD}, \mathrm{HCVR}$ are involutions and as a result they are invertible. The map $\mathrm{AD}$ preserves $\pzca$-vertices, $\pzcb$-vertices and $\pzcc$-vertices. As a result we have
    \begin{equation}
        \wt (\mathrm{AD}(\sfC) ) = \wt(\sfC),
    \end{equation}
    which shows \eqref{eq:symmetry_AD}.
    On the other hand the map $\mathrm{HCVR}$ turns $\pzca$-vertices into $\pzcb$-vertices while preserving $\pzcc$-vertices. This implies that
    \begin{equation}
        \wt (\mathrm{HCVR}(\sfC) ) = \wt(\sfC)\big|_{\pzca  \leftrightarrow \pzcb}.
    \end{equation}
    The above equality, along with the fact that $\mathrm{HCVR}$ is an involution, also implies that the partition function is symmetric with respect to the permutation of $\pzca$ and $\pzcb$ and as a result \eqref{eq:symmetry_HCVR} holds.
\end{proof}

\section{Glauber dynamics and monotonicity}

\subsection{Partial order on path ensembles and boundary conditions} \label{subs:partial_order}

Let $\sfR \subset \mathbb{Z}^2$ be a rectangular lattice. Let $h,h':F(\sfR) \to \mathbb{Z}$ be two admissible height functions normalized to have value zero at the bottom-right face of $\sfR$ as in \eqref{eq:height_normalization}. Let $\sfP, \sfP'$ be the up-right path ensembles associated to $h,h'$. We write
\begin{equation}
    \sfP \preceq \sfP' \qquad \Longleftrightarrow \qquad h \le h'.
\end{equation}
The relation $\preceq$ is a partial order on up-right path ensembles. Given two up-right directed paths $\sfp_1, \sfp_2$ on the same rectangle $\sfR$, we also write
\begin{equation}
    \sfp_1 \preceq \sfp_2
    \qquad
    \Longleftrightarrow
    \qquad
    \sfp_2 \subset \SE(\sfp_1).
\end{equation}
Then the relation $\sfP \preceq \sfP'$ holds if and only if $\sfP = (\sfp_1,\dots, \sfp_m)$, $\sfP' = (\sfp_1',\dots, \sfp_n')$ with $m \le n$ and
\begin{equation}
    \sfp_i \preceq \sfp_i', \qquad \text{for all } i=1, \dots,m.
\end{equation}
See \Cref{fig:lattice_example}, right panel, for a depiction.

The partial order $\preceq$ can be extended also to boundary values. For two boundary conditions $(\sfA,\sfB)$, $(\sfA',\sfB')$ (not necessarily carrying the same number of paths), we write
\begin{equation}
    \begin{split}
        &(\sfA,\sfB) \preceq (\sfA',\sfB') 
        \\
        &
        \Longleftrightarrow
        \quad
        \sum_{i=j}^{H+W} (\sfA_i' -\sfA_i) \ge 0 \quad \text{and} \quad \sum_{i=j}^{H+W} (\sfB_i' -\sfB_i) \ge 0 \quad \text{for all } j \in [\![1,\dots, H+W]\!].
    \end{split}
\end{equation}
Equivalently we have $(\sfA,\sfB) \preceq (\sfA',\sfB')$ if there exist $\sfP \in \mathrm{Conf}(\sfR;\sfA,\sfB)$ and $\sfP' \in \mathrm{Conf}(\sfR;\sfA',\sfB')$ such that $\sfP \preceq \sfP'$.

\subsection{Glauber dynamics}

\begin{figure}
    \centering
    \includegraphics[width=0.45\linewidth]{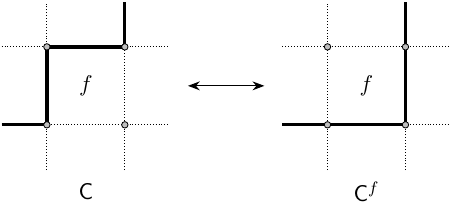}
    \caption{The configurations $\sfC$ and $\sfC^f$ before and after a flip at face $f$.}
    \label{fig:Glauber_flip}
\end{figure}

Fix a rectangular lattice $\sfR \subset \mathbb{Z}^2$ and admissible boundary conditions $(\sfA,\sfB)$. For any internal face $f\in F(\sfR) \setminus \partial F(\sfR)$ recall the notation \eqref{eq:edges_around_a_face} and denote by $e_\south(f), e_\west(f), e_\north(f), e_\east(f)$ the edges around $f$. Given a six vertex model configuration $\mathsf{C}$ on $\sfR$, we say that a face $f$ is \emph{flippable} for $\mathsf{C}$ if
\begin{equation}
    \sfC\bigl( e_\west(f) \bigr) = \sfC\bigl( e_\north(f)\bigr) = 1-
    \sfC\bigl( e_\south(f) \bigr) = 1- \sfC\bigl( e_\east(f)\bigr). 
\end{equation}
In words, a face is flippable if only two of the four edges around $f$ are occupied and they can either the north and west edges or the south and east edges; see \Cref{fig:Glauber_flip}. We define the flipped configuration $\sfC^f$ as
\begin{equation}
    \sfC^f = \sfC \qquad \text{if $f$ is not flippable}     
\end{equation}
and
\begin{equation}
    \sfC^f(e') = 
    \begin{cases}
        \sfC(e')
        \qquad & \text{if } e'\notin \{ e_\south(f), e_\west(f), e_\north(f), e_\east(f) \}, 
        \\
        1-\sfC(e')
        & \text{if } e'\in \{ e_\south(f), e_\west(f), e_\north(f), e_\east(f) \},
    \end{cases}
    \qquad \text{if $f$ is flippable}.
\end{equation}
In other words if a face $f$ is flippable for $\sfC$, the configuration $\sfC^f$ is obtained complementing the edge values around the face $f$ while leaving all other edge values unchanged.

The \emph{Glauber dynamics} is the discrete time Markov chain on the space $\mathrm{Conf}(\sfR;\sfA,\sfB)$ with the following update rule. Let $\sfC_t$ be the six-vertex model configuration at time $t$ and choose uniformly at random a face $f\in F(\sfR) \setminus \partial F(\sfR)$. We set
\begin{equation} \label{eq:Glauber_transition}
    \sfC_{t+1} = 
    \begin{dcases}
        \sfC_t^f \qquad &\text{with probability } \frac{\wt (\sfC^f_t)}{\wt (\sfC_t)+\wt (\sfC^f_t)},
        \\
        \sfC_t \qquad &\text{with probability } \frac{\wt (\sfC_t)}{\wt (\sfC_t)+\wt (\sfC_t^f)}.
    \end{dcases}
\end{equation}
Notice that the transition $\sfC_t \to \sfC_{t+1}$ modifies the configuration only if the face $f$ is flippable.

It is clear by the product form of the weights $\wt(\sfC)$ and by the fact that a flipped configuration $\sfC^f$ differs from $\sfC$ at most only at the four edges around $f$, that the transition probabilities in \eqref{eq:Glauber_transition} only depend on the values of the configurations $\sfC_t$ and $\sfC_t^f$ around the face $f$.

The Glauber dynamics is reversible with respect to the probability measure $\mathbb{P}_{\sfR;\sfA,\sfB}$. It is also irreducible and aperiodic. As a result its unique stationary measure is $\mathbb{P}_{\sfR;\sfA,\sfB}$ and we have convergence for every initial data.

\medskip

By the identification between six vertex model configurations $\sfC$, height functions $h_\sfC$ and up-right path ensembles $\sfP$ on the rectangular lattice $\sfR$ we define the Glauber dynamics also on height functions and up-right path ensembles. If $h : F(\sfR) \to \mathbb{Z}$ is a height function corresponding to a six-vertex model configuration and $f$ is an internal face we define the flipped height 
\[
    h^f = 
    \begin{cases}
        h + \mathbf{1}_{f}
        \qquad
        &\text{if $h + \mathbf{1}_{f}$ is allowed}, 
        \\
        h - \mathbf{1}_{f}
        \qquad
        &\text{if $h - \mathbf{1}_{f}$ is allowed}, 
        \\
        h
        \qquad
        &\text{otherwise}. 
    \end{cases}
\]
If the face $f$ is flippable for the six-vertex model configuration $\sfC$ associated to $h$, then the value of $h$ can be either raised or lowered by 1 at $f$ and the flipped height function $h^f$ is defined accordingly.

Similarly, if $\sfP = (\sfp_1,\dots,\sfp_n)$ is an up-right directed path ensemble on $\sfR$, a face $f$ is flippable for $\sfP$ if one of the paths $\sfp_k$ traverses two edges around $f$, while no other path traverses any of the remaining two edges. We define the flipped configuration 
\[
    \sfP^f = (\sfp_1,\dots, \sfp_{k-1}, \sfp_k^f, \sfp_{k+1}, \dots ,\sfp_n),
\]
where $\sfp_k^f$ is obtained from $\sfp_k$ by re-routing it around the face $f$: if $\sfp_k$ traverses the south and east edges around $f$, then $\sfp_k^f$ traverses the west and north edges and viceversa. In case $f$ is not a flippable face for $\sfP$ we define, as usual $\sfP^f = \sfP$.

By the equivalence between six-vertex model configuration, height functions and up-right path configurations, the local update \eqref{eq:Glauber_transition} also defines the Glauber dynamics on height functions or up-right path ensembles.

\subsection{Height monotonicity of the Glauber dynamics}

In this subsection we state results about monotonicity properties of the Glauber dynamics which will be used throughout the paper. The main result we present is the following bounded-gap preservation property.

\begin{theorem}[Bounded-gap preservation] \label{thm:height_interlacing_preservation}
    Assume that the six-vertex model weights satisfy 
    \begin{equation} \label{eq:monotonicity_condition}
        0<\pzca, \pzcb \le \pzcc.
    \end{equation} 
    Let $\sfR \subset \mathbb{Z}^2$ be a rectangular lattice and let $h,h':F(\sfR) \to \mathbb{Z}$ be two admissible height functions, possibly with different boundary conditions, satisfying
    \begin{equation}
        h \le h' \le h+r,
    \end{equation}
    for some $r \in \mathbb{Z}_{\ge 1}$.
    Then, we can couple two evolutions of the Glauber dynamics $(h_t)_{t\ge 0}$ and $(h_t')_{t\ge 0}$ with initial data $h_0=h$ and $h_0'=h'$ so that
    \begin{equation}
        h_t \le h_t' \le h_t+r,
        \qquad
        \text{for all } t\in \mathbb{Z}_{\ge 0},
    \end{equation}
    almost surely.
\end{theorem}

\begin{corollary}[Height monotonicity] \label{thm:monotonicity_Glauber}
    Assume that the six-vertex model Boltzmann weights satisfy $0<\pzca, \pzcb \le \pzcc$.
    Let $\sfR \subset \mathbb{Z}^2$ be a rectangular lattice and let $h,h':F(\sfR) \to \mathbb{Z}$ be height functions associated to six-vertex model configurations, possibly with different boundary conditions and such that
    \begin{equation}
        h(f) \le h'(f),
        \qquad
        \text{for all } f \in F(\sfR).
    \end{equation}
    Then, we can couple two evolutions of the Glauber dynamics $(h_t)_{t\ge 0}$ and $(h_t')_{t\ge 0}$ with inital data $h_0=h$ and $h'_0=h'$ so that
    \begin{equation}
        h_t(f) \le h'_t(f),
        \qquad
        \text{for all } f \in F(\sfR)
        \text{ and all } t\in \mathbb{Z}_{\ge 0},
    \end{equation}
    almost surely.
\end{corollary}

Monotone couplings for the ice-model (i.e. $\pzca=\pzcb=\pzcc=1$) were established by Aggarwal in \cite{aggarwal2020arctic}. They are also a fundamental tool in \cite{corwin2014brownian,CorwinHammond2013} in their study of KPZ and parabolic Airy line ensembles. For general Boltzmann weights $0<\pzca,\pzcb \le \pzcc$, the local conditional monotonicity of \Cref{lem:Glauber_monotonicity_2_by_2} below, which is used in our proof, appears in \cite{Duminil_copin_et_al_Delocalization_6VM} (see Section 2.2 and Appendix A.2). There, the calculations are reported only for the case $\pzca = \pzcb =1 , \pzcc \ge 1$, although the authors notice the extension to $0<\pzca,\pzcb \le \pzcc$. For general weights $0<\pzca,\pzcb\le \pzcc$, Glazman and Peled \cite{GlazmanPeled} established FKG inequality and stochastic monotonicity of the height function with respect to the boundary conditions. Combining the local monotonicity with invariance of the Glauber update rules under additive shift yields our \Cref{thm:height_interlacing_preservation}. We have not found this bounded-gap preservation explicitly formulated in literature and we report the proof below for completeness.

We use the following preliminary result.

\begin{lemma} \label{lem:Glauber_monotonicity_2_by_2}
    Let $\sfR = [\![ 1,2 ]\!] \times [\![ 1,2 ]\!]$ be the $2 \times 2$ square lattice and let $h,h':F(\sfR) \to \mathbb{Z}$ be height functions associated to six-vertex model configurations such that $h\le h'$. Let $\overline{h}, \overline{h}'$ be the evolutions of $h,h'$ under one time step of the Glauber dynamics. Then, if Boltmann weights $\pzca, \pzcb, \pzcc$ satisfy \eqref{eq:monotonicity_condition}, we can couple $\overline{h}, \overline{h}'$ so that $\overline{h} \le \overline{h}'$.
\end{lemma}

\begin{figure}
        \centering
        \includegraphics[width=0.2\linewidth]{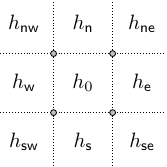}
        \qquad \qquad
        \includegraphics[width=0.2\linewidth]{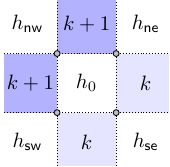}
        \caption{In the left panel a $2 \times 2$ square lattice and the values of the height function $h$ on its faces. In the right panel the only choice of values $h_\south, h_\west, h_\north, h_\east$ which allow $h_0$ freedom to take two distinct values $k$ and $k+1$.}
        \label{fig:2by2_lattice}
    \end{figure}

\begin{proof}
    Call $f_0 = \left( \frac{3}{2}, \frac{3}{2} \right)$ the unique internal face of $F(\sfR)$. The Glauber dynamics on $\sfR$ can only update the value of a height function at $f_0$. Call $h_0, h_\south, h_\west, h_\north, h_\east$ the values of the height $h$ at faces of $\sfR$ adjacent to $f_0$ as in \Cref{fig:2by2_lattice}, left panel. Define also the analogous quantities $h_0', h_\south', h_\west', h_\north', h_\east'$ for the height $h'$. Conditional on the values $h_\south, h_\west, h_\north, h_\east$ the value $h_0$ lies in the interval $[\![\ell,u]\!]$ where 
    \begin{equation} \label{eq:interval_l_u}
        \ell = \max \left\{ h_\south, h_\west -1, h_\north -1, h_\east \right\},
        \quad
        u = \min \left\{ h_\south+1, h_\west, h_\north, h_\east+1 \right\}
        \quad
        \text{and}
        \quad
        u-\ell \in \{0,1\}.
    \end{equation}
    Similarly we have $h_0' \in [\![\ell',u']\!]$ where $\ell',u'$ are defined as in \eqref{eq:interval_l_u}.
    If $u \le \ell'$ then the Glauber dynamics necessarily preserves the ordering between heights as the range of $h_0$ is below that of $h_0'$. Therefore we focus on the case $u > \ell'$, which is only possible if $u = \ell' + 1$ and which implies
    \begin{equation} \label{eq:max_h_prime_and_min_h}
        \max \left\{ h_\south'+1, h_\west', h_\north', h_\east'+1 \right\} = \min \left\{ h_\south+1, h_\west, h_\north, h_\east+1 \right\}.
    \end{equation}
    Since $h\le h'$, the relation \eqref{eq:max_h_prime_and_min_h} implies
    \begin{equation}
        h_\south' = h_\south, 
        \qquad
        h_\west' = h_\west,
        \qquad
        h_\north' = h_\north,
        \qquad
        h_\east' = h_\east.
    \end{equation}
    Out of these conditions, the only ones where the Glauber dynamics can produce a nontrivial flip are when 
    \begin{equation}
        h_\south' = h_\south = h_\east' = h_\east = k
        \qquad
        \text{and}
        \qquad
        h_\west' = h_\west = h_\north' = h_\north = k+1,
    \end{equation}
    for some $k \in \mathbb{Z}$, as depicted in \Cref{fig:2by2_lattice}, right panel. We now aim to show that
    \begin{equation}
        \mathbb{P} \left[ \overline{h} (f_0) = k+1 \middle| h \right]
    \end{equation}
    is an increasing function of the corner height values $h_{\mathsf{sw}}, h_{\mathsf{nw}}, h_{\mathsf{ne}}, h_{\mathsf{se}}$ (see \Cref{fig:2by2_lattice}, left panel). Denote by $W_\mathsf{sw}(h_0|h_\mathsf{sw})$ the Boltzmann vertex weight of the edge configuration around the vertex $(1,1)$ as a function of $h_0, h_\mathsf{sw}$ with $h_\south=k$ and $h_\west=k+1$ fixed. More precisely set
    \begin{equation}
        W_\mathsf{sw}(h_0|h_\mathsf{sw}) = \wt \left( h_\mathsf{sw} - k, k+1 - h_\mathsf{sw}, k+1-h_0,h_0-k  \right).
    \end{equation}
    Define the analogous quantities
    \begin{equation}
        W_{\mathsf{nw}}(h_0|h_\mathsf{nw}), \quad  W_{\mathsf{ne}}(h_0|h_\mathsf{ne}),
        \quad
        W_{\mathsf{se}} (h_0|h_\mathsf{se}).
    \end{equation}
    A check of all 8 possibilities shows that the ratio
    \begin{equation}
        \frac{W_\mathsf{x}(k+1|h_\mathsf{x})}{W_\mathsf{x}(k|h_\mathsf{x})}
        \qquad
        \text{is weakly increasing in } h_\mathsf{x}
        \text{ for } \mathsf{x} \in \{ \mathsf{sw}, \mathsf{nw}, \mathsf{ne}, \mathsf{se} \}.
    \end{equation}
    For instance for the south-west corner such check is
    \begin{equation}
        \begin{split}
           &\frac{W_\mathsf{x}(k+1|h_\mathsf{x}=k)}{W_\mathsf{x}(k|h_\mathsf{x}=k)}
           =
           \frac{
                \wt
                \left( 
                    \begin{tikzpicture}[baseline=-.1cm]
                        \draw[densely dotted] (-.5,0) --++ (1,0);
                        \draw[densely dotted] (0,-.5) --++ (0,1);
                        \node[] at (-.5,.35) {\scriptsize $k+1$};
                        \node[] at (-.5,-.3) {\scriptsize $k$};
                        \node[] at (.5,.35) {\scriptsize $k+1$};
                        \node[] at (.5,-.3) {\scriptsize $k$};
                        \draw[ultra thick] (-.5,0) --++ (1,0);
                        \draw[fill=lightgray] (0,0) circle(.05cm);
                    \end{tikzpicture} 
                \right)}
            {\wt
                \left( 
                    \begin{tikzpicture}[baseline=-.1cm]
                        \draw[densely dotted] (-.5,0) --++ (1,0);
                        \draw[densely dotted] (0,-.5) --++ (0,1);
                        \node[] at (-.5,.35) {\scriptsize $k+1$};
                        \node[] at (-.5,-.3) {\scriptsize $k$};
                        \node[] at (.5,.35) {\scriptsize $k$};
                        \node[] at (.5,-.3) {\scriptsize $k$};
                        \draw[ultra thick] (-.5,0) --++ (.5,0) --++ (0,.5);
                        \draw[fill=lightgray] (0,0) circle(.05cm);
                    \end{tikzpicture}                   
                \right)}
            = \frac{\pzcb}{\pzcc} 
            \\
            &
            \qquad
            \qquad
            \qquad
            \le \frac{W_\mathsf{x}(k+1|h_\mathsf{x}=k+1)}{W_\mathsf{x}(k|h_\mathsf{x}=k+1)}
            =
            \frac{
                \wt
                \left( 
                    \begin{tikzpicture}[baseline=-.1cm]
                        \draw[densely dotted] (-.5,0) --++ (1,0);
                        \draw[densely dotted] (0,-.5) --++ (0,1);
                        \node[] at (-.5,.35) {\scriptsize $k+1$};
                        \node[] at (-.5,-.3) {\scriptsize $k+1$};
                        \node[] at (.5,.35) {\scriptsize $k+1$};
                        \node[] at (.5,-.3) {\scriptsize $k$};
                        \draw[ultra thick] (0,-.5) --++ (0,.5) --++ (.5,0);
                        \draw[fill=lightgray] (0,0) circle(.05cm);
                    \end{tikzpicture} 
                \right)}
            {\wt
                \left( 
                    \begin{tikzpicture}[baseline=-.1cm]
                        \draw[densely dotted] (-.5,0) --++ (1,0);
                        \draw[densely dotted] (0,-.5) --++ (0,1);
                        \node[] at (-.5,.35) {\scriptsize $k+1$};
                        \node[] at (-.5,-.3) {\scriptsize $k+1$};
                        \node[] at (.5,.35) {\scriptsize $k$};
                        \node[] at (.5,-.3) {\scriptsize $k$};
                        \draw[ultra thick] (0,-.5) --++ (0,1);
                        \draw[fill=lightgray] (0,0) circle(.05cm);
                    \end{tikzpicture}                   
                \right)}
            =
            \frac{\pzcc}{\pzcb}.
        \end{split}
    \end{equation}
    As a result the Glauber transition probability
    \begin{equation}
        \mathbb{P} \left[ \overline{h}(f_0) = k+1 \middle| h \right] = \left(1+ \prod_{\mathsf{x} \in \{ \mathsf{sw}, \mathsf{nw}, \mathsf{ne}, \mathsf{se} \}} \frac{W_\mathsf{x}(k|h_\mathsf{x})}{W_\mathsf{x}(k+1|h_\mathsf{x})} \right)^{-1}
    \end{equation}
    is weakly increasing in $h_\mathsf{sw}, h_\mathsf{nw}, h_\mathsf{ne}, h_\mathsf{se}$. This immediately implies that we can couple $\overline{h}(f_0)$ and $\overline{h}'(f_0)$ so that $\overline{h}(f_0) \le \overline{h}'(f_0)$, completing the proof. 
\end{proof}

\begin{proof}[Proof of \Cref{thm:height_interlacing_preservation}]
    Denote by $\overline{h}$ the one time step update of the height $h$ under the Glauber dynamics. A basic consequence of \Cref{lem:Glauber_monotonicity_2_by_2} is that the CDF of the value of $\overline{h}$ at an arbitrary face $f \in F(\sfR)$, conditional to $h$ and on the face $f$ selected for the flip
    \begin{equation}
        \mathbb{P}\left[\overline{h}(f) \le H \middle| h,f \right]
    \end{equation}
    is a weakly decreasing function of $h$. Alternatively, the quantile function
    \begin{equation}
        Q_f[h](u) = \inf\left\{ H \in \mathbb
        {R}: \mathbb{P}\left[\overline{h}(f) \le H \middle| h ,f \right] \ge u \right\},
    \end{equation}
    is a weakly increasing function of $h$. As a result, if $h \le h' \le h+r$, we have
    \begin{equation} \label{eq:quantile_sandwich}
        Q_f[h](u) \le Q_f[h'](u) \le Q_f[h+r](u) = Q_f[h](u)+r.
    \end{equation}
    In the last equality we used the fact that the Glauber update transition probabilities only depend on relative values of the height $h$ among different faces and rigidly shifting $h$ by a constant $r$ also shifts the update $\overline{h}$ by $r$ in law. Using the inequalities \eqref{eq:quantile_sandwich} we can couple the Glauber dynamics $(h_t)_{t\ge 0}$, $(h_t')_{t\ge 0}$ with initial conditions $h_0=h$, $h_0'=h'$. By induction, assume that at time $t \ge 0$ we have $h_t \le h_t' \le h_t +r$. Sample $f \in F(\sfR) \setminus \partial F(\sfR)$ uniformly at random and a uniform random variable $U \sim \mathrm{Unif}[0,1]$. Then we update the values of $h_t,h_t'$ at face $f$ setting 
    \begin{equation}
        h_{t+1}(f) = Q_f[h_t](U)
        \qquad
        \text{and}
        \qquad
        h_{t+1}'(f) = Q_f[h_t'](U)
    \end{equation}
    and leaving the values at remaining faces unchanged. By \eqref{eq:quantile_sandwich} also the updated heights satisfy $h_{t+1} \le h_{t+1}' \le h_{t+1}+r$ and by induction the same inequality holds at all times, concluding the proof.
\end{proof}

\subsection{Monotonic coupling for path ensembles}

\begin{corollary} \label{cor:monotonicity_Glauber_paths}
    Let $0<\pzca, \pzcb \le \pzcc$. Let $\sfR\subset \mathbb{Z}^2$ and let $\sfP \preceq \sfP'$ be up-right path ensemble on $\sfR$. Then we can couple two evolutions of the Glauber dynamics $(\sfP_t)_{t\ge 0}$ and $(\sfP_t')_{t\ge 0}$ with initial data $\sfP_0= \sfP$ and $\sfP_0'=\sfP'$ such that $\sfP_t \preceq \sfP'_t$ for all $t \in \mathbb{Z}_{\ge 0}$ almost surely.
\end{corollary}
    
\begin{proof}
    Up-right path ensembles on $\sfR$ are encoded by height functions normalized to take value zero on the bottom-right face as in \eqref{eq:height_normalization}. Then, the claim is an elementary consequence of \Cref{thm:monotonicity_Glauber}.
\end{proof}

\begin{theorem}[Monotonic path coupling] \label{thm:monotonic_path_coupling}
    Let $0<\pzca, \pzcb \le \pzcc$. Let $\sfR \subset \mathbb{Z}^2$ be a rectangular lattice and let $(\sfA,\sfB) \preceq (\sfA',\sfB')$ be admissible boundary conditions such that $|\sfA| = m \le n = |\sfA'|$. Then we can couple up right directed path ensembles
    \begin{equation}\label{eq:monotonic_path_coupling}
        \sfP\sim\mathbb{P}_{\sfR;\sfA,\sfB},
        \qquad
        \sfP'\sim\mathbb{P}_{\sfR;\sfA',\sfB'},
        \qquad
        \text{so that}
        \qquad\sfP \preceq \sfP'
        \qquad
        \text{almost surely}.
    \end{equation}
\end{theorem}

\begin{proof}
    Let $\sfP_0 \in \mathcal{P}(\sfR;\sfA,\sfB)$ and $\sfP_0' \in \mathcal{P}(\sfR;\sfA',\sfB')$ be up-right path ensembles such that$\sfP_0\preceq\sfP_0'$. By \Cref{cor:monotonicity_Glauber_paths} we can couple the Glauber dynamics $(\sfP_t)_{t \ge 0}$, $(\sfP_t')_{t \ge 0}$ so that $\sfP_t \preceq \sfP_t'$ almost surely for all $t$. The Glauber dynamics is irreducible, aperiodic and reversible with respect to the six-vertex model probability measure. As a result the joint law of $(\sfP_t, \sfP_t')$ converges to a coupling of the probability measures $\mathbb{P}_{\sfR;\sfA,\sfB}$ and $\mathbb{P}_{\sfR;\sfA',\sfB'}$ satisfying \eqref{eq:monotonic_path_coupling}.
\end{proof}

\begin{theorem}[Interlacing coupling for paths] \label{thm:paths_interlacing_preservation}
    Let $0<\pzca, \pzcb \le \pzcc$ and let $\sfR \subset \mathbb{Z}^2$ be a rectangular lattice. Let $(\sfA,\sfB)$, $(\sfA',\sfB')$ be admissible boundary conditions on $\sfR$, with $|\sfA'|=n, |\sfA| = m \in \{n-1,n\}$ and with induced height functions $h_{(\sfA,\sfB)}, h_{(\sfA',\sfB')}':\partial F(\sfR) \to \mathbb{Z}$ normalized to have zero value at the bottom-right face as in \eqref{eq:height_normalization}. Assume that
    \[
        h_{(\sfA,\sfB)}(f) \le h_{(\sfA',\sfB')}'(f) \le h_{(\sfA,\sfB)}(f)+1,
        \qquad
        \text{for all } f \in \partial F(\sfR).
    \]
    Then we can couple up-right directed path ensembles $\sfP =  (\sfp_1,\dots, \sfp_m) \sim \mathbb{P}_{\sfR;\sfA,\sfB}$ and $\sfP' =(\sfp_1',\dots, \sfp_n') \sim \mathbb{P}_{\sfR;\sfA',\sfB'}$ such that
    \begin{equation} \label{eq:interlacing_condition}
        \sfp_n \preceq \sfp_n' \preceq \cdots \preceq \sfp_2 \preceq \sfp_2' \preceq \sfp_1 \preceq \sfp_1',
    \end{equation}
    almost surely. We use the convention that $\sfp_n = -\infty$ if $m=n-1$.
\end{theorem}

\begin{proof}
    We proceed as in \Cref{thm:monotonic_path_coupling}. It is clear that we can choose two height function $h_0, h_0':F(\sfR) \to \mathbb{Z}$ that extend the boundary data
    \[
        h_0(f) = h_{(\sfA,\sfB)}(f),
        \qquad
        h_0'(f) = h_{(\sfA',\sfB')}'(f)
        \qquad
        \text{for all } f \in \partial F(\sfR)
    \]
    and preserve the inequality throughout $\sfR$
    \begin{equation} \label{eq:height_sandwich}
        h_0(f) \le h_0'(f) \le h_0(f) + 1 \qquad \qquad
        \text{for all } f \in F(\sfR).
    \end{equation}
    Let $\sfP_0 = (\sfp_{0,1},\dots, \sfp_{0,m}) \in \mathcal{P}(\sfR;\sfA,\sfB)$ and $\sfP_0' = (\sfp_{0,1}',\dots, \sfp_{0,n}') \in \mathcal{P}(\sfR;\sfA',\sfB')$ be the up-right path ensembles corresponding to $h_0,h_0'$. By agreement, we set we set $\sfp_{0,n}=-\infty$ in case $m=n-1$. The condition \eqref{eq:height_sandwich} on the heights translates into the interlacing condition
    \[
        \sfp_{0,n} \preceq \sfp_{0,n}' \preceq \cdots \preceq \sfp_{0,2}' \preceq \sfp_{0,1} \preceq \sfp_{0,1}'.
    \]
    By \Cref{thm:height_interlacing_preservation}, we can couple Glauber dynamics $(\sfP_t)_{t\ge 0}$, $(\sfP_t')_{t\ge 0}$ so that at all time the ensemble $\sfP_t$ interlaces with $\sfP_t'$. Then, the $t\to \infty$ limit, along with the convergence of the Glauber dynamics to the six-vertex model probability measure yields the existence of a coupling satisfying \eqref{eq:interlacing_condition}.
\end{proof}

\subsection{Monotonic couplings for paths with barriers}

\begin{definition} \label{def:conditional_prob_path_barriers}
    Let $\sfR$ be a rectangular lattice and $\sff \preceq \sfg$ be two up-right paths on $\sfR$. Let $(\sfA,\sfB)$ encode boundary condition for a single path $\sfp$ such that the triple $(\sff,  \sfp , \sfg)$ is an admissible configuration. Consider the six-vertex model Gibbs measure with weights $\pzca,\pzcb,\pzcc>0$. We denote by
    \[
        \mathbb{P}_{\sfR;\sfA,\sfB}^{\sff,\sfg}[\sfp]
    \]
    the conditional law of an up-right path $\sfp$ on $\sfR$ whose north-west and south-east immediate neighboring paths are fixed to be $\sff$ and $\sfg$ respectively and whose entrance and exit edges in $\sfR$ are also fixed. We write $\sff=-\infty$ when the north-west path is absent and $\sfg=+\infty$ when the south-east path is absent. We will sometimes suppress the dependence of $(\sfA,\sfB)$ in the notation when the entrance and exit edges for $\sfp$ are clear from the context.
\end{definition}

\begin{proposition} \label{prop:monotonicity_paths_with_barriers}
    Let $0<\pzca,\pzcb \le \pzcc$ be the six-vertex model weights. Let $\sfR \subset \mathbb{Z}^2$ be a rectangular lattice and fix four up-right paths $\sff,\sff',\sfg,\sfg'$ on $\sfR$ and a pair of boundary conditions $(\sfA,\sfB), (\sfA',\sfB')$ such that
    \[
        \sff \preceq \sff',
        \qquad
        \sfg \preceq \sfg',
        \qquad
        (\sfA,\sfB) \preceq (\sfA',\sfB').
    \]
    Then, there exists a coupling of single paths
    \[
        \sfp \sim \mathbb{P}_{\sfR;\sfA,\sfB}^{\sff,\sfg},
        \qquad
        \text{and}
        \qquad
        \sfp' \sim \mathbb{P}_{\sfR;\sfA',\sfB'}^{\sff',\sfg'},
    \]
    such that $\sfp \preceq \sfp'$ almost surely. The above statement continues to hold in the cases where the barrier paths are absent, i.e. $\sff=-\infty$ or $\sff = \sff'=-\infty$ and $\sfg'=+\infty$ or $\sfg=\sfg'=+\infty$.
\end{proposition}

\begin{figure}
    \centering
    \includegraphics[width=0.5\linewidth]{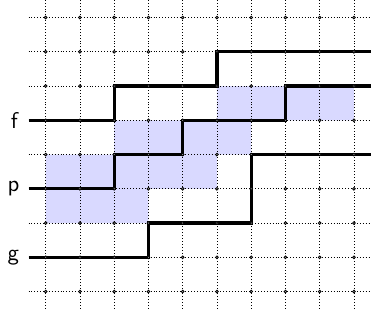}
    \caption{The blue-shaded faces form the region $F^{\sff,\sfg}$ of \eqref{eq:faces_f_g}. To sample the probability measure $\mathbb{P}_{\sfR;\sfA,\sfB}^{\sff,\sfg}$, the path $\sfp$ can only be flipped at these faces.}
    \label{fig:faces_barriers}
\end{figure}

\begin{proof}
    Define set of faces
    \begin{equation} \label{eq:faces_f_g}
        F^{\sff,\sfg} = \left\{ f \in F(\sfR) \cap \NW(\sfg) \cap \SE(\sff) : e_\west(f),e_\north(f) \notin \sff, e_\south(f),e_\east(f) \notin \sfg \right\}.
    \end{equation}
    See \Cref{fig:faces_barriers} for an example. The probability measure $\mathbb{P}_{\sfR;\sfA,\sfB}^{\sff,\sfg}$ is the stationary measure of the Glauber dynamics run on single paths 
    \[
        \sfp \in \sfR \cap \NW(\sfg) \cap \SE(\sff),
    \]
    where flips are only attempted at faces in $F^{\sff,\sfg}$.
    
    We can then construct a coupling between $\mathbb{P}_{\sfR;\sfA,\sfB}^{\sff,\sfg}$ and $\mathbb{P}_{\sfR;\sfA',\sfB'}^{\sff',\sfg'}$ with the desired monotonicity as follows. Let $\sfp_0\preceq\sfp_0'$ be two up-right paths with entrance and exit edges in $\sfR$ given by $(\sfA,\sfB)$ and $(\sfA',\sfB')$ respectively and such that $(\sff,\sfp_0,\sfg)$ and $(\sff',\sfp_0',\sfg')$ are admissible configurations. Define the height functions $h_0,h_0'$ from the triples of up-right paths $(\sff,\sfp_0,\sfg)$ and $(\sff',\sfp_0',\sfg')$ normalized so that they take value 0 at the bottom right corner of $\sfR$; in case $\sfg = +\infty$ set the value $h_0$ to one at the bottom right corner and similarly for $h_0'$.

    We define a random dynamics on the height functions $(h_t,h_t')_{t\ge 0}$ as follows. For the update at time $t$, assume that $h_t \le h_t'$ and pick a face $f$ in $F(\sfR) \setminus \partial F(\sfR)$ uniformly at random. If $f \in F^{\sff,\sfg} \cap F^{\sff',\sfg'}$, then we couple a Glauber update $(h_t,h_t') \to (h_{t+1},h_{t+1}')$ as in \Cref{lem:Glauber_monotonicity_2_by_2}, so that almost surely $h_{t+1} \le h_{t+1}'$. In case $f \in (F^{\sff,\sfg})^{\mathrm{c}} \cap F^{\sff',\sfg'}$ we set $h_{t+1}=h_t$ and $h_{t+1}'$ is obtained from $h_t'$ by a Glauber update at $f$. Notice that, since $(F^{\sff,\sfg})^{\mathrm{c}} \cap F^{\sff',\sfg'}$ is south east of $F^{\sff,\sfg}$, then also in this case we have $h_{t+1} \le h_{t+1}'$. Similarly, in case $f \in F^{\sff,\sfg} \cap (F^{\sff',\sfg'})^{\mathrm{c}}$ we update $h_t$ through a Glauber flip and we set $h_{t+1}' = h_{t}'$. Also in this case we have $h_{t+1} \le h_{t+1}'$. Finally if $f \in (F^{\sff,\sfg})^{\mathrm{c}} \cap (F^{\sff',\sfg'})^{\mathrm{c}}$ we set $h_{t+1} = h_t$ and $h_{t+1}' = h_t'$. 

    From the height functions $h_t,h_t'$ we can recover the paths $\sfp_t,\sfp_t'$ and since $h_t \le h_t'$ we also have $\sfp_t \preceq \sfp_t'$ for all $t \ge 0$. In the large time limit the dynamics converge to their stationary distribution, which are the measures $\mathbb{P}_{\sfR;\sfA,\sfB}^{\sff,\sfg}$ and $\mathbb{P}_{\sfR;\sfA',\sfB'}^{\sff',\sfg'}$ respectively and the desired ordering continues to hold in the limit almost surely. This completes the proof.
\end{proof}

\section{Tangency and proximity estimates for six-vertex model up-right paths} \label{sect:conc_estimates}

\subsection{Concentration for free reweighted random walk bridges}

\begin{definition}(Reweighted random up-right paths) \label{def:reweighted_RWB}
    Let $v_1 = (x_1,y_1), v_2 = (x_2,y_2) \in \mathbb{Z}^2$ be two vertices with $R= x_2 - x_1 \ge 0$ and $S=y_2 - y_1 \ge 0$ and let $\sfR= \mathsf{Rect}(v_1,v_2)$. Consider boundary conditions
    \begin{equation} \label{eq:A_B_boundary_conditions}
        \sfA = \mathbf{1}_{S}
        \qquad
        \text{and}
        \qquad
        \sfB = \mathbf{1}_{R},
        \qquad
        \text{where}
        \qquad
        \mathbf{1}_{H} = (0^{H},1,0^{S+R-H+1}),
    \end{equation} 
    so that the set of $\mathcal{P}(\sfR;\mathbf{1}_{S},\mathbf{1}_{R})$ is the set of single up-right directed paths $\sfp = (u_0,\dots,u_{R+S+2})$ on $\sfR$ with $u_0=v_1 - \mathbf{e}_1$ and $u_{R+S+2}=v_2 + \mathbf{e}_2$.

    For a fixed parameter $\pzcq >0$, we define the probability measure $\mathbb{P}_\sfR$ on the set $\mathcal{P}(\sfR;\mathbf{1}_{S},\mathbf{1}_{R})$ as
    \begin{equation}
        \mathbb{P}_{\sfR}(\sfp) = \frac{\pzcq^{ n_\pzcc(\sfp)-1}}{Z_\pzcq(R,S)},
        \qquad
        \text{for } \sfp \in \mathcal{P}(\sfR;\mathbf{1}_{S},\mathbf{1}_{R}).
    \end{equation}
    Here if $\sfp=(u_0,\dots,u_{R+S+2})$ is an up-right path, $n_\pzcc(\sfp)$ denotes the number of turns
    \[
        n_\pzcc(\sfp) = \# \left\{ i \in [\![1,R+S+1]\!]: u_{i+1}-u_{i} \neq  u_{i}-u_{i-1} \right\}
    \]
    and 
    \begin{equation}
        Z_\pzcq(R,S) = \sum_{\ell = 0}^{\min(R,S)} \binom{R}{\ell} \binom{S}{\ell} \pzcq^{2 \ell}.
    \end{equation}
\end{definition}

\begin{remark} \label{rem:equivalence_RWB_and_6vm}
    The reweighted random walk bridge measure $\mathbb{P}_{\sfR}$ is the six-vertex model Gibbs measure $\mathbb{P}_{\sfR,\sfA,\sfB}$ with boundary data $\sfA,\sfB$ as in \eqref{eq:A_B_boundary_conditions}. Indeed, in the notation of \Cref{def:reweighted_RWB}, the rectangle $\sfR$ has $(R+1)(S+1)$ vertices and the path $\sfp$ visits $R+S+1$ of them. The six-vertex model Gibbs weight of such a path is then
    \[
        \wt(\sfp) = \pzca^{RS} \pzcb^{R+S+1 - n_\pzcc(\sfp)} \pzcc^{n_\pzcc(\sfp)} = \left( \pzca^{RS} \pzcb^{R+S} \pzcc \right) \pzcq^{n_\pzcc(\sfp)-1},
    \]
    where $\pzcq=\pzcc/\pzcb$.
    The prefactor is independent of the path $\sfp$ and cancels out after normalization.
\end{remark}

\begin{lemma} \label{lem:bounds_free_path_partition}
    Fix $\pzcq>0$. For $R,S \in \mathbb{Z}_{\ge 0}$ we have
    \begin{equation} \label{eq:Z_upper_lower_bound}
        \frac{e^{\Theta(R,S)}}{100 (R+1)^2(S+1)^2 \max\{ \pzcq^2, \pzcq^{-2} \} } \le Z_\pzcq (R,S) \le ( \min(R,S)+1 ) e^{\Theta(R,S)},
    \end{equation}
    where
    \begin{equation} \label{eq:Theta_function}
        \Theta(x,y) = \max_{0 \le \lambda \le \min(x,y)} \left\{ x H(\lambda/x) + y H(\lambda/y) + 2 \lambda \log \pzcq \right\},
    \end{equation}
    and $H$ is the Bernoulli entropy
    \begin{equation} \label{eq:bernoulli_entropy}
        H(p) = p \log \frac{1}{p} + (1-p) \log \frac{1}{1-p}.
    \end{equation}
\end{lemma}
\begin{proof}
    The binomial coefficient can be estimated through the binary entropy bound as
    \begin{equation} \label{eq:bernoulli_entropy_bound}
        \frac{e^{n H(k/n)}}{n+1} \le \binom{n}{k} \le e^{n H(k/n)},
        \qquad
        \text{for } 0\le k \le n.
    \end{equation}
    Then, the upper bound in \eqref{eq:Z_upper_lower_bound} follows by bounding every term of the sum in $Z_\pzcq (R,S)$ by $e^{\Theta(R,S)}$. Using again \eqref{eq:bernoulli_entropy_bound} we can produce the lower bound
    \begin{equation} \label{eq:lower_bound_zeta_tilde}
        \frac{ \exp\left\{ \widetilde{\Theta}(R,S) \right\} }{(R+1)(S+1)} \le Z_\pzcq(R,S).
    \end{equation}
    where
    \[
        \widetilde{\Theta}(R,S) = \max_{\ell \in [\![0, \min (R,S)]\!] } \bigl\{ R H(\ell/R) + S H(\ell/S) + 2 \ell \log \pzcq \bigr\}
    \]
    To extend the maximum to real values we notice that for any $k \in [\![0,n]\!]$ and $0<\kappa<n$ with $ k - \kappa = \delta \in (-1,1) $ we have
    \begin{equation}
        \begin{split}
            n | H(k/n) - H(\kappa/n) | 
            &\le n H \left( \frac{|\delta|}{n} \right) 
            \\
            &
            = |\delta| \log n - |\delta| \log |\delta| - \left( 1-\frac{|\delta|}{n} \right) n \log \left( 1-\frac{|\delta|}{n} \right) 
            \\
            & \le 2 + \log n.
        \end{split}
    \end{equation}
    The first inequality is a consequence of the concavity of the entropy $H$, while the inequality in the last line uses $-|\delta| \log |\delta| \le 1/e$ and the elementary estimate $-(n-|\delta|) \log \left( 1-|\delta|/n \right) \le |\delta| \le 1$. This implies that
    \[
        \exp\left\{ \widetilde{\Theta}(R,S) - \Theta(R,S) \right\} \ge \frac{1}{e^4 RS \max\{ \pzcq^2, \pzcq^{-2} \}} \ge \frac{1}{100 (R+1) (S+1) \max\{ \pzcq^2, \pzcq^{-2} \} }
    \]
    and with \eqref{eq:lower_bound_zeta_tilde} proves the lower bound in \eqref{eq:Z_upper_lower_bound}.
\end{proof}

The next lemma establishes a quantitative concavity estimate for the entropy of our reweighted random walk bridges. In a related work Debin, Granet and Ruelle \cite{DebinGranetRuelle2019} observed that the rectilinearity of random lattice paths and their tangency to impenetrable boundaries can be understood through the strict concavity of the entropy.

\begin{lemma}
    Fix $\pzcq>0$. The function $\Theta(x,y)$ defined in \eqref{eq:Theta_function} is homogeneous and defining 
    \[
        \theta(x) = \Theta(x,1-x),
    \]
    we have
    \begin{equation} \label{eq:convexity_theta}
        \theta''(x) \le  - 4 \min(1,\pzcq), 
        \qquad
        \text{for all } x \in (0,1).
    \end{equation}
\end{lemma}

\begin{proof}
    Let
    \begin{equation}
        \Theta(x,y)[\lambda] = x H(\lambda/x) + y H(\lambda/y) + 2 \lambda \log \pzcq,
    \end{equation}
    so that
    \begin{equation}
        \Theta(x,y) = \Theta(x,y)[\lambda_{x,y}],
    \end{equation}
    where $\lambda_{x,y}$ solves
    \begin{equation}
        \lambda_{x,y}^2 = (x-\lambda_{x,y})(y-\lambda_{x,y})q^2.
    \end{equation}
    The function $(x,y) \to \lambda_{x,y}$ is homogeneous in $x,y$ and as a result so is $\Theta(x,y)$. An explicit computation shows that
    \begin{equation}
        \theta''(x) = - \frac{1}{x (1-x) \sqrt{(1-2 x)^2 + 4 \pzcq^{-2} x(1-x)} }
    \end{equation}
    and the upper bound of \eqref{eq:convexity_theta} follows from the inequalities $x(1-x) \le 1/4$ and $(1-2 x)^2 + 4 \pzcq^{-2} x(1-x) \le \max(1,\pzcq^{-2})$.
\end{proof}

\begin{proposition} \label{prop:concentration_free_path}
    Fix $\pzcq>0$. Let $v_1,v_2 \in \mathbb{Z}^2$ with $v_2-v_1 = (R,S)$ and $R,S \ge 0$, with $R+S>0$ and let $\sfR = \mathsf{Rect}(v_1,v_2)$. Let $\mathcal{L}(v_1,v_2) \subset \mathbb{R}^2$ be the line passing through $v_1,v_2$. Then, for all $D \ge 0$, we have 
    \begin{equation}
        \mathbb{P}_\sfR \left[ \max_{z \in \sfp} d\bigl(z,\mathcal{L}(v_1,v_2) \bigr) \ge D
        \right] \le 100 \max(\pzcq^4,\pzcq^{-2}) (R+S+1)^8 \exp \left\{ \frac{-4 \min(1,\pzcq) D^2}{R+S} \right\}.
    \end{equation}
\end{proposition}
\begin{proof}
    Without loss of generality assume that $v_1=(0,0)$, $v_2=(R,S)$ and fix a point $z=(x,y) \in \sfR$. The probability that a random up-right directed path $\sfp$ goes through the point $z$ can be computed as follows. Let $\sfp = (u_0,\dots,u_L)$ be a path such that $z\in \sfp$ and split the path $\sfp = \sfp_- \cup \sfp_+$, where 
    \[
        \sfp_- = (u_0,\dots,z)
        \qquad
        \text{and}
        \qquad
        \sfp_+ = (z,\dots,u_L).
    \]
    We now append to the first path a north-directed edge and we prepend the second with an east-directed edge, defining
    \[
        \overline{\sfp}_- = (u_0,\dots,z,z+\mathbf{e}_2)
        \qquad
        \text{and}
        \qquad
        \overline{\sfp}_+ = (z-\mathbf{e}_1,\dots,u_L).
    \]
    It is clear that
    \begin{equation}
        n_\pzcc(\overline{\sfp}_-) + n_\pzcc(\overline{\sfp}_+) -  n_\pzcc(\sfp) \in \{\pm 1 \}
    \end{equation}
    and as a result
    \begin{equation}\label{eq:prob_z_belongs_to_path}
        \begin{split}
            \mathbb{P} \left[ z \in \sfp \right] &= \sum_{z\in \sfp} \frac{\pzcq^{n_\pzcc(\sfp)-1}}{Z_\pzcq(R,S)}
            \\
            &
            \le \max\{1,\pzcq^2\} \frac{Z_\pzcq(x,y) Z_\pzcq(R-x,S-y)}{Z_\pzcq(R,S)}
            \\
            &
            \le 100 \max\{\pzcq^4,\pzcq^{-2}\} (R+S+1)^6 \exp \bigl\{\Theta(x,y) + \Theta(R-x,S-y) - \Theta(R,S) \bigr\}.
        \end{split}
    \end{equation}
    In the second inequality we used \eqref{eq:Z_upper_lower_bound}.
    Setting $t=x+y$ and $M=R+S$ we have, by homogeneity of $\Theta$, we can express the exponent as
    \begin{equation}\label{eq:Theta_theta}
        \Theta(x,y) + \Theta(R-x,S-y) - \Theta(R,S) = t \theta \left(\frac{x}{t} \right) + (M-t) \theta \left(\frac{R-x}{M-t} \right) - M \theta \left( \frac{R}{M} \right).
    \end{equation}
    For any concave, twice differentiable function $\theta$ we have
    \[
        \lambda \theta(a) + (1-\lambda) \theta(b) - \theta\bigl(\lambda a + (1-\lambda)b \bigr) \le \max_{u \in [\min(a,b),\max(a,b)]}\theta''(u) \frac{\lambda (1-\lambda) (a-b)^2}{2},
    \]
    which follows from a basic Taylor expansion. Then, observing that $R/M$ is a convex combination of $x/t$ and $(R-x)/(M-t)$, the concavity bound \eqref{eq:convexity_theta} can be used to upper bound the right hand side in \eqref{eq:Theta_theta} as
    \begin{equation}
        \begin{split}
            &t \theta \left(\frac{x}{t} \right) + (M-t) \theta \left(\frac{R-x}{M-t} \right) - M \theta \left( \frac{R}{M} \right)
            \\
            & \le \max_{u \in [0,1]} \left\{ \theta'' (u) \right\} \frac{M}{2}\left[ \frac{t}{M} \left( 1- \frac{t}{M} \right) \left( \frac{x}{t} - \frac{R-x}{M-t} \right)^2 \right] 
            \\
            & \le -2 \min(1,\pzcq) \frac{ ( x S - R y )^2}{tM(M-t)}
            \\
            & \le - \frac{4 \min(1,\pzcq)}{M} d\bigl(z,\mathcal{L}(v_1,v_2) \bigr)^2. 
        \end{split}
    \end{equation}
    In the last inequality we used the point-to-line distance formula
    \[
        d\bigl(z,\mathcal{L}(v_1,v_2) \bigr) = \frac{|xS-Ry|}{\sqrt{S^2+R^2}}
    \]
    and the basic inequalities $t(M-t) \le M^2/4$ and $M^2 = (R+S)^2 \le 2( R^2 + S^2)$. Combining the above estimates with \eqref{eq:prob_z_belongs_to_path}, along with the basic union bound
    \begin{equation}
        \begin{split}
            \mathbb{P} \left[ \max_{z \in \sfp} d\bigl(z,\mathcal{L}(v_1,v_2) \bigr) \ge D \right] &= \mathbb{P} \left[ \bigcup_{z \, : \, d\bigl(z,\mathcal{L}(v_1,v_2) \bigr) \ge D} \{ z \in \sfp \} \right] 
            \\
            &\le 100 \max(\pzcq^4,\pzcq^{-2})  (M+1)^8 \exp\left\{ -\frac{4 \min(1,\pzcq) D^2}{M} \right\}
        \end{split}
    \end{equation}
    completes the proof. (Strictly speaking the inequality follows from \eqref{eq:prob_z_belongs_to_path} only for $D>1$, since our convention is that the endpoints of the path $\sfp$ are outside of $\sfR$, but within distance 1 from the diagonal $\mathcal{L}(v_1,v_2)$; on the other hand if $D\in [0,1]$ the bound trivially holds.)
\end{proof}

\subsection{Concentration for mildly constrained reweighted random walk bridges}

In this section we establish an analog of the concentration result of \Cref{prop:concentration_free_path} when a reweighted random walk on a rectangle $\sfR$ is obstructed by repelling barriers to the north west and south east which don't force the path too far away from the diagonal. 

The following proposition is analogous to \cite[Proposition 5.3]{aggarwal2020arctic}, which covers the ice point $\pzca=\pzcb=\pzcc=1$. While very similar to the case $\pzca=\pzcb=\pzcc=1$, the proof in the case $0<\pzca,\pzcb \le \pzcc$ requires a slightly more careful use of the Gibbs property and for this we report it below. For this, recall the definition of the probability of an up-right path conditioned to stay between two fixed up-right paths $\mathbb{P}_{\sfR}^{\sff,\sfg}$ of \Cref{def:conditional_prob_path_barriers}

\begin{proposition} \label{prop:bound_constrained_path}
    Let $\pzca,\pzcb\le\pzcc$ and set $\pzcq = \pzcc/\pzcb \ge 1$. Let $v_1,v_2 \in \mathbb{Z}^2$ with $v_2-v_1 = (R,S)$ and $R+S > 0$ and let $\sfR = \mathsf{Rect}(v_1,v_2)$ with $\mathcal{L}=\mathcal{L}(v_1,v_2) \subset \mathbb{R}^2$ denoting the line passing through $v_1$ and $v_2$. Let $\sff \preceq \sfg$ be up right paths on $\sfR$ such that
    \begin{equation} \label{eq:condition_paths_f_g}
        \max_{v \in \sff \cap \SE(\mathcal{L})}\{ d(v, \mathcal{L})  \} < D_0
        \qquad
        \text{and}
        \qquad
        \max_{v \in \sfg \cap \NW(\mathcal{L})}\{ d(v, \mathcal{L})  \} < D_0,
    \end{equation}
    for some $D_0 \ge 1$ fixed. Then, for all $D \ge 0$, we have
    \begin{equation} \label{eq:bound_constrained_path}
        \mathbb{P}_{\sfR}^{\sff,\sfg} \left[ \max_{z \in \sfp } d \bigl( z, \mathcal{L} \bigr) > 2D + D_0
        \right] \le 12000 \pzcq^4 (R+S+1)^8 \exp\left\{ -4 \frac{D^2}{R+S} \right\}.
    \end{equation}
    Above in the definition of the measure $\mathbb{P}_{\sfR}^{\sff,\sfg}$ we have fixed admissible entrance and exit edges for $\sfp$ at $v_1,v_2$, which are omitted from the notation. The statement continues to hold also in case $\sff=-\infty$ or $\sfg=+\infty$.
\end{proposition}

\begin{figure}
    \centering
    \includegraphics[width=0.75\linewidth]{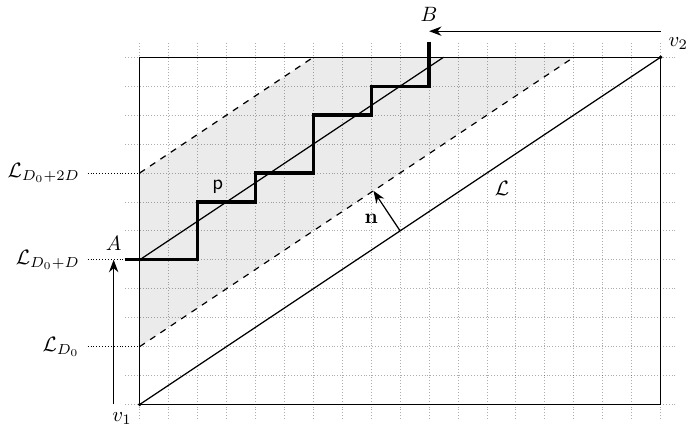}
    \caption{The construction in the proof of \Cref{prop:bound_constrained_path}.}
    \label{fig:lattice_shifts}
\end{figure}

\begin{proof}
    Without loss of generality assume that $v_1= (0,0)$ and $v_2=(R,S)$ and let
    \begin{equation}
        \ell = \sqrt{R^2+S^2}
        \qquad
        \text{and}
        \qquad
        \mathbf{n} = \frac{1}{\ell}(-S,R).
    \end{equation}
    Notice that $\mathbf{n}$ is the unit vector orthogonal to $v_2-v_1$ and pointing north-west. For any $r \in \mathbb{R}$ denote the translated line
    \begin{equation}
        \mathcal{L}_r = \mathcal{L} + r \mathbf{n}.
    \end{equation}
    In this way the condition \eqref{eq:condition_paths_f_g} on the boundary paths $\sff$ and $\sfg$ is
    \begin{equation}
        \sff \subset \NW(\mathcal{L}_{-D_0}),
        \qquad
        \sfg \subset \SE(\mathcal{L}_{D_0}).
    \end{equation}
    By a union bound we estimate the probability in the left hand side of \eqref{eq:bound_constrained_path} as
    \begin{equation} \label{eq:union_bound_constrained_path}
        \begin{split}
            &\mathbb{P}_{\sfR}^{\sff,\sfg} \left[ \max_{z \in \sfp } d \bigl( z, \mathcal{L} \bigr) > 2D + D_0 \right] 
            \\
            &
            \le \mathbb{P}_{\sfR}^{\sff,\sfg} \left[ \sfp \cap  \NW(\mathcal{L}_{D_0+2D}) \neq \varnothing \right] + \mathbb{P}_{\sfR}^{\sff,\sfg} \left[ \sfp \cap \SE(\mathcal{L}_{-D_0-2D}) \neq \varnothing \right].
        \end{split}
    \end{equation}
    We will show that 
    \begin{equation} \label{eq:prob_path_goes_far_south_west_main}
        \mathbb{P}_{\sfR}^{\sff,\sfg} \left[ \sfp \cap  \NW(\mathcal{L}_{D_0+2D}) \neq \varnothing \right] \le 6000 \pzcq^4 (R+S+1)^8 \exp\left\{ -4 \frac{D^2}{R+S} \right\}
    \end{equation}
    and since the right hand side is independent of $\sff,\sfg$ and symmetric in $R,S$, then the same bound must hold for the remaining term in the right hand side of \eqref{eq:union_bound_constrained_path}, implying \eqref{eq:bound_constrained_path}.

    Let us assume that
    \begin{equation} \label{eq:formula_smaller_than_one_half}
        2000 \pzcq^4 (R+S+1)^8 \exp\left\{ -4 \frac{D^2}{R+S} \right\} \le \frac{1}{2},
    \end{equation}
    since otherwise the bound \eqref{eq:bound_constrained_path} holds trivially. Adopting the notation of \Cref{subs:6VM_height_paths} denote by $\sfA$ and $\sfB$ the entrance and exit edges of the path $\sfp$ in $\sfR$ (that is $\sfA \in \left\{ \mathbf{1}_{S}, \mathbf{1}_{S+1} \right\}$ and $\sfB \in \left\{ \mathbf{1}_{R}, \mathbf{1}_{R+1} \right\}$). Denote by $\mathbb{P}_{\sfR ;\sfA,\sfB}^{\sff,\sfg}$ the six vertex model conditional probability measure on the path $\sfp$. Applying monotonicity of \Cref{prop:monotonicity_paths_with_barriers} twice, first to remove the north-west path $\sff$ and then to shift north-west the endpoints of $\sfp$, we obtain
    \begin{equation}
        \begin{split}
            \mathbb{P}_{\sfR;\sfA,\sfB}^{\sff,\sfg} \left[ \sfp \cap  \NW(\mathcal{L}_{D_0+2D}) \neq \varnothing \right]
            &
            \le 
            \mathbb{P}_{\sfR; \sfA,\sfB}^{-\infty,\sfg} \left[ \sfp \cap  \NW(\mathcal{L}_{D_0+2D}) \neq \varnothing \right]
            \\
            & \le
            \mathbb{P}_{\sfR; \mathbf{1}_{A},\mathbf{1}_{B}}^{-\infty,\sfg} \left[ \sfp \cap  \NW(\mathcal{L}_{D_0+2D}) \neq \varnothing \right].
        \end{split}
    \end{equation}
    In the last inequality we picked 
    \[
        A = S - \left\lceil \frac{(D_0+D)\ell}{R} \right\rceil,
        \qquad
        \text{and}
        \qquad
        B = R - \left\lceil \frac{(D_0+D)\ell}{S} \right\rceil,
    \]
    so that the up-right path $\sfp$ has endpoints in $\sfR$ at distance less than one from $\mathcal{L}_{D_0+D}$; see \Cref{fig:lattice_shifts} for a depiction. 
    We can split the event that the path $\sfp$ crosses the shifted line $\mathcal{L}_{D_0+2D}$ separating the cases when $\sfp$ crosses or not the line $\mathcal{L}_{D_0}$. We have
    \begin{equation}\label{eq:prob_path_goes_far_north_west}
        \begin{split}
            &\mathbb{P}_{\sfR; \mathbf{1}_{A},\mathbf{1}_{B}}^{-\infty,\sfg} \left[ \sfp \cap  \NW(\mathcal{L}_{D_0+2D}) \neq \varnothing \right]
            \\
            &
            = \mathbb{P}_{\sfR; \mathbf{1}_{A},\mathbf{1}_{B}}^{-\infty,\sfg} \left[ \sfp \cap  \NW(\mathcal{L}_{D_0+2D}) \neq \varnothing \,,\, \sfp \cap \SE(\mathcal{L}_{D_0}) \neq \varnothing \right] 
            \\
            & \qquad + \mathbb{P}_{\sfR; \mathbf{1}_{A},\mathbf{1}_{B}}^{-\infty,\sfg} \left[ \sfp \cap  \NW(\mathcal{L}_{D_0+2D}) \neq \varnothing \,,\, \sfp \cap \SE(\mathcal{L}_{D_0}) = \varnothing \right].
        \end{split}
    \end{equation}
    The first term in the right hand side of \eqref{eq:prob_path_goes_far_north_west} can be estimated as follows
    \begin{equation} \label{eq:prob_path_goes_far_north_west_1}
        \begin{split}
            &\mathbb{P}_{\sfR; \mathbf{1}_{A},\mathbf{1}_{B}}^{-\infty,\sfg} \left[ \sfp \cap  \NW(\mathcal{L}_{D_0+2D}) \neq \varnothing \,,\, \sfp \cap \SE(\mathcal{L}_{D_0}) \neq \varnothing \right] 
            \\
            &
            \le 
            \mathbb{P}_{\sfR; \mathbf{1}_{A},\mathbf{1}_{B}}^{-\infty,\sfg} \left[ \sfp \cap \SE(\mathcal{L}_{D_0}) \neq \varnothing \right]
            \\
            & \le \mathbb{P}_{\sfR; \mathbf{1}_{A},\mathbf{1}_{B}}^{-\infty,+\infty} \left[ \sfp \cap \SE(\mathcal{L}_{D_0}) \neq \varnothing \right]
            \\
            & \le \mathbb{P}_{\sfR; \mathbf{1}_{A},\mathbf{1}_{B}}^{-\infty,+\infty} \left[ \max_{z \in \sfp} d(z,\mathcal{L}_{D_0+D}) \ge D \right]
            \\
            & \le 100 \pzcq^4 (R+S+1)^8 \exp\left\{ - 4 \frac{(D-2)^2}{R+S} \right\}
            \\
            & \le 2000 \pzcq^4 (R+S+1)^8 \exp\left\{ - 4 \frac{D^2}{R+S} \right\}.
        \end{split}
    \end{equation}
    In the second inequality we used monotonicity of \Cref{prop:monotonicity_paths_with_barriers} to replace the $\mathbb{P}^{-\infty,\sfg}$ with $\mathbb{P}^{-\infty,\infty}$ removing the effect of the south-east path $\sfg$. In the second last inequality we used \Cref{prop:concentration_free_path} in the following way. Call $\mathcal{L}'$ the diagonal joining the entrance and exit points of the shifted path $\sfp$ in $\sfR$. Then $\mathcal{L}'$ lies in a neighborhood of distance 1 from $\mathcal{L}_{D+D_0}$ and $\left\{ \max_{z\in \sfp} d(z,\mathcal{L}_{D+D_0}) \ge D \right\} \subseteq \left\{ \max_{z\in \sfp} d(z,\mathcal{L}') > D-2 \right\}$. The last inequality in \eqref{eq:prob_path_goes_far_north_west_1} follows from an elementary geometric argument. We can assume that $2D+D_0 \le RS/\sqrt{R^2+S^2} \le (R+S)/2\sqrt{2}$ since the middle argument is the maximal distance of a point in the rectangle $\sfR$ from the diagonal $\mathcal{L}$. Then $D/(R+S) \le 1/4 \sqrt{2}$ and expanding the square in the exponent we get 
    \[
        e^{-\frac{4(D-2)^2}{R+S}} = e^{\frac{16D-16}{R+S}} e^{-\frac{4D^2}{R+S}} \le e^{2\sqrt{2}} e^{-\frac{4D^2}{R+S}} \le 20 e^{-\frac{4D^2}{R+S}}.
    \]
    
    The second term in the right hand side of \eqref{eq:prob_path_goes_far_north_west} can be estimated using the Gibbs property to remove the influence of the south-east path $\sfg$. We have
    \begin{equation} \label{eq:prob_path_goes_far_north_west_2}
        \begin{split}
            &\mathbb{P}_{\sfR; \mathbf{1}_{A},\mathbf{1}_{B}}^{-\infty,\sfg} \left[ \sfp \cap  \NW(\mathcal{L}_{D_0+2D}) \neq \varnothing ~,~ \sfp \cap \SE(\mathcal{L}_{D_0}) = \varnothing \right]
            \\
            & \le \mathbb{P}_{\sfR; \mathbf{1}_{A},\mathbf{1}_{B}}^{-\infty,\sfg} \left[ \sfp \cap  \NW(\mathcal{L}_{D_0+2D}) \neq \varnothing ~\middle|~ \sfp \cap \SE(\mathcal{L}_{D_0}) = \varnothing \right]
            \\
            & = \mathbb{P}_{\sfR; \mathbf{1}_{A},\mathbf{1}_{B}}^{-\infty,\infty} \left[ \sfp \cap  \NW(\mathcal{L}_{D_0+2D}) \neq \varnothing ~\middle|~ \sfp \cap \SE(\mathcal{L}_{D_0}) = \varnothing \right] 
            \\
            & = \frac{\mathbb{P}_{\sfR; \mathbf{1}_{A},\mathbf{1}_{B}}^{-\infty,\infty} \left[ \sfp \cap  \NW(\mathcal{L}_{D_0+2D}) \neq \varnothing ~,~ \sfp \cap \SE(\mathcal{L}_{D_0}) = \varnothing \right]}{\mathbb{P}_{\sfR; \mathbf{1}_{A},\mathbf{1}_{B}}^{-\infty,\infty} \left[ \sfp \cap \SE(\mathcal{L}_{D_0}) = \varnothing \right]}
            \\
            & \le \frac{\mathbb{P}_{\sfR; \mathbf{1}_{A},\mathbf{1}_{B}}^{-\infty,\infty} \left[ \sfp \cap  \NW(\mathcal{L}_{D_0+2D}) \neq \varnothing \right]}{1-\mathbb{P}_{\sfR; \mathbf{1}_{A},\mathbf{1}_{B}}^{-\infty,\infty} \left[ \sfp \cap \SE(\mathcal{L}_{D_0}) \neq \varnothing \right]}.
        \end{split}
    \end{equation}
    Above, the only non elementary step is the one between the second and the third line. There, we replaced the measure $\mathbb{P}^{-\infty,\sfg}$ with $\mathbb{P}^{-\infty,\infty}$ using the Gibbs property and the fact that on the conditioning event $\sfp$ and $\sfg$ share no vertices since $\sfg \subset \SE(\mathcal{L}_{D_0})$. The last term in \eqref{eq:prob_path_goes_far_north_west_2} can be upper bounded as
    \begin{equation} \label{eq:prob_path_goes_far_north_west_3}
        \begin{split}
            \frac{\mathbb{P}_{\sfR; \mathbf{1}_{A},\mathbf{1}_{B}}^{-\infty,\infty} \left[ \sfp \cap  \NW(\mathcal{L}_{D_0+2D}) \neq \varnothing \right]}{1-\mathbb{P}_{\sfR; \mathbf{1}_{A},\mathbf{1}_{B}}^{-\infty,\infty} \left[ \sfp \cap \SE(\mathcal{L}_{D_0}) \neq \varnothing \right]} 
            & 
            \le
            \frac{\mathbb{P}_{\sfR; \mathbf{1}_{A},\mathbf{1}_{B}}^{-\infty,+\infty} \left[ \max_{z \in \sfp} d(z,\mathcal{L}_{D_0+D}) \ge D \right]}{1-\mathbb{P}_{\sfR; \mathbf{1}_{A},\mathbf{1}_{B}}^{-\infty,+\infty} \left[ \max_{z \in \sfp} d(z,\mathcal{L}_{D_0+D}) \ge D \right]}
            \\
            &
            \le 4000 \pzcq^4 (R+S+1)^8 \exp\left\{ - 4 \frac{D^2}{R+S} \right\}.
        \end{split}
    \end{equation}
    Above, in the second inequality we used the same bound established in the last three lines of \eqref{eq:prob_path_goes_far_north_west_1}, together with the bound on the denominator \eqref{eq:formula_smaller_than_one_half}. Then, combining 
    \eqref{eq:prob_path_goes_far_north_west_1}, \eqref{eq:prob_path_goes_far_north_west_2} and \eqref{eq:prob_path_goes_far_north_west_3} proves \eqref{eq:prob_path_goes_far_south_west_main} and completes the proof.
\end{proof}

\subsection{Tangency of the most external path in augmented DWBC configurations}

In this section we give a sense for which the outlier path $\sfp_1'$ in an augmented domain-wall path configuration is ``tangent'' to the second path $\sfp_2'$. \Cref{prop:p_1'_approx_tangent_p_2'} makes such notion quantitative. 

\begin{definition}
    Let $(\sfp_1',\dots , \sfp_{N+1}')$ be an up right path ensemble on $\Lambda_{N,L}$. Define
    \begin{equation} \label{eq:Phi_N}
        \Phi_N = \max\{ k: (k,0) \in \sfp_1' \}
    \end{equation}
    the $x$-coordinate of the $\pzcc$-vertex in the 0-th row of $\Lambda_{N,L}$.
\end{definition}

The following tangency statement is the analog of \cite[Proposition 5.5]{aggarwal2020arctic} for the six-vertex model with augmented domain-wall boundary conditions and weights $\pzca,\pzcb\le\pzcc$.

\begin{proposition} \label{prop:p_1'_approx_tangent_p_2'}
    Let $0 < \pzca,\pzcb \le \pzcc$ be the six vertex model Boltzmann weights. Let $N,L>0$ and consider an ensemble of up-right directed paths $(\sfp_1',\dots,\sfp_{N+1}')$ sampled from $\mathbb{P}_{N,L}^{\mathrm{augDW}}$. Let $v_2 \in \sfp_2'$ be a point such that, calling $\mathcal{L} = \mathcal{L}\bigl( (0,-L),v_2 \bigr)$, we have $\sfp_2' \subset \NW(\mathcal{L})$. 
    Then, for all $D\ge0$ we have
    \begin{equation}
        \mathbb{P} \left[ d\left( (\Phi_N,0) ,\mathcal{L} \right) > 2D +2 \right] \le 12000 \pzcq^4 (2N+L+1)^{10} \exp\left\{ -\frac{4D^2}{2N+L} \right\}
    \end{equation}
    where $\Phi_N$ is defined in \eqref{eq:Phi_N} and $\pzcq= \pzcc/\pzcb$.
\end{proposition}

\begin{figure}
    \centering
    \includegraphics[width=0.65\linewidth]{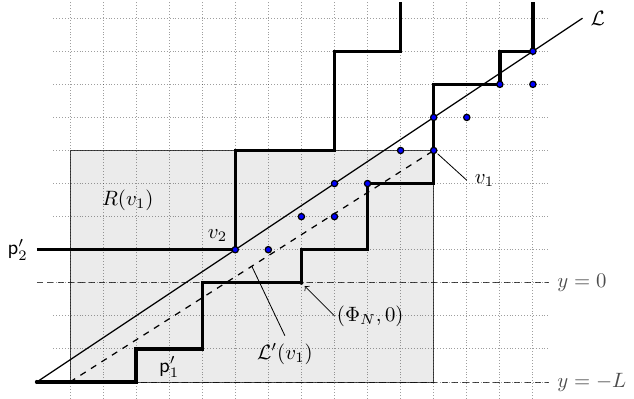}
    \caption{The lower part of $\Lambda_{N,L}$. We have highlighted the vertices of the set $S(v_2)$ coloring them in blue.}
    \label{fig:tangency}
\end{figure}

\begin{proof}
    Define the (random) set
    \begin{equation}
        S(v_2) = \left\{ v \in \Lambda_{N,L} : v \in \NE(v_2) \cap \SE(\mathcal{L}) , d(v,\mathcal{L}) \le 1 \right\}.
    \end{equation}
    In \Cref{fig:tangency}, this consists of blue colored vertices. It is clear that 
    \begin{equation}
        |\sfp_1' \cap S(v_2)| \ge 1.
    \end{equation}
    This is because the path $\sfp_1'$ crosses the rectangle $\Lambda_{N,L} \cap \NE(v_2)$ south to north, while $\mathcal{L}$ crosses the same rectangle west to east. Let $v_1 \in S(v_2)$ and define the rectangle
    \begin{equation}
        \sfR(v_1) = \Lambda_{N,L} \cap \SW(v_1)
    \end{equation}
    and the line
    \begin{equation}
        \mathcal{L}'(v_1) = \mathcal{L}\bigl( (1,-L) , v_1 \bigr).
    \end{equation}
    Since all points of $\sfR(v_1)$ on the line $\mathcal{L}'(v_1)$ are at distance at most 1 from $\mathcal{L}$, the following inclusion of events hold
    \begin{equation}
        \left\{ d\bigl( (\Phi_N,0),\mathcal{L} \bigr) > 2D+2 \right\} \subseteq \bigcup_{v_1 \in S(v_2)} \left\{ v_1 \in \sfp_1', \max_{z \in \sfp_1'\cap \sfR(v_1)} d(z,\mathcal{L}'(v_1))> 2D+1\right\}.
    \end{equation}
    Then, a union bound yields
    \begin{equation}
        \begin{split}
            \mathbb{P} \left[ d\bigl( (\Phi_N,0),\mathcal{L} \bigr) > 2D+2 \right]
            &\le
            \mathbb{E} \left[ \sum_{v_1 \in S(v_2)} \mathbb{P}_{\sfR(v_1)}^{\sfp_2',+\infty} \left[ \max_{z \in \sfp_1'} d\bigl( z, \mathcal{L}'(v_1) \bigr) > 2D+1 \right] \right]
            \\
            & 
            \le 
            12000 \pzcq^4 (2N+L+1)^8 e^{-\frac{4D^2}{2N+L}} \mathbb{E} \left[ \sum_{v_1 \in S(v_2)} 1 \right]
            \\
            & 
            \le 
            12000 \pzcq^4 (2N+L+1)^{10} e^{-\frac{4D^2}{2N+L}}.
        \end{split}
    \end{equation}
    Above, in the first inequality we conditioned $\sfp_1'$ to pass through $v_1$ and use the Gibbs property. The external expectation is with respect to paths $\sfp_2',\cdots,\sfp_{N+1}'$ and with respect to $\sfp_1'$ outside $\sfR(v_1)$. Notice that the line $\mathcal{L}$ is a function of $v_2 \in \sfp_2'$. The second inequality used \eqref{eq:bound_constrained_path}, which is allowed since $\sfp_2'$ stays north-west of $\mathcal{L}'(v_1)$ in the rectangle $\sfR(v_1)$. In the last inequality we bounded the cardinality of $S(v_2)$ by than $(2N+L+1)^2$. This completes the proof.
\end{proof}

\subsection{Proximity of the most external paths in DWBC configurations}

The trajectories of the most external paths $\sfp_1,\sfp_2$ in a domain-wall path ensemble in $\Lambda_N$ are within a neighborhood of $O(\sqrt{N \log N})$ of each other with high probability as proven in the next proposition. This is the analog, for wertex weights $\pzca,\pzcb \le \pzcc$ of \cite[Proposition 6.4]{aggarwal2020arctic}.

\begin{proposition} \label{prop:proximity_p1_p2}
    Let $N\ge 2$ and let $\pzca,\pzcb \le \pzcc$. Consider an up-right path ensemble $(\sfp_1,\dots,\sfp_N)$ sampled from $\mathbb{P}_{N}^{\mathrm{DW}}$. Then, for all $D\ge 0$, we have
    \begin{equation} \label{eq:proximity_p1_p2}
        \mathbb{P} \left[ \max_{z \in \sfp_1} d (z,\sfp_2) > 12D \right] \le 36000 \pzcq^4 (2N+1)^{13}  \exp\left\{ - \frac{2D^2}{N} \right\},
    \end{equation}
    where $\pzcq = \pzcc/\pzcb$.
\end{proposition}

For the proof of \Cref{prop:proximity_p1_p2} we need the notion of lower convex envelope of a path, which is introduced next.

\begin{figure}
    \centering
    \includegraphics[width=0.75\linewidth]{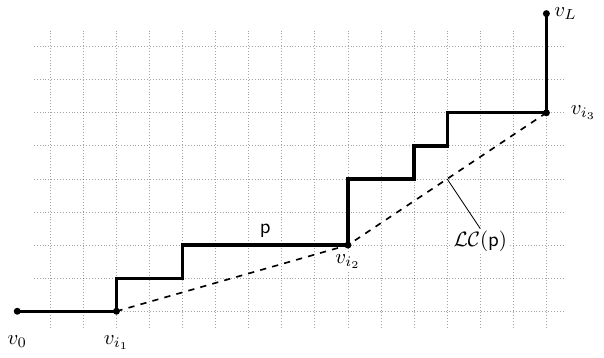}
    \caption{An up-right path $\sfp$ and its lower convex envelope $\mathcal{LC}(\sfp)$.}
    \label{fig:LC}
\end{figure}

\begin{definition}
    Let $\sfp=(v_0,\dots,v_L)$ be an up-right path in a rectangle $\sfR$. Define the set of all south-east extremal points of $\sfp$
    \begin{equation}
        \mathrm{LC}(\sfp) = (v_{i_0},\dots,v_{i_k}),
        \qquad 
        \text{with} 
        \qquad
        0=i_0<i_1<\dots<i_k=L,
    \end{equation}
    such that
    \begin{equation}
        \sfp \subset \NW(\mathcal{L}\bigl(v_{i_{j-1}},v_{i_{j}}) \bigr)
        \quad
        \text{for } j=1,\dots,k
        \quad
        \text{and}
        \quad
        \sfp \cap \SE(v_{i_j}) = v_{i_j}
         \quad
        \text{for } j=1,\dots,k-1
    \end{equation}
    Also define the \emph{lower convex envelope} of $\sfp$ as 
    \[
        \mathcal{LC}(\sfp) = \text{broken line joining } v_{i_0},v_{i_1},\dots,v_{i_k}.
    \]
    For a depiction, see \Cref{fig:LC}.
\end{definition}

In words, the set $\mathrm{LC}(\sfp)$ consists of the endpoints of the path $\sfp$ and of all the vertices $v_i$ where the path has an east-north corner and that sits at the boundary of the convex envelope of $\sfp$. 

The next lemma establishes that the trajectory of the path $\sfp_1$ is close to the lower convex envelope of $\sfp_2$.
 
\begin{lemma} \label{lem:proximity_p1_LCp2}
    Assume the hypotheses of \Cref{prop:proximity_p1_p2}. Then, for all $D \ge 0$, we have
    \begin{equation} \label{eq:proximity_p1_LCp2}
        \mathbb{P}\left[ \max_{z \in \sfp_1} d\left(z,\mathcal{LC}(\sfp_2)\right) > 3 D \right] \le 12000 \pzcq^4 (2N+1)^{13} \exp\left\{ - 2\frac{D^2}{N} \right\}.
    \end{equation}
\end{lemma}

\begin{figure}
    \centering
    \includegraphics[width=0.75\linewidth]{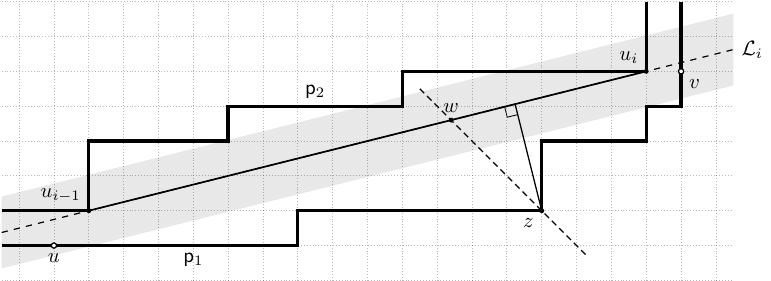}
    \caption{The construction used in \Cref{lem:proximity_p1_LCp2}. The gray shaded area consists of points at distance $\le 1$ from the line $\mathcal{L}_i$.}
    \label{fig:distance_LC}
\end{figure}

\begin{proof}
    Let us first assume, for later purpose, that $D\ge 25$. Such assumption is harmless since the bound \eqref{eq:proximity_p1_LCp2} holds trivially for $0\le D<25$ (and $3D<\sqrt{2}N$) by a numerical evaluation of the right hand side.
    Let $\sfp_2 = (v_0,\dots,v_L)$ and
    \begin{equation}
        \mathrm{LC}(\sfp_2) = ( u_0,u_1,\dots,u_{k-1},u_k ).
    \end{equation}
    Define the lines
    \begin{equation}
        \mathcal{L}_i = \mathcal{L}(u_{i-1},u_i),
        \qquad
        \text{for }
        i=1,\dots,k.
    \end{equation}
    and the sets
    \begin{equation}
        S_i = \left\{ z \in \Lambda_N : d(z,\mathcal{L}_i) \le 1 \right\}.
    \end{equation}
    (Notice that the first and last vertices of $\sfp_1$ in $\Lambda_N$ are $(1,1)$ and $(N,N)$ and are at distance one from the corresponding vertices of $\sfp_2$.) It is clear that
    \[
        \left| S_i \cap \sfp_1 \right| \ge 2
        \qquad
        \text{for all } i=1,\dots,k.
    \]
    Also for every $u,v \in S_i$ with $v\in \NE(u)$, we have
    \begin{equation} \label{eq:distance_point_and_lines}
        d \bigl(z, \mathcal{L}(u,v) \bigr)+1 \ge d(z, \mathcal{L}_i), 
        \qquad
        \text{for all } z \in \mathsf{Rect}(u,v).
    \end{equation}
    Suppose that a vertex $z\in\sfp_1$ is such that $d(z,\mathcal{LC}(\sfp_2))>3D$. Necessarily we have $z\in\Lambda_N$, since the endpoints of $\sfp_1$ are at distance one from those of $\sfp_2$.
    Then, calling $w \in \mathcal{LC}(\sfp_2) \cap \mathcal{L}_i$ the only point of the form $w=z+(-s,s)$ for some $s\in \mathbb{R}$ (that is $w$ is on the anti-diagonal passing through $z$) we have, as depicted in \Cref{fig:distance_LC},
    \begin{equation} \label{eq:distance_point_and_lines_2}
        d(z,\mathcal{L}_i) \ge \frac{1}{\sqrt{2}} d(z,w) \ge \frac{1}{\sqrt{2}} d\bigl(z,\mathcal{LC}(\sfp_2) \bigr) \ge \frac{3}{\sqrt{2}}D.
    \end{equation}
    The first inequality follows from the fact that $\mathcal{L}_i$ is an up-right slanted line and $w$ is one of its points. Then, fixing $w$, the point-to-line distance $d(z,\mathcal{L}_i)$ is minimized when $\mathcal{L}_i$ is either horizontal or vertical, in which cases the first inequality in \eqref{eq:distance_point_and_lines_2} is an equality. It is clear $\sfp_1$ visits $S_i$ both before and after $z$ and we can choose two such visits $u,v$, respectively, so that $z\in\mathsf{Rect}(u,v)$. Combining \eqref{eq:distance_point_and_lines} and \eqref{eq:distance_point_and_lines_2} we have, for such $u,v \in S_i$
    \[
        d(z,\mathcal{L}(u,v)) > \frac{3}{\sqrt{2}}D-1 \ge 2D+2,
    \]
    where the second inequality holds for $D\ge 25$.
    The above elementary considerations show the following inclusion of events 
    \begin{equation*}
            \left\{ \max_{z\in \sfp_1} d\bigl( z, \mathcal{LC}(\sfp_2) \bigr) > 3D \right\} \subseteq \bigcup_{i=1}^k \bigcup_{\substack{u,v \in S_i \\ v \in \NE(u)}} \left\{ u,v\in \sfp_1, \max_{z \in \sfp_1 \cap \mathsf{Rect}(u,v)} d\bigl(z,\mathcal{L}(u,v) \bigr)>2D+2 \right\}. 
    \end{equation*}
    Then, we have
    \begin{equation}
        \begin{split}
            &\mathbb{P}\left[ \max_{z \in \sfp_1} d\bigl( z, \mathcal{LC}(\sfp_2) \bigr) > 3D \right]
            \\
            & 
            \le \mathbb{E} \left[ \sum_{i=1}^k \sum_{u,v \in S_i} \mathbb{P}^{\sfp_2,+\infty}_{\Lambda_N} \left[ u,v \in \sfp_1, \max_{z \in \sfp_1 \cap \mathsf{Rect}(u,v)} d\bigl(z,\mathcal{L}(u,v)\bigr)>2D+2 \right] \right]
            \\
            & 
            \le \mathbb{E} \left[ \sum_{i=1}^k \sum_{u,v \in S_i, v \in \NE(u)} \mathbb{P}^{\sfp_2,+\infty}_{\mathsf{Rect}(u,v)} \left[ \max_{z \in \sfp_1} d\bigl(z,\mathcal{L}(u,v)\bigr)>2D+2 \right] \right]
            \\
            & \le \mathbb{E} \left[ \sum_{i=1}^k \sum_{u,v \in S_i, v \in \NE(u)} 12000 \pzcq^4 (2N+1)^8 \exp\left\{ - 2\frac{D^2}{N} \right\} \right]
            \\
            & \le 12000 \pzcq^4 (2N+1)^{13} \exp\left\{ - 2\frac{D^2}{N} \right\}.
        \end{split}
    \end{equation}
    Above we used a union bound in the first inequality, where the external expectation is with respect to the paths $\sfp_2,\dots,\sfp_N$. In the second inequality we conditioned first the path $\sfp_1$ to go through $u,v$ and later we used the Gibbs property to replace $\mathbb{P}^{\sfp_2,+\infty}_{\Lambda_N}$ with $\mathbb{P}^{\sfp_2,+\infty}_{\mathsf{Rect}(u,v)}$. In the third inequality we used \eqref{eq:bound_constrained_path}, which is possible since the path $\sfp_2$ lies north-west of $\mathcal{L}_i$ and therefore it cannot protrude south-east of  diagonal $\mathcal{L}(u,v)$ by more than 2. Hence, to use \eqref{eq:bound_constrained_path} one can pick $D_0 = 2$. Finally, the last inequality follows from the fact that $k\le (2N+1)$ and the size of $S_i$ is smaller than $(2N+1)^2$.
\end{proof}

The next lemma proves that the path $\sfp_2$ stays close to its lower convex envelope.

\begin{lemma} \label{lem:proximity_p2_LCp2}
    Assume the hypotheses of \Cref{prop:proximity_p1_p2}. Then, for all $D \ge 0$, we have
    \begin{equation} \label{eq:proximity_p2_LCp2}
        \mathbb{P}\left[ \max_{z \in \sfp_2} d\left(z,\mathcal{LC}(\sfp_2)\right) > 9D \right] \le 24000 \pzcq^4 (2N+1)^{13}  \exp\left\{ - \frac{2D^2}{N} \right\}
    \end{equation}
\end{lemma}

\begin{proof}
    To shorten the notation, denote $\mathcal{LC} = \mathcal{LC}(\sfp_2)$. It is convenient to put ourself in the event that the path $\sfp_1$ remains close to $\mathcal{LC}$, whose complement can be controlled by \Cref{lem:proximity_p1_LCp2}. We have
    \begin{equation} \label{eq:distance_p2_LC_split}
        \begin{split}
            &
            \mathbb{P} \left[ \max_{z \in \sfp_2 } d \bigl( z , \mathcal{LC} \bigr) > 9D \right] 
            \\
            &
            \le 
            \mathbb{P} \left[ \max_{z \in \sfp_1 } d \bigl( z , \mathcal{LC} \bigr) > 3D \right]
            + \mathbb{P} \left[ \max_{z \in \sfp_2 } d \bigl( z , \mathcal{LC} \bigr) > 9D,  \max_{z \in \sfp_1 } d \bigl( z , \mathcal{LC} \bigr) \le  3D\right]
            \\
            &
            \le 
            12000 \pzcq^4 (2N+1)^{13} e^{ - \frac{2D^2}{N}}
            + \mathbb{P} \left[ \max_{z \in \sfp_2} d \bigl( z , \mathcal{LC} \bigr) > 9D ,  \max_{z \in \sfp_1 } d \bigl( z , \mathcal{LC} \bigr) \le  3D\right],
        \end{split}
    \end{equation}
    where in the second inequality we used \eqref{eq:proximity_p1_LCp2}. The path $\sfp_2$ can deviate from its lower convex envelope $\mathcal{LC}$ only through a north-west excursion away from $\mathcal{LC}$. 
    Since the first and last segments of $\mathcal{LC}$ are contained in $\sfp_2$, any such excursion has both endpoints in $\Lambda_N$.
    Thus, for any $u,v \in \sfp_2$, with $v \in \NE(u)$, we define the upper triangular region
    \[
        T(u,v) = \mathsf{Rect}(u,v) \cap \NW \bigl( \mathcal{L}(u,v) \bigr)
    \]
    and the following inclusion of events hold
    \begin{equation}
        \begin{split}
            &
            \left\{ \max_{z \in \sfp_2 } d \bigl( z , \mathcal{LC} \bigr) > 9D,  \max_{z \in \sfp_1 } d \bigl( z , \mathcal{LC} \bigr) \le  3D \right\} 
            \\
            &
            \subseteq 
            \bigcup_{\substack{u,v\in\sfp_2\cap\Lambda_N\\v\in\NE(u)}}
            \left\{ \max_{z \in \sfp_2 \cap T(u,v) } d \bigl( z , \mathcal{L}(u,v) \bigr) > 9D, \max_{z \in \sfp_1 \cap \mathsf{Rect}(u,v)} d \bigl( z , \mathcal{L}(u,v) \bigr) \le  3D \right\}.
        \end{split}
    \end{equation}
    Restricting the maximization to upper triangular regions $T(u,v)$ is useful, as monotonicity allows to upper bound the event of a north-west excursion of $\sfp_2$ away from $\mathcal{L}(u,v)$ by the bridge law without the north-west barrier $\sfp_3$. We have
    \begin{equation} \label{eq:distance_p2_LC_split_NW}
        \begin{split}
            &
            \mathbb{P} \left[ \max_{z \in \sfp_2} d \bigl( z , \mathcal{LC} \bigr) > 9D ,  \max_{z \in \sfp_1 } d \bigl( z , \mathcal{LC} \bigr) \le  3D\right]
            \\
            &
            \le \sum_{\substack{u,v \in \Lambda_N,\\ v\in \NE(u)}} \mathbb{E} \left[ \mathbf{1}_{\max_{z \in \sfp_1 \cap \mathsf{Rect}(u,v) } d \bigl( z , \mathcal{L}(u,v) \bigr) \le  3D} \cdot \mathbb{P}_{\mathsf{Rect}(u,v)}^{\sfp_3,\sfp_1} \left[ \max_{z \in \sfp_2 \cap T(u,v) } d \bigl( z , \mathcal{L}(u,v) \bigr) > 9D \right]\right]
            \\
            &
            \le \sum_{\substack{u,v \in \Lambda_N,\\ v\in \NE(u)}}
            \mathbb{E} \left[ \mathbf{1}_{\max_{z \in \sfp_1 \cap \mathsf{Rect}(u,v) } d \bigl( z , \mathcal{L}(u,v) \bigr) \le  3D} \cdot \mathbb{P}_{\mathsf{Rect}(u,v)}^{-\infty,\sfp_1} \left[ \max_{z \in \sfp_2 \cap T(u,v) } d \bigl( z , \mathcal{L}(u,v) \bigr) > 9D \right]\right]
            \\
            &
            \le 12000 \pzcq^4 (2N+1)^{12} \exp\left\{ -2 \frac{D^2}{N} \right\}.
        \end{split}
    \end{equation}
    Above, the external expectations are with respect to the paths $\sfp_1,\sfp_3,\dots,\sfp_N$ and with respect to the path $\sfp_2$ outside of the rectangle $\mathsf{Rect}(u,v)$. The internal probability is the random walk bridge law for $\sfp_2$, obtained by first conditioning $\sfp_2$ to go through $u,v$. This, along with the union bound explains the first inequality. In the second inequality we removed the effect of the north-west boundary $\sfp_3$ using monotonicity of \Cref{prop:monotonicity_paths_with_barriers}. In the third inequality we used \eqref{eq:bound_constrained_path} and the fact that the summation has at most $(2N+1)^4$ terms. To employ \eqref{eq:bound_constrained_path}, one could pick $D_0= 3D+1$ and use the fact that $9D \ge 2D+D_0$ for $D\ge 1$; for $D\in [0,1)$ the bound \eqref{eq:proximity_p2_LCp2} trivially holds. Combining \eqref{eq:distance_p2_LC_split} and \eqref{eq:distance_p2_LC_split_NW} proves \eqref{eq:proximity_p2_LCp2}.
\end{proof}

\begin{proof}[Proof of \Cref{prop:proximity_p1_p2}]
    We will show that both paths $\sfp_1$ and $\sfp_2$ are close to the lower convex envelope of $\sfp_2$. It is clear that
    \begin{equation}
        \left\{ \max_{z \in \sfp_1} d(z,\sfp_2) >12D \right\} \subseteq \left\{ \max_{z \in \sfp_1} d\bigl(z, \mathcal{LC}(\sfp_2 ) \bigr) >3D \right\} \cup \left\{ \max_{z \in \sfp_2} d \bigl( z, \mathcal{LC}(\sfp_2 ) \bigr) >9D \right\}. 
    \end{equation}
    Then, a union bound and the application of \Cref{lem:proximity_p1_LCp2} and \Cref{lem:proximity_p2_LCp2} implies \eqref{eq:proximity_p1_p2}.
\end{proof}

\section{The geometric tangent method: proof of the arctic curve theorem}

In this section we finally prove \Cref{thm:main_intro}, which constitutes the main result of this paper. We follow the argument outlined in \Cref{subs:intro_monotonicity}. We first establish the concentration estimates of \Cref{thm:concentration_ineq_intro} using \Cref{thm:expansion_generating_function_intro}. Subsequently, we apply the tangency and proximity estimates established in \Cref{sect:conc_estimates}.

\subsection{Elementary properties of \texorpdfstring{$\mathcal{G}$}{G}.} \label{subs:generic_properties}

Recall the definition of the function $\gamma(\xi)$ from \eqref{eq:gamma_xi}. Below we write 
\[
    t(\xi) = \log \gamma(\xi).
\]
 
 \begin{lemma} \label{lem:growth_G'}
     Let $\mathcal{G}$ be as in \Cref{def:rate_fn_G}. $\mathcal{G}$ extends to a twice continuously differentiable function on $[0, \infty)$.  $\mathcal{G}'$ is strictly increasing, with $\mathcal{G}'([0, \infty)) = [\kappa, 1)$ for some $\kappa >0$. Also, $\mathcal{G}''$ is bounded with $\mathcal{G}''(0) > 0$. If $\phi$ is such that $\kappa<\phi< 1-\delta$, for some $\delta>0$ and $\mathcal{G}'(t) = \phi$, then $t \le -C\log\delta$, for some $C$ dependent only on the six-vertex weights $\pzca, \pzcb, \pzcc$. 
 \end{lemma}

 \begin{proof}
      By differentiating \eqref{eq:rate_fn_G} with respect to $\xi$, we obtain 
     \begin{equation}
         \mathcal{G}'(t(\xi)) t'(\xi) = \partial_\xi \log F(\xi),
     \end{equation}
     where we write $F$ to represent $F_\mathrm{d}, F_\mathrm{c}$ or $F_\mathrm{af}$ as appropriate (see \Cref{def:rate_fn_G}).
     
     We will now present the argument for the disordered phase. Since the calculations in the other phases are similar, we will omit them. We parameterize the six-vertex weights as in \eqref{eq:weights_disordered} and thus we have 
     \begin{equation}
         t'(\xi) = \partial_\xi \log(\gamma(\xi)) = \cot(\eta + \lambda+\xi) + \cot(\eta-\lambda-\xi),
     \end{equation}
     and, using \eqref{eq:rate_fn_dis}, we have
     \begin{equation}
         \partial_\xi\log F(\xi) = \cot(\eta + \lambda+\xi) + \frac{\pi}{2\eta} \cot \left( \frac{\pi \xi}{2\eta}\right) + \frac{\pi}{2\eta}\tan \left(\frac{\pi(\lambda+\xi)}{2\eta} \right) - \cot \xi.
     \end{equation}
     Thus we obtain 
     \begin{equation} \label{eq:explicit_G'}
     \begin{aligned}
          \mathcal{G}'(t(\xi)) &= \frac{\cot(\eta + \lambda+\xi) + \frac{\pi}{2\eta} \cot \left( \frac{\pi \xi}{2\eta}\right) + \frac{\pi}{2\eta}\tan \left(\frac{\pi(\lambda+\xi)}{2\eta} \right) - \cot \xi}{\cot(\eta + \lambda+\xi) + \cot(\eta-\lambda-\xi)} \\
          &= \frac{h(\xi+\eta+\lambda) - h(\xi)}{h(\xi+\eta+\lambda) + h(\eta-\lambda-\xi)},
     \end{aligned}
     \end{equation}
     where we have introduced the auxiliary function 
     \begin{equation}
         h(s) := \cot s - \frac{\pi}{2\eta} \cot \left(\frac{\pi}{2\eta}s \right).
     \end{equation}
     It is clear that as $\xi \to \eta - \lambda$ (equivalently, as $t \to \infty$), $\mathcal{G}' \to 1$. It is also clear from this expression that $\mathcal{G}'$ is strictly increasing and $\mathcal{G}'(0) > 0$. To show $\mathcal{G}''(0) > 0$, we compute 
     \begin{equation} 
        \begin{aligned}
        \mathcal{G}''(0)t'(0) =\frac{h(\eta-\lambda)[h'(\eta+\lambda)-h'(0)]}{[h(\eta+\lambda)+h(\eta -\lambda)]^2}+\frac{h(\eta+\lambda)[h'(\eta-\lambda)-h'(0)]}{[h(\eta+\lambda)+h(\eta-\lambda)]^2}.
        \end{aligned}
     \end{equation}
    By a direct computation of $h'$ and $h''$, it is clear $h, h'$ are increasing functions on $[0, 2\eta)$. Coupled with $t'(0) > 0$, we conclude $\mathcal{G}''(0) > 0$. By \eqref{eq:explicit_G'}, $\mathcal{G}'(t(\xi))$ has removable singularities at the endpoints. Since $1/t'(\xi)$ is bounded, so is $\mathcal{G}''$.  
     
     Now suppose that $\phi$ is as in the statement of the lemma. If $\xi = \eta - \lambda -\varepsilon$, then 
     \begin{equation}
         \mathcal{G}'(t(\xi)) = 1- \left(\cot(\eta - \lambda) - \frac{\pi\tan \left(\frac{\pi \lambda}{2\eta} \right) }{2\eta} \right)\varepsilon+ O(\varepsilon^2),
     \end{equation}
     from which it follows that, choosing $\varepsilon$ such that 
     \[
     \left(\cot(\eta - \lambda) - \frac{\pi\tan \left(\frac{\pi \lambda}{2\eta} \right) }{2\eta} \right)\varepsilon = \frac{\delta}{2},
     \]
     we have $\mathcal{G}'(t(\xi)) =\phi$ for some $\xi < \eta - \lambda-\varepsilon$, and finally, using 
     \begin{equation}
         t(\xi) = \log(\sin(\eta-\lambda))+\log(\sin(\eta+\lambda+\xi)) - \log(\sin(\eta-\lambda-\xi)) - \log(\sin(\eta+\lambda)),
     \end{equation}
     we obtain that $t(\xi) \le -C\log\delta$, finishing the proof.
 \end{proof}

\subsection{Concentration estimates for \texorpdfstring{$\Phi_N$}{Phi N}.} %

Throughout this subsection we assume that the Boltzmann weights $\pzca,\pzcb,\pzcc$ satisfy $\Delta<1$ and we write $\pzcq = \pzcc/\pzcb$ as in \Cref{sect:conc_estimates}. To ease the notation we will write $\mathbb{P}$ in place of $\mathbb{P}_n^{\mathrm{DW}}$ when the event concerns $K_n$ and in place of $\mathbb{P}_{N,L}^{\mathrm{augDW}}$ when the event concerns $\Phi_N$.

\begin{proposition} \label{prop: estimate for c type vertex}
    
    Let $N\ge 2$ and let $x \in [\![1,N]\!]$ be such that
    \[
        \mathcal{G}'(t_x) = \frac{x-1}{N-1},
    \]
    for some $t_x$ in a fixed compact subset of $(0,\infty) \setminus \{ \log(1+\pzcc/\pzcb) \}$.
    Then, for all $\varepsilon \in (0, 1/2)$, one has the lower bound 
    \begin{equation} \label{eq:Gartner-Ellis_Lower_bound}
        \begin{split}
            &\mathbb{P}[|K_N -x| \le N^{1-\varepsilon}] 
            \\
            &\ge \bigl(1-o(1)\bigr)\mathcal{C}_N(t_x) \exp \left\{-(N-1) \mathcal{G}^*\left(\frac{x-1}{N-1} \right)  -t_xN^{1-\varepsilon}\right\},
        \end{split}
    \end{equation}
    where $\mathcal{G}^*$ denotes the Legendre transform of $\mathcal{G}$. 
\end{proposition}

\begin{remark}
    The inequality \eqref{eq:Gartner-Ellis_Lower_bound} is a variant of the G\"artner--Ellis lower bound from large deviation theory; see for example \cite{dembozeitouni2010}. The corresponding upper bounds are given in \Cref{lemma: lower tail for Phi} and \Cref{thm: concentration for Phi} and for those we use a Chernoff bound.
\end{remark}

\begin{proof}[Proof of ~\Cref{prop: estimate for c type vertex}]

    Fix $x, \varepsilon$ as in the statement of the proposition. 
    Define the exponentially tilted measure 
    \begin{equation}
        \mathbb{P}_t [K_N = k] := \frac{e^{tk}\mathbb{P}[K_N =k]} {e^th_N(e^t)}. 
    \end{equation}
    Let us first estimate the probability of the event $\{|K_N-x| \geq N^{1-\varepsilon}\}$ under $\mathbb{P}_t$ by considering the two tails separately,
    \begin{align} \label{eq:split_two_terms}
        \mathbb{P}_t[|K_N-x| \geq N^{1-\varepsilon}]
        &\leq \mathbb{P}_t[K_N-x \geq N^{1-\varepsilon}]
        + \mathbb{P}_t[x-K_N \geq N^{1-\varepsilon}].
    \end{align}
    For the first term, let $s>0$ be small. By a Chernoff bound, assuming the asymptotic expression of $h_N$ given in \Cref{thm:expansion_generating_function_intro} is valid on $[t, t+s]$, we have
    \begin{equation} \label{eq:taylor_expand_G}
    \begin{aligned}
        &\mathbb{P}_t[K_N-x \geq N^{1-\varepsilon}] \\
        &\leq \mathbb{E}_t[e^{sK_N}]
        e^{-s(x+N^{1-\varepsilon})} 
        = \frac{h_N(e^{t+s})}{h_N(e^t)}
        e^{-s(x-1+N^{1-\varepsilon})} \\
        &= \frac{\mathcal{C}_N(t+s)}{\mathcal{C}_N(t)} \exp\left\{
        (N-1)[\mathcal{G}(t+s)-\mathcal{G}(t)]
        -s(x-1+N^{1-\varepsilon})+O(1)
        \right\} \\
        &= \frac{\mathcal{C}_N(t+s)}{\mathcal{C}_N(t)}
      \exp\left\{
        s(N-1)\left[\mathcal{G}'(t)-\frac{x-1}{N-1}\right]
        +O(Ns^2)-sN^{1-\varepsilon}+O(1)
        \right\},
    \end{aligned} 
    \end{equation}
    where in the last equality we have done a Taylor expansion of $\mathcal{G}$. Choose $t=t_x$ so that
    \[
        \mathcal{G}'(t_x)=\frac{x-1}{N-1},
    \]
    and take $s=N^{-1/2}$. For $N$ sufficiently large, \eqref{eq:estimate_h_N_intro} holds uniformly on $[t_x-s,t_x+s]$. Then \eqref{eq:taylor_expand_G} implies 
    \begin{equation}
        \mathbb{P}_{t_x}[K_N-x \geq N^{1-\varepsilon}]
        \leq \frac{\mathcal{C}_N(t_x+s)}{\mathcal{C}_N(t_x)}\exp\left\{-N^{1/2-\varepsilon}+O(1)\right\}.
    \end{equation}
    Since $\mathcal{C}_N$ is bounded above and away from $0$ locally uniformly, by the explicit expressions of \Cref{thm:asympt_h_N_dis,thm: asympt_h_N_critical,thm:h_N_asympt_af} we obtain
    \begin{equation}
        \mathbb{P}_{t_x}[K_N-x \geq N^{1-\varepsilon}]
        \leq \exp\left\{-N^{1/2-\varepsilon}+O(1)\right\}.
    \end{equation}
    
    Similarly, for the second term in \eqref{eq:split_two_terms},
    \begin{equation}
    \begin{aligned}
        \mathbb{P}_{t_x}[x-K_N \geq N^{1-\varepsilon}]
        &\leq \mathbb{E}_{t_x}[e^{-sK_N}]
        e^{s(x-N^{1-\varepsilon})} \\
        &= \frac{h_N(e^{t_x-s})}{h_N(e^{t_x})}
        e^{s(x-N^{1-\varepsilon}-1)} \\
        &\leq \exp\left\{-N^{1/2-\varepsilon}+O(1)\right\}.
    \end{aligned}
    \end{equation}
    
    Hence, for $\varepsilon \in (0,1/2)$,
    \[
        \mathbb{P}_{t_x}[|K_N-x| \geq N^{1-\varepsilon}]
        \leq 2\exp\left\{-N^{1/2-\varepsilon}+O(1)\right\}.
    \]
    Thus, we obtain
    \begin{equation}
    \begin{aligned}
        \mathbb{P}[|K_N-x|\leq N^{1-\varepsilon}]
        &\geq
        \mathbb{P}_{t_x}[|K_N-x|\leq N^{1-\varepsilon}]
        e^{t_x} h_N(e^{t_x})e^{-t_x(x+N^{1-\varepsilon})} \\
        &= (1-o(1))\mathcal{C}_N(t_x)
        \exp\left\{
        (N-1)\mathcal{G}(t_x)-t_x(x-1)-t_xN^{1-\varepsilon}
        \right\} \\
        &= (1-o(1))\mathcal{C}_N(t_x)
        \exp\left\{
        -(N-1)\mathcal{G}^*\left(\frac{x-1}{N-1}\right)
        -t_x(N^{1-\varepsilon}) 
        \right\}.
    \end{aligned}
    \end{equation}
    This proves the lower bound.
\end{proof}

\begin{lemma} \label{lemma: lower tail for Phi}
    Let $L=\lfloor uN\rfloor$ for some fixed $u>0$ and let $\kappa$ be as in \Cref{lem:growth_G'}.
    Then, there exists $c_0>0$ dependent only on the parameters $\pzca, \pzcb, \pzcc$ such that
    \[
        \mathbb{P}[\Phi_N\leq N\kappa]\leq 200 (N+1)^4(L+1)^2 \min(\pzcq^2, \pzcq^{-2})\exp\left\{-c_0\min \{ 1, u^2\} N \right\}
    \]
    for all sufficiently large $N$.
\end{lemma}

\begin{proof}
    We will begin the proof by fixing a small perturbation $\delta$ to $\kappa$, which we will use to control the probability of the event $\{ \Phi_N \le N\kappa\}$.

    First note if $\varepsilon>0$ is sufficiently small, and $t$ is such that $\mathcal{G}'(t) = \kappa+\varepsilon$, we can use that $\mathcal{G}'(0) = \kappa$ and $\mathcal{G}''(0) > 0$ to get $t \le \frac{2\varepsilon}{\mathcal{G}''(0)}$.
    
    We will fix $\delta > 0$ small as follows. Let $a >0$ be small and independent of $N$, such that 
    \begin{equation}
        a \le \frac{\pzcq \mathcal{G}''(0)}{8(1+\pzcq)} \qquad  \text{and} \qquad \kappa+2a < 1,
    \end{equation}
    and also
    \begin{equation}
        \mathcal{G}'(t) = \kappa+ 2a \implies t \le \frac{4a}{\mathcal{G}''(0)}.
    \end{equation}
    Let $\delta = 2a \min(1,u)$. Let $\mathcal{G}'(t_\delta)=\kappa+ \delta$, so that
    \begin{equation} \label{eq:t_delta}
        t_\delta \le \frac{2\delta}{\mathcal{G}''(0)} \le \frac{4a \min (1, u)}{\mathcal{G}''(0)} \le \frac{\pzcq}{2(1+\pzcq)} \min(1, u). 
    \end{equation}
    
    We remark also that we can assume $t_\delta$ is sufficiently small that it is bounded away from $\log(1+ \pzcc/\pzcb)$. In particular, \Cref{prop: estimate for c type vertex} continues to hold.
    
    In what follows, by a slight abuse of notation, we will assume
    $\lfloor N(\kappa+\delta)\rfloor+1 = N(\kappa+\delta)+1$ and $\lfloor N(\kappa+\delta) - N^{3/4} \rfloor = N(\kappa+\delta) - N^{3/4} $. It will be clear that the proof is unaffected by this assumption. Assume also that $N$ is sufficiently large that $ N(\kappa+\delta) - N^{3/4} >N\kappa$. 

    Set $x_N = N(\kappa+ \delta)+1$. By \eqref{eq:prob_Phi_N_intro}, for $k \le N\kappa$, we have
    \begin{equation} \label{eq:upper_bound_Phi}
        \begin{aligned}
        \mathbb{P}[\Phi_N=k]
        &\le \frac{Z_\pzcq(k-1,L)\mathbb{P}[K_{N+1}=k]}
        {\sum_{|m-x_N|\le N^{3/4}}Z_\pzcq(m-1,L)\mathbb{P}[K_{N+1}=m]}\\
        &\le \frac{Z_\pzcq(k-1,L) \mathbb{P}[K_{N+1}=k]}{\mathbb{P}[|K_{N+1}-x_N| \le N^{3/4}]\min_{|m-x_N|\le N^{3/4}} Z_\pzcq(m-1, L) }.
        \end{aligned}
    \end{equation}
    Applying \Cref{prop: estimate for c type vertex}, with $t_\delta $ as in \eqref{eq:t_delta},
    \begin{equation}
        \mathbb{P}[|K_{N+1}-x_N| \le N^{3/4}] \ge \frac{\mathcal{C}_{N+1}(t_\delta)}{2} \exp \left\{-N \mathcal{G}^*\left(\kappa+\delta \right) -t_\delta N^{3/4}\right\} (1+O(N^{-\mathfrak{d}})).
    \end{equation}
    We also have the following simple inequality from a Chernoff bound,
    \begin{equation}
        \begin{aligned}
            \mathbb{P}[K_{N+1} = k] \le \mathbb{E}[e^{t_\delta K_{N+1}}] e^{-t_\delta k} =\mathcal{C}_{N+1}(t_\delta) \exp \left\{ N \mathcal{G}(t_\delta)-t_\delta(k-1)\right\} (1+ O(N^{-\mathfrak{d}})).
        \end{aligned}
    \end{equation}
    Substituting the above two bounds into \eqref{eq:upper_bound_Phi}, and using the monotonicity of $Z_\pzcq$ in the first argument,
    \begin{align} \label{eq:upper_bound_Phi_revised}
        \mathbb{P}[\Phi_N = k] \le \frac{2Z_\pzcq(k-1, L)}{Z_\pzcq(x_N- N^{3/4}-1, L)} \exp \left\{(x_N-k) t_\delta + t_\delta N^{3/4} \right\}(1+ O(N^{-\mathfrak{d}})).
    \end{align}
    To control the ratio of the expressions in $Z_\pzcq$, we use \Cref{lem:bounds_free_path_partition} to obtain
    \begin{equation} \label{eq:ratio_of_free_paths}
        \begin{aligned}
            \frac{Z_\pzcq(k-1, L)}{Z_\pzcq(x_N-N^{3/4}-1, L)} &\le 100 (N+1)^2 (L+1)^2\min(k,L+1) \max(\pzcq^2, \pzcq^{-2}) \\ &\quad{}\times e^{\Theta(k-1, L) - \Theta(x_N-N^{3/4}-1, L)}.
        \end{aligned}
    \end{equation}

    Recall the definition of $\Theta$ from \eqref{eq:Theta_function}. For $0<s\le 1$, denote by $\ell^*(s)$ the maximizing argument in the definition of $\Theta(s,u)$. A direct computation yields
    \begin{equation} \label{eq:implicit_condition}
        \partial_s\Theta(s,u)=\log\frac{s}{s-\ell^*(s)},\qquad
        \ell^*(s)^2=\pzcq^2(s-\ell^*(s))(u-\ell^*(s)).
    \end{equation}
    This yields the bound
    \begin{equation}
       \ell^*(s) \ge \frac{\pzcq}{1+\pzcq} \min ( s, u),
    \end{equation}
    using that $(s-\ell^*(s) )(u-\ell^*(s) ) \ge (\min(s,u) - \ell^*(s))^2$. This in turn gives
    \begin{equation}
        \partial_s\Theta(s,u) = - \log \left(1- \frac{\ell^*(s)}{s}\right) \ge \frac{\ell^*(s)}{s} \ge \frac{\pzcq}{1+\pzcq} \min(1, u/s) \ge \frac{\pzcq}{1+\pzcq}\min(1, u),
    \end{equation}
    where we are using the inequality $\log(1-x) \le -x $ for $|x| < 1$ and that $s \le 1$. We have, by the mean value theorem,
    \begin{equation}
        \Theta\left(\frac{k-1}{N},u\right) - \Theta\left(\frac{x_N - N^{3/4}-1}{N},u\right) \le -\frac{\pzcq}{1+\pzcq}\min(1, u) \left[\frac{x_N - N^{3/4} -k}{N} \right],
    \end{equation}
    and using homogeneity of $\Theta$, we get
    \begin{equation}
        \Theta(k-1, L) - \Theta(x_N-N^{3/4}-1, L) \le -\frac{\pzcq}{1+\pzcq}\min(1, u) \left[x_N - N^{3/4} -k \right]
    \end{equation}
    Thus, we obtain, from \eqref{eq:ratio_of_free_paths} and \eqref{eq:upper_bound_Phi_revised}, with $k \le N \kappa$,
    \begin{equation}
        \begin{aligned}
            &\mathbb{P}[\Phi_N = k] \\
            &\le 200 (N+1)^2(L+1)^2 \min(k, L+1) \max(\pzcq^2, \pzcq^{-2}) \\
           &\quad \times \exp \left\{(x_N-k)\Bigl(t_\delta-\frac{\pzcq}{1+\pzcq}\min(1,u)\Bigr) +\left( t_\delta+ \frac{\pzcq}{1+\pzcq}\min(1, u) \right) N^{3/4} \right\}(1+ O(N^{-\mathfrak{d}})) \\
           &\le 200 (N+1)^3 (L+1)^2 \max(\pzcq^2, \pzcq^{-2}) \\
           &\quad \times \exp \left\{ - \frac{\pzcq a}{2(1+\pzcq)}\min(1, u^2)N +\left( \frac{3\pzcq}{2(1+\pzcq)}\min(1, u) \right) N^{3/4} \right\}(1+ O(N^{-\mathfrak{d}})),
        \end{aligned}
    \end{equation}
    where we are using that $t_\delta \le \frac{\pzcq}{2(1+\pzcq)} \min(1, u)$, that $x_N -k \ge N\delta$ and that $\delta =2 a\min(1,u)$. The result follows, since
    \begin{equation}
        \begin{split}
            &
            - \frac{\pzcq a}{2(1+\pzcq)}\min(1, u^2)N +\left( \frac{3\pzcq}{2(1+\pzcq)}\min(1, u) \right) N^{3/4}
            \\
            & = N \min(1, u^2) \left(- \frac{\pzcq a}{2(1+\pzcq)} +\left( \frac{3\pzcq}{2(1+\pzcq)} \right) \frac{N^{-1/4}}{\min(1,u)} \right)
        \end{split}
    \end{equation}
    and $u>0$ is fixed, so we can find the constant $c_0 > 0$ as in the statement of the lemma. We take a union bound over $k$ and decrease $c_0$ to absorb the constant depending on $\pzcq$.
\end{proof}
\begin{figure}
    \centering
    \includegraphics[width=\linewidth]{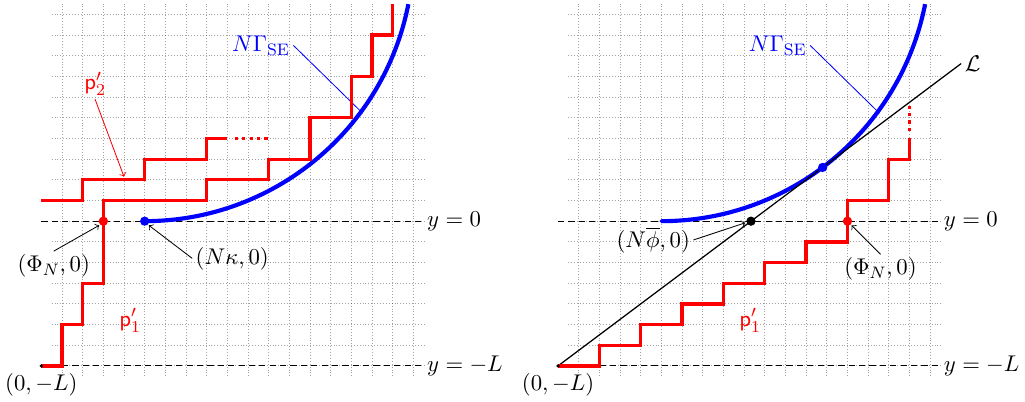}
    \caption{In the left panel we draw the setting of \Cref{lemma: lower tail for Phi}. $N\kappa$ should be thought of as the (approximate) average turning point of $\sfp_1$. In the right panel is the setting of \Cref{thm: concentration for Phi}. In the proof of that theorem, we can restrict to the event $\Phi_N \ge N \kappa$, thanks to \Cref{lemma: lower tail for Phi}.}
    \label{fig:phi_crossing}
\end{figure}

\begin{theorem} \label{thm: concentration for Phi}

    Let $z$, $u$ and $L$ be as in \Cref{thm:concentration_ineq_intro}. Write $\overline{\phi}=\overline{\phi}(z)$ and $t_\phi=\log z$, so that $\mathcal{G}'(t_\phi)=\overline{\phi}$.
    There exists $c>0$ depending only on $\pzca,\pzcb,\pzcc$ such that, for every $\varepsilon\in(0,1/2)$, for all sufficiently large $N$ and all $D>0$,
    \begin{equation}
        \begin{aligned}
            \mathbb{P}\left[
           |\Phi_N-N\overline{\phi}|\geq D
        \right]
        &\leq 400 (N+1)^4(L+1)^2\exp\left\{
            -c\frac{u^2}{1+u^2} \frac{D^2}{N} + C_\kappa N^{1-\varepsilon}
        \right\}
        \end{aligned}
    \end{equation}
    where
    \begin{equation} \label{eq:C_kappa}
        C_\kappa = C \left[ \log \left(1+ \frac{\pzcq^2u}{\kappa} \right) +t_\phi \right].
    \end{equation}

    Here $\kappa=\mathcal{G}'(0)$ as in \Cref{lem:growth_G'} and $C$ depends only on the weights.
\end{theorem}

\begin{proof}
    For $y > N \kappa$ we have
    \begin{align} \label{eq: deviation from concentration}
        \mathbb{P}\left[
            |\Phi_N-y|\geq D
        \right]
        &\leq \mathbb{P}[\Phi_N\leq N\kappa]
        +\sum_{\substack{x>N\kappa\\
            |x-y|\geq D}}
            \mathbb{P}[\Phi_N=x].
    \end{align}
    We can restrict our attention to the second summand in the above, since we have control over $\mathbb{P}[\Phi_N \le N\kappa]$ from \Cref{lemma: lower tail for Phi}.
    The two cases $\Phi_N\le N\kappa$ and $\Phi_N>N\kappa$ are illustrated in the left and right panels of \Cref{fig:phi_crossing}, respectively.

    As in the proof of \Cref{lemma: lower tail for Phi}, we suppress integer parts. Applying \eqref{eq:prob_Phi_N_intro} with $x_N=N\overline{\phi}+1$ and restricting the denominator to $|m-x_N|\le B$, where $B=(N+1)^{1-\varepsilon}$, we obtain by \Cref{prop: estimate for c type vertex} and the monotonicity of $Z_\pzcq$
    \begin{align} \label{eq:exp_for_Phi_N}
    \mathbb{P}[\Phi_N=y]\le 2\exp\left\{t_\phi(x_N-y+B)\right\}
        \frac{Z_\pzcq(y-1,L)}{Z_\pzcq(N\overline{\phi}-B,L)}.
    \end{align}

    Let $\ell^*(s)$ be as in \eqref{eq:implicit_condition}.

    By the mean value theorem,
    \begin{equation}
        \left|\Theta\left(\overline{\phi},u\right) -\Theta\left(\frac{N \overline{\phi}- B}{N},u\right) \right|\le \frac{B}{N} \sup_{s\in I_\phi} |\partial_s\Theta(s,u)|
    \end{equation}
    where $I_\phi = [\frac{N \overline{\phi}- B}{N}, \overline{\phi}]$. Using \eqref{eq:implicit_condition} yields the bound, for $s \in I_\phi$,
    \begin{equation}
        \partial_s\Theta(s,u) = \log \left(\frac{s}{s-\ell^*(s)}\right) = \log \left(1+ \frac{\ell^*(s)}{s} +\frac{{\ell^*(s)}^2}{s(s-\ell^*(s))}\right) \le \log\left( 1 + \frac{(1+\pzcq^2)u}{s}\right).
    \end{equation}
    Since $\overline{\phi} \ge \kappa,$ taking $N$ sufficiently large, one can assume $I_\phi \subseteq [\frac{\kappa}2, \infty)$ from which it follows that
    \begin{equation}
        \sup_{s\in I_\phi} |\partial_s\Theta(s,u)| \le C \log \left(1+ \frac{\pzcq^2u}{\kappa} \right).
    \end{equation}

    Applying \Cref{lem:bounds_free_path_partition} and absorbing the polynomial factors into the error in the exponent, we obtain
    \begin{align} \label{eq:ratio_of_path_entropy}
    \frac{Z_\pzcq(y-1,L)}{Z_\pzcq(N \overline{\phi}- B,L)}
    &\leq
    \exp\left\{
        N\left[
            \Theta\left(\frac{y-1}{N},u\right)
            -\Theta\left(\overline{\phi},u\right)
        \right]+ C\log \left(1+ \frac{\pzcq^2u}{\kappa} \right) N^{1-\varepsilon}
    \right\},
\end{align}
      Writing $J(s)=t_\phi s-\Theta(s,u)$ and putting \eqref{eq:exp_for_Phi_N} and \eqref{eq:ratio_of_path_entropy} together, we obtain, for $y \geq N\kappa$, that
    \begin{equation}\label{eq: upper bound for right tail}
    \mathbb P[\Phi_N=y]\le \exp\left\{-N\left[J\left(\frac{y-1}{N}\right)-J(\overline{\phi})\right]+C_\kappa N^{1-\varepsilon}\right\}.
    \end{equation}

    By \eqref{eq:u_z} and \eqref{eq:tangent_lines_intro}, $\ell^*(\overline{\phi})=\overline{\phi}(1-z^{-1})$ solves \eqref{eq:implicit_condition}. Hence, for $0<s\le 1$,
    \begin{equation}
        J'(\overline\phi)
    =t_\phi-\left.\partial_s\Theta(s,u)\right|_{s=\overline{\phi}}=0,
    \qquad
    J''(s)=-\partial_s^2\Theta(s,u).
    \end{equation}

    We will now compute a lower bound for $J''$. A direct computation yields
    \begin{equation}
        \partial_s^2\Theta(s,u)=\frac{1}s-\frac{1-(\ell^{*}(s))'}{s-\ell^*(s)},
    \end{equation}
    and we obtain, differentiating the implicit condition in \eqref{eq:implicit_condition},
    \begin{equation}
       J''(s) = -\partial_s^2\Theta(s,u)
    =\frac{u}{s\left[s+u-2\ell^*(s)(1-\pzcq^{-2})\right]} \ge \min(1,\pzcq^2)\frac{u}{u+1},
    \end{equation}
    where in the inequality we are using $0<s \le 1$ and $2\ell^*(s)\le s+u$. So $\overline{\phi}$ uniquely minimizes $J$ and Taylor's formula with integral remainder gives
    \begin{equation}\label{eq: estimate for J}
    \begin{aligned}
        J(\overline{\phi}+s)-J(\overline{\phi})
        &= s J'(\overline{\phi})
        + s^2\int_0^1(1-r)
        J''(\overline{\phi}+rs)\,\diff r \\
        &\ge \min(1,\pzcq^2)\frac{u}{u+1}s^2\int_0^1(1-r)\,\diff r
        = \min(1,\pzcq^2)\frac{u}{2(1+u)}s^2.
    \end{aligned}
\end{equation}

Finally, we may assume $2\le D\le N$, since otherwise the bound is trivial for $N$ sufficiently large. If $|y-N\overline{\phi}|\ge D$, then $|y-1-N\overline{\phi}|\ge D/2$. By \eqref{eq: upper bound for right tail} and \eqref{eq: estimate for J},
    \begin{equation}
        \sum_{\substack{y>N\kappa\\ |y-N\overline{\phi}|\ge D}}
        \mathbb{P}[\Phi_N=y]
        \le (N+1)\exp\left\{-\frac{\min(1,\pzcq^2)u}{8(1+u)}\frac{D^2}{N}
        +C_\kappa N^{1-\varepsilon}\right\}.
    \end{equation}
    Combining this with \eqref{eq: deviation from concentration} and \Cref{lemma: lower tail for Phi}, the result follows from
    \[
        \min(1,u^2)\ge\frac{u^2}{1+u^2},
        \qquad
        \frac{u}{1+u}\ge\frac{u^2}{2(1+u^2)}.
    \]
    Taking $D=\sigma N$ gives \Cref{thm:concentration_ineq_intro}.
\end{proof}

With these concentration estimates, we can state the main result needed to prove \Cref{thm:main_intro}.

\begin{theorem} \label{thm:main_result}
    Fix the six-vertex weights with $\pzca, \pzcb \le \pzcc$. Let $\delta \in (0, 1)$ be a real number. Let $\mathsf{P}$ denote a path ensemble sampled from $\mathbb{P}^{\mathrm{DW}}_{N;\pzca,\pzcb,\pzcc}$, and denote its rightmost path by $\sfp_1$. There exist constants $\psi, \tau > 0$ independent of $N$ such that, with probability at least $1-\psi\exp \left\{ -\tau\delta^{36}N + N^{3/4}\right\}$, the following holds:

    Let $v \in \Lambda_N$ be any vertex such that $d(N^{-1}v, \Gamma_\SE) > \delta$. If $v \in \SE(N\Gamma_\SE)$ then $v \in \SE(\sfp_1)$. If $v \in \NW(N\Gamma_\SE)$ and $N^{-1}v \in [\delta, 1-\delta]^2$ then $v \in \NW(\sfp_1)$.
\end{theorem}

\subsection{Proof of \Cref{thm:main_result}}
In all the results that follow in this section, we will assume $\pzca, \pzcb \le \pzcc$ and that the six-vertex weights are fixed.

Let us call $(\kappa_S,0)=(\kappa,0)$ and $(1, \kappa_E)$ the south and east contact points of the southeast arc of the arctic curve $\Gamma_\SE$ with the square $[0,1]^2$.

The exceptional value $z=1+\pzcc/\pzcb$ in \Cref{thm: concentration for Phi} corresponds to the point of $\Gamma_\SE$ on the antidiagonal $x+y=1$. We first consider vertices away from a strip around the antidiagonal and then use the ordering of the vertices along an up-right path to cross the strip.

\begin{lemma} \label{lem:crossing_antidiag}
    Let $\Gamma_\SE$ denote the southeast arc of the arctic curve as usual. Fix the point $u_\mathrm{anti} \in \Gamma_\SE \cap \mathcal{L}_\mathrm{anti}$, where $\mathcal{L}_\mathrm{anti}$ is the line $x+y=1$. Let $\mathcal{L}$ denote the tangent line to $\Gamma_\SE$ at this point and let $\overline{\phi}_\mathrm{anti}$ denote the $x$-intercept of $\mathcal{L}$.

    There exists some constant $C_{\mathrm{anti}}>0$ such that for all $\delta \in (0,1)$ the following holds. If $v \in \Lambda_N$ with $d(N^{-1}v, \mathcal{L}_\mathrm{anti}) > C_\mathrm{anti} \delta$ and $u \in \Gamma_\SE$ is the nearest point on $\Gamma_\SE$ to $N^{-1}v$, then the $x$-intercept $\overline{\phi}$ of $\mathcal{L}_u$ satisfies $|\overline{\phi}_\mathrm{anti} - \overline{\phi}| > \delta$. Here
    $\mathcal{L}_u$ is the tangent to $\Gamma_\SE$ at $u$.
\end{lemma}

\begin{proof}
    First write $N^{-1}v =(x_v,y_v)$. We will write $u = (x(\xi), y(\xi))$ and $u_\mathrm{anti} = (x(\xi'), y(\xi'))$. Note that $\xi' = \frac{\xi_{\max}}{2}$, where $\xi_{\max}$ is as in \eqref{eq:xi_max}. For brevity, write $m(r)=\mathfrak{m}(\gamma(r))$ and $\phi(r)=\overline{\phi}(\gamma(r))$ as in \eqref{eq:tangent_lines_intro}. Thus $\overline{\phi}=\phi(\xi)$ and $\overline{\phi}_\mathrm{anti}=\phi(\xi')$.

    We will suppose for now that $\xi$ lies in $\left[\frac{\xi'}{2}, \frac{3\xi'}{2} \right]$.

    Since $u$ is the closest point on $\Gamma_\SE$ to $N^{-1}v$ it holds that the line segment $\mathcal{L}(u, N^{-1}v)$ has gradient $-\frac{1}{ m(\xi)}$, and
    \begin{equation}
       ( x_v - x(\xi) ) = - m(\xi)(y_v - y(\xi)).
    \end{equation}
    Using that $x(\xi') +y(\xi') = 1$, we have
    \begin{equation} \label{eq:control_x_v,y_v}
    \begin{aligned}
        x_v+y_v-1 &= (x(\xi) +y(\xi) -1) +(x_v -x(\xi) ) + (y_v- y(\xi)) \\
        &= (x(\xi)- x(\xi') + y(\xi) - y(\xi')) + (1- m(\xi))(y_v- y(\xi)).
    \end{aligned}
    \end{equation}

    Since $m(\xi')=1$, $|y_v-y(\xi)|\le 1$ and the derivatives of $x$, $y$ and $m$ are bounded on $[\xi'/2,3\xi'/2]$, the mean value theorem and \eqref{eq:control_x_v,y_v} give
    \begin{equation} \label{eq:upper_bound_distance_v_anti}
        \sqrt 2d(N^{-1}v, \mathcal{L}_\mathrm{anti} ) = |x_v +y_v-1| \le C'|\xi-\xi'|.
    \end{equation}
    Now we can write
    \begin{equation}
    \overline{\phi}=x(\xi)-\frac{y(\xi)}{m(\xi)},\qquad
        \overline{\phi}_\mathrm{anti}=x(\xi')-\frac{y(\xi')}{m(\xi')}.
    \end{equation}
    A direct computation shows $\partial_\xi \phi (\xi_0) >0$ for all $\xi_0 \in (0, \xi_{\max})$. Thus, letting
    \begin{equation}
        c= \inf_{\xi_0 \in \left[\frac{\xi'}{2}, \frac{3\xi'}{2} \right]} \partial_\xi \phi (\xi_0),
    \end{equation}
    it holds by the mean value theorem that
    \begin{equation} \label{eq:lower_bound_phi}
        |\phi(\xi) - \overline{\phi}_\mathrm{anti}| \ge c|\xi - \xi'|,
    \end{equation}
    for some $c > 0$. Combining \eqref{eq:upper_bound_distance_v_anti} and \eqref{eq:lower_bound_phi}, one obtains
    \begin{equation}
        |\phi(\xi) - \overline{\phi}_\mathrm{anti}| \ge c'd(N^{-1}v, \mathcal{L}_\mathrm{anti}),
    \end{equation}
    for some $c' >0$, from which the claim follows for $\xi$ in $\left[\frac{\xi'}{2}, \frac{3\xi'}{2} \right]$. To extend the result, setting
    \begin{equation}
        c_{\xi'} = \min\left (\phi\left(\frac{3\xi'}{2} \right) - \phi\left(\xi' \right), \phi\left(\xi' \right)- \phi\left(\frac{\xi'}{2} \right) \right),
    \end{equation}
    we have the trivial bound
    \begin{equation}
        d(N^{-1}v, \mathcal{L}_\mathrm{anti}) \le \frac{1}{\sqrt 2} \le \frac{1}{c_{\xi'} \sqrt 2} \left| \overline{\phi}- \overline{\phi}_\mathrm{anti} \right|,
    \end{equation}
    and now the claim follows.
\end{proof}

\textit{When $v \in \mathsf{SE}(N\Gamma_\SE)$.}
In what follows, we will let $C_\mathrm{anti}$ be as in \Cref{lem:crossing_antidiag}.

\begin{proposition} \label{prop:SE_convex_envelope}
    Let $\delta \in (0, 1)$ be a real number. Let $\mathsf{P}$ denote a path ensemble sampled from $\mathbb{P}_{N; \pzca, \pzcb, \pzcc}^{\mathrm{DW}}$, and denote its rightmost path by $\sfp_1$.

    By a slight abuse of notation, we also denote by $\mathcal{L}_\mathrm{anti}$ the line $x+y=N$, obtained by rescaling the antidiagonal of $[0,1]^2$ by a factor $N$.
    There exist constants $\psi, \tau>0$ such that the following holds. For all $N$ sufficiently large and $v \in \SE(N\Gamma_\SE) \cap \Lambda_N$ with $d(N^{-1}v, \Gamma_\SE) > \delta$ and $d(v, \mathcal{L}_{\mathrm{anti}}) > C_\mathrm{anti}\delta N$, it holds that
    \begin{equation}
        \mathbb{P}[v \notin \sfp_1] \ge 1-\psi\exp \left\{-\tau \delta^6 N + N^{7/10} \right\}
    \end{equation}
\end{proposition}

\begin{proof}
    Suppose $v=(Nx, Ny)$ is as in the statement of the proposition. Fix the closest point $p \in N\Gamma_\SE$ to $v$. Let $\mathcal{L}$ denote the tangent line at $p$, and suppose that $\mathcal{L}$ passes through $(N\overline{\phi},0)$ and $(0,-uN)$, with $u$ and $\overline{\phi}$ as in \eqref{eq:u_z} and \eqref{eq:tangent_lines_intro}. We set $L=\lfloor uN\rfloor$ and suppress integer parts in the geometric estimates below. We know $\overline{\phi} \ge \kappa_S$. Using this and that $ d(v,p) \ge \delta N$, we can find constants $c, C > 0$ such that
    \begin{equation} \label{eq:bounds_L}
        c\delta \le u \le C/\delta.
    \end{equation}
    Call the event
    \[
    E = \{ v \in \sfp_1\}.
    \]
    Let us also sample a path ensemble $\mathsf{P}' = (\sfp_1', \cdots, \sfp_{N+1}')$ from $\mathbb{P}_{N,L; \pzca, \pzcb, \pzcc}^{\mathrm{augDW}}$ and couple the laws of $\mathsf{P}$ and $\mathsf{P}'$ according to \Cref{thm:interlacing_coupling_intro}. See \Cref{fig:se_coupling} for an illustration.

      Let us call $\mathcal{L}'$ the line through a vertex $w$ in $\sfp_2'$ and $(0,-L)$ such that $\sfp_2' \subseteq \NW(\mathcal{L}')$. Let $D = \frac{\kappa_S \delta N-2}{3+12 \kappa_S}$.
    Denote
    \[
    F = \left\{d((\Phi_N, 0), \mathcal{L}') > 2D+2\right\}, \qquad H = \left\{\max_{z\in\sfp_1}d(z,\sfp_2)>12D \right\}.
    \]
    The claim is that
    \begin{equation} \label{eq:free_path_deviates_from_conc}
        E\cap H^c \cap F^c \subseteq \left\{ |\Phi_N-N\overline{\phi}| > D\right\} =: G.
    \end{equation}

    Restrict to $E \cap H^c \cap F^c$. On this event, we can find $q = (x_q, y_q)$ on $\sfp_2$ such that $q$ is within $12D$ of $v$. Notice $q \in \SE(\mathcal{L}),$ since $d(v, \mathcal{L}) = d(v,p) \ge \delta N$ and $12D< \delta N$ for $N$ sufficiently large. A simple application of the triangle inequality gives $d(q, \mathcal{L}) > \delta N-12D$. Also we have $q \in \NW(\mathcal{L}')$ by the fact that $\sfp_2 \preceq \sfp_2'$. Writing $\mathcal{L}'$ as $y = m'x-L$ and $\mathcal{L}$ as $y = mx-L$, we have
    \[
    y_q \ge m'x_q -L,
    \]
    which gives, using the point-to-line distance formula,
    \[
    (m-m')x_q\ge mx_q-L-y_q>(\delta N -12D)\sqrt{1+m^2}.
    \]
    Since $x_q \le N$ and $\overline{\phi} \ge \kappa_S$, we have $\frac{N\overline{\phi}}{x_q} \ge \overline{\phi} \ge \kappa_S$.

    Moreover, $0 \le m' < m$ and $L = mN\overline{\phi}$. Hence
    \begin{equation}
        \begin{aligned}
        d((N\overline{\phi},0),\mathcal{L}')
        &= \frac{L-m'N\overline{\phi}}{\sqrt{1+(m')^2}}
        = \frac{(m-m')N\overline{\phi}}{\sqrt{1+(m')^2}} \\
        &> (\delta N-12D)
           \frac{N\overline{\phi}}{x_q}
           \frac{\sqrt{1+m^2}}{\sqrt{1+(m')^2}} \\
        &\ge \kappa_S(\delta N-12D)
        \ge 3D+2.
    \end{aligned}
    \end{equation}
    Now notice that since we have restricted to $F^c$ we also trivially have that $|\Phi_N-N\overline{\phi}| > D$. Thus, we have shown \eqref{eq:free_path_deviates_from_conc}. Now we have
    \begin{equation}
      \mathbb{P}[E] \le \mathbb{P}[F] + \mathbb{P}[H] + \mathbb{P}[G].
    \end{equation}

By \eqref{eq:bounds_L} and \Cref{lem:crossing_antidiag}, for fixed $\delta$ the parameter $z$ stays in a compact subset of $(1,\infty)\setminus\{1+\pzcq\}$, on which the estimates in the proof of \Cref{thm: concentration for Phi} are uniform. Applying that theorem with $\varepsilon=1/3$ and \Cref{prop:p_1'_approx_tangent_p_2',prop:proximity_p1_p2}, we obtain
    \begin{equation}
    \begin{aligned}
        \mathbb{P}[E] &\le 12000 \pzcq^4 (2N+L+1)^{10} \exp\left\{ -\frac{4D^2}{2N+L} \right\} + 36000 \pzcq^4 (2N+1)^{13} \exp\left\{ - \frac{2D^2}{N} \right\} \\
        & \quad + 400 (N+1)^4(L+1)^2\exp\left\{
            -c\frac{u^2}{1+u^2} \frac{D^2}{N} + C_\kappa N^{2/3}
        \right\},
    \end{aligned}
    \end{equation}
   with $C_\kappa$ as in \eqref{eq:C_kappa}.

   Note also that, since $d(N^{-1}v,\Gamma_\SE) \ge \delta,$ it follows that $\overline{\phi} \le 1-\delta$; indeed,
   \begin{equation}
       \delta < d(N^{-1}v, \Gamma_\SE) = \frac{m( x -\overline{\phi}) - y}{\sqrt{1+m^2}} \le \frac{m(1-\overline{\phi})}{\sqrt{1+m^2}}\le 1-\overline{\phi},
   \end{equation}
    We then use that $c\delta < u < C/\delta$ to control the factors in $L$, and \Cref{lem:growth_G'} controls the $C_\kappa$ term, from which the result follows.
\end{proof}

\begin{corollary} \label{cor:SE_convex_envelope_antidiag}
    Adopt the notation of \Cref{prop:SE_convex_envelope}, but suppose instead now that $v \in \SE(N\Gamma_\SE)$ with $d(v, \mathcal{L}_\mathrm{anti}) \le C_\mathrm{anti}\delta N$ and $d(N^{-1}v, \Gamma_\SE) \ge 6 \sqrt 2 C_\mathrm{anti}\delta$. Then
    \begin{equation}
        \mathbb{P}[v \notin \sfp_1] \ge 1- \psi\exp\left\{-\tau\delta^6 N +N^{7/10}\right\}
    \end{equation}
\end{corollary}

\begin{figure}
    \centering
    \includegraphics[width=0.75\linewidth]{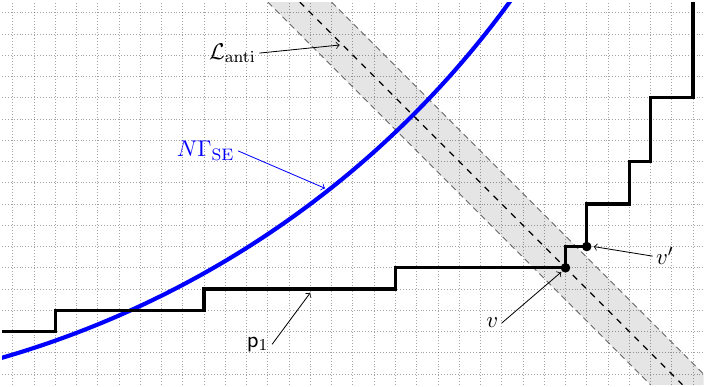}
    \caption{A sketch of the proof of \Cref{cor:SE_convex_envelope_antidiag}. }
    \label{fig:antidiagonal_strip}
\end{figure}

\begin{proof}
    This proof follows nearly immediately from \Cref{prop:SE_convex_envelope} and the reader may be convinced by referring to \Cref{fig:antidiagonal_strip}. Indeed, restrict to the event $v \in \sfp_1$ and suppose $d(v, \mathcal{L}_{\mathrm{anti}}) \le C_\mathrm{anti}\delta N$. Using the point-to-line distance formula, with $v=(Nx, Ny)$,
    \[
    | Nx+Ny-N| \le C_\mathrm{anti} \delta \sqrt2 N.
    \]
      The up-right path $\sfp_1$ takes at most $5 \sqrt{2}C_\mathrm{anti} \delta N$ steps to cross the strip $\{w \in \Lambda_N: d(w, \mathcal{L}_{\text{anti}}) \le C_\mathrm{anti} \delta N \}$. Let $v'$ be the first vertex on $\sfp_1$ after $v$ such that $d(v', \mathcal{L}_\text{anti}) > C_\mathrm{anti} \delta N$. Since $ d(v,N\Gamma_\SE)\ge 6\sqrt{2}C_\mathrm{anti}\delta N$ we have
    \[
    d(v', N\Gamma_\SE) \ge d(v, N\Gamma_\SE) - 5 \sqrt{2}C_\mathrm{anti} \delta N \ge 6 \sqrt 2C_\mathrm{anti}\delta N - 5 \sqrt{2}C_\mathrm{anti} \delta N\ge \sqrt 2 C_\mathrm{anti} \delta N.
    \]
    Now we can apply \Cref{prop:SE_convex_envelope} with the $\delta$ there equal to $\frac{1}{2}\min \left(1, \sqrt{2} C_\mathrm{anti} \right)\delta$, and we conclude the proof by taking a union bound over all such possible $v'$.
\end{proof}

\begin{corollary} \label{cor:SE_convex_envelope_final}
    Suppose $v \in \SE(N\Gamma_\SE)$ and $\delta' \in (0,1),$ with $ d(N^{-1}v,\Gamma_\SE)>\delta'$. Then there exist constants $\psi, \tau > 0$ such that
    \begin{equation}
        \mathbb{P}[v \in \SE(\sfp_1)] \ge 1- \psi\exp\left\{-\tau(\delta')^6 N +N^{3/4}\right\}
    \end{equation}
\end{corollary}

\begin{proof}

    Apply \Cref{prop:SE_convex_envelope} and \Cref{cor:SE_convex_envelope_antidiag} with $\delta=\min(1,(6\sqrt{2}C_\mathrm{anti})^{-1})\delta'$ and take a union bound over the vertices in $\SE(v)\cap\Lambda_N$.
\end{proof}

\textit{When $v\in \NW(N\Gamma_\SE)$.}

\begin{figure}
    \centering
    \includegraphics[width=0.5\linewidth]{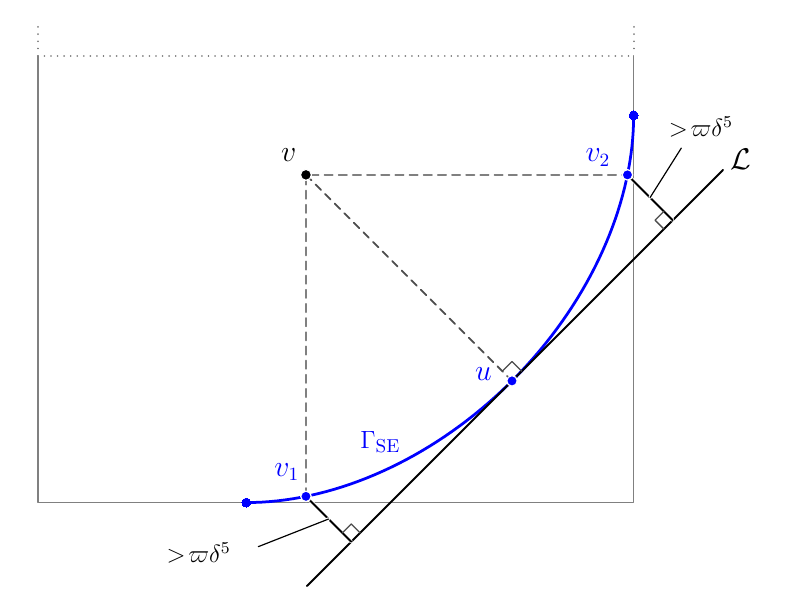}
    \caption{A sketch of the setting in \Cref{lem:dist_w_L}.}
    \label{fig:dist_w_L}
\end{figure}

  The following lemma is the analogue of \cite[Lemma~8.3]{aggarwal2020arctic} and quantifies the convexity of $\Gamma_\SE$. The case $\Delta\neq\frac{1}{2}$ requires a slightly different calculation. We therefore include its proof for completeness. See also \Cref{fig:dist_w_L} for a picture of the setting of this proof.

\begin{lemma} \label{lem:dist_w_L}
    Let $\Gamma_\SE\subseteq[0,1]^2$ denote the southeast arctic curve as in \Cref{def:SE_arc}, with endpoints
    $(\kappa_S,0)
    \text{ and }
    (1,\kappa_E)$.
There exists a constant $\varpi> 0$
such that the following holds for every
$\delta\in(0,1)$.
Let $v=(x,y)\in[0,1]^2\cap\mathsf{NW}(\Gamma_\SE)$
satisfy
\[
    d(v,\Gamma_\SE)>\delta,
    \qquad
    x\in[\kappa_S+\delta,1-\delta],
    \qquad
    y\in[\delta,\kappa_E-\delta].
\]
Choose $u\in\Gamma_\SE$ such that $d(v,\Gamma_\SE)=d(v,u)$, and let $\mathcal{L}$ denote the tangent line to
$\Gamma_\SE$ at $u$.
Then, for every $w\in\Gamma_\SE \cap \bigl(\mathbb R^2\setminus\mathsf{SE}(v)\bigr)$, we have
$d(w,\mathcal{L})>\varpi\delta^5$.
\end{lemma}

\begin{proof}
    Fix $w$ as in the statement of the lemma and let $v = (x, y)$. We will let the point on $\Gamma_\SE$ with the $x$-coordinate $x$ be $v_1$ and the point on $\Gamma_\SE$ with $y$-coordinate $y$ be $v_2$. It is clear by convexity of $\Gamma_\SE$ that $d(w, \mathcal{L}) \ge \min(d(v_1, \mathcal{L}), d(v_2, \mathcal{L})).$ We will thus lower bound $d(v_1, \mathcal{L}),$ and a symmetric argument will lower bound $d(v_2, \mathcal{L}),$ from which we can conclude for $w$.

    Let us write $u = (x(\xi), y(\xi))$, where $x(\xi)$ and $y(\xi)$ are as in \eqref{eq:intro_arc_dis_or_af} or \eqref{eq:intro_arc_crit}, depending on the value of $\Delta$. We will also write $v_1 = (x(\xi'), y(\xi'))$.

    We first claim the gradient $m(\xi)=\mathfrak m(\gamma(\xi))$ of $\mathcal{L}$ is between $c\delta$ and $C/\delta$ for some $c, C > 0$. To see this, first note a simple calculation using the explicit form of the arctic curve from \Cref{def:SE_arc} shows that $\partial_\xi x(\xi)$, $\partial_\xi y(\xi)$ are bounded for all $\xi \in [0, \xi_{\max}]$, from which it follows by the mean value theorem that
    \begin{equation}
        \| \partial_\xi x\|_\infty \xi \ge x(\xi) - x(0) \ge \delta,
    \end{equation}
    and
    \begin{equation}
        \| \partial_\xi y\|_\infty (\xi_{\max}-\xi) \ge y(\xi_{\max}) - y(\xi) \ge \delta.
    \end{equation}
    Recall that the gradients of the tangent lines to $\Gamma_\SE$ are given in \eqref{eq:tangent_lines_intro}, so that, writing $z = \gamma(\xi)$, we have the bounds
    \begin{equation} \label{eq:bounds_gradient}
        c\delta \le \frac{\gamma(\xi)-1}{\gamma(\xi)} + \pzcq^{-2} \frac{(\gamma(\xi)-1)^2}{\gamma(\xi)}\le C/\delta,
    \end{equation}
    using elementary control on the behaviour of $\gamma(\xi)$. To illustrate this control, we will perform the calculation to show \eqref{eq:bounds_gradient} only in the antiferroelectric phase, and leave the other phases to the reader. Write the six-vertex weights as in \eqref{eq:weights_antiferroelectric}, so that, using monotonicity properties of hyperbolic functions on $[0, \infty)$,
    \begin{equation}
        c_0 \mathrm{csch}(\eta-\lambda-\xi) \sinh(\xi) \le \frac{\gamma(\xi)-1}{\gamma(\xi)} + \pzcq^{-2} \frac{(\gamma(\xi)-1)^2}{\gamma(\xi)} \le C_0\mathrm{csch}(\eta-\lambda-\xi) \sinh(\xi) ,
    \end{equation}
    where $c_0, C_0 > 0$. Now \eqref{eq:bounds_gradient} follows using $\mathrm{csch}(\eta - \lambda-\xi) \sim \frac{1}{\eta-\lambda-\xi}$ for $\xi$ near $\eta - \lambda$, and $\sinh(\xi) \sim \xi$ for $\xi$ near $0$.

    Let us now come back to the proof of the lemma. Using Pythagoras' theorem,
    \begin{equation}
        (y-y(\xi))^2 + (x-x(\xi))^2\ge \delta^2,
    \end{equation}
    and notice that $\mathcal{L}(u,v)$, the line segment between $u$ and $v$, has gradient $-\frac{1}{m(\xi)}$ so that
    \begin{equation}
        \begin{aligned}
        \delta^2 &\le (y-y(\xi))^2 + (x-x(\xi))^2
        =\frac{(x-x(\xi))^2}{m(\xi)^2} + (x-x(\xi))^2 \\
        &\le c^{-2}\delta^{-2} (x-x(\xi))^2 + (x-x(\xi))^2
        \end{aligned}
    \end{equation}
    from which it follows that $x(\xi) - x(\xi') = x(\xi)-x \ge \mathfrak{r}\delta^2$ for some $\mathfrak{r} > 0$.

    Now let us write the arctic curve as $y = f(x(r))$ for $r \in [0, \xi_{\max}]$. We have the gradient satisfies
    \begin{equation}
        \frac{\gamma(r)-1}{\gamma(r)} + \pzcq^{-2} \frac{(\gamma(r)-1)^2}{\gamma(r)} = f'(x(r)),
    \end{equation}
    and differentiating with respect to $r$, we get
    \begin{equation}
        \gamma'(r) \left(\pzcq^{-2} + \frac{1-\pzcq^{-2}}{\gamma(r)^2} \right) = f''(x(r))x'(r).
    \end{equation}
    A direct computation shows $\frac{\gamma'(r)}{x'(r)} \ge \varpi_0> 0$ for some $\varpi_0>0$. So, we have
    \begin{equation}
        f''(x(r)) \ge \varpi_0 \pzcq^{-2} = \varpi_1
    \end{equation}
    Writing the gradient of the arctic curve at parameter $r$ as $m(r)$, we have
    \begin{equation}
        m(\xi) - m(r) = \int_{x(r)}^{x(\xi)} f''(s) \, \diff s \ge \varpi_1(x(\xi) -x (r))
    \end{equation}
    We obtain
    \begin{equation}
    \begin{aligned}
        -\frac{y(\xi)-y(\xi')}{x(\xi) - x(\xi')} + m(\xi) &= \frac{1}{x(\xi) - x(\xi')} \int_{\xi'}^{\xi} (m(\xi)-f'(x(r)))x'(r)\, \diff r \\
        &= \frac{1}{x(\xi) - x(\xi')} \int_{\xi'}^{\xi} (m(\xi)-m(r))x'(r)\, \diff r \\
        &\ge \frac{1}{x(\xi) - x(\xi')} \int_{\xi'}^{\xi} \varpi_1 (x(\xi) - x(r))x'(r) \, \diff r = \frac{\varpi_1}{2}(x(\xi)-x(\xi')).
    \end{aligned}
    \end{equation}
    and thus we obtain
    \begin{equation}
        d(v_1, \mathcal{L}) = \frac{y(\xi')-m(\xi)x(\xi')+m(\xi)x(\xi) -y(\xi)}{\sqrt{1+m(\xi)^2}} \ge \frac{\varpi_1(x(\xi')-x(\xi))^2}{2\sqrt{1+m(\xi)^2}} \ge \varpi\delta^5,
    \end{equation}
    for some $\varpi>0$, using the lower bound $(x(\xi') - x(\xi))^2 \ge \mathfrak{r}^2\delta^4$ and the upper bound $m(\xi) \le C/\delta$. The result follows.
\end{proof}

\begin{proposition} \label{prop:NW_convex_envelope}
    Fix $\delta \in (0,1 )$ a real number. Suppose $v \in \NW (N\Gamma_\SE) \cap \Lambda_N$ such that $d(N^{-1}v, \Gamma_\SE) > \delta$ and also that $N^{-1}v \in [\kappa_S + \delta, 1] \times [\delta, \kappa_E - \delta]$. Denoting again $\mathcal{L}_{\mathrm{anti}}$ the line passing through the antidiagonal, we suppose also that $d(v, \mathcal{L}_{\mathrm{anti}}) > C_\mathrm{anti} \delta N $.
    Then, there exist constants $\psi, \tau>0$ independent of $N$ such that
    \begin{equation}
        \mathbb{P}[v\in \NW(\sfp_1)] \ge 1- \psi \exp\left\{-\tau \delta^{36}N +N^{3/4}\right\}
    \end{equation}
    for all $N$ sufficiently large.
\end{proposition}

\begin{proof}
    Let $p$ denote the point on $N\Gamma_\SE$ closest to $v$, and let $\mathcal{L}$ denote the tangent line to $N \Gamma_\SE$ at $p$. Suppose it meets the $x$-axis at $(N\overline{\phi} , 0)$ and the $y$-axis at $(0,-uN)$, and set $L=\lfloor uN\rfloor$ as before. We have, for some constants $c, C >0$, that the gradient of $\mathcal{L}$ is between $c\delta$ and $C/ \delta$ (as in the proof of \Cref{lem:dist_w_L}).

    Let $\mathsf{P}' = (\sfp_1', \cdots, \sfp_{N+1}')$ be sampled from $\mathbb{P}_{N,L; \pzca, \pzcb, \pzcc}^{\mathrm{augDW}}$. Suppose also that we have a coupling of the laws of $\mathsf{P}$ and $\mathsf{P}'$ according to \Cref{thm:interlacing_coupling_intro}. Let us call $\mathcal{L}'$ the line through a vertex $w$ in $\sfp_2'$ and $(0,-L)$ such that $\sfp_2' \subseteq \NW(\mathcal{L}')$. See \Cref{fig:nw_excursion} for an illustration.

      Let $\varepsilon=\min(1,\varpi/2)\delta^6$ and $D = \frac{\varpi \delta ^6 N - \varepsilon \delta N - \frac{9}{4}K }{3K}$, with $K = \max \{\frac{4+C}{\kappa_S}, 1+ \frac{8}{c} \}$, where $\varpi$ is as in \Cref{lem:dist_w_L}.
    Denote the events
    \begin{equation}
       E = \{ v \in \SE(\sfp_1)\}
    \end{equation}
    and
    \begin{equation}
        F = \left\{d((\Phi_N, 0), \mathcal{L}') > 2D+2 \right\}, \qquad G= \left\{ |N \overline{\phi} - \Phi_N| > D\right\}.
    \end{equation}
    We claim that
    \begin{equation} \label{eq:NW_excursion}
        E \cap F^c \cap G^c \subseteq \{w \in \SE (N \Gamma_\SE)\}\cap \{d(w, N\Gamma_\SE) \ge \varepsilon N \} =: H.
    \end{equation}

    Restrict to $E\cap F^c\cap G^c$. Since $\sfp_2'\preceq\sfp_1$,
    we have $v\in\SE(\sfp_2')$, and hence $x_w\le x_v$ or $y_w\ge y_v$, where we are writing $w = (x_w, y_w)$ and $v =(x_v, y_v)$.
    Also,
    \begin{equation} \label{eq:conc_dist_L'}
        d((N\overline{\phi},0),\mathcal{L}')
        \le 3D+2.
    \end{equation}

    Writing $\mathcal{L}'$ as $y=m'x-L$ and $\mathcal{L}$ as $y=mx-L$,
    the point-to-line distance formula applied to \eqref{eq:conc_dist_L'} gives
    \begin{equation}
        \frac{N\overline{\phi}|m-m'|}{\sqrt{1+(m')^2}}\le 3D+2,
    \end{equation}
    since $L=mN\overline{\phi}$. We also have
    \begin{equation}
        d(w, (0,-L)) \le 4N+L.
    \end{equation}
    If $x_w\le x_v$, take $q=(x_w,mx_w-L)\in\mathcal{L}$. Note $q$ need not lie in $\Lambda_N$. Then
    \begin{equation}
        d(w,q)=x_w|m-m'|
        \le \frac{4N+L}{N\overline{\phi}}(3D+2)
        \le \frac{4+C}{\kappa_S\delta}(3D+2).
    \end{equation}
    Otherwise $y_w\ge y_v$, and we take $q=((y_w+L)/m,y_w)\in\mathcal{L}$.
    Using $L\ge c\delta N/2$ for $N$ sufficiently large, we obtain
    \begin{equation}
        d(w,q)=\frac{x_w|m-m'|}{m}
        \le \frac{4N+L}{L}(3D+2)
        \le \frac{1+8/c}{\delta}(3D+2).
    \end{equation}

    By construction $q$ lies outside the interior of $\SE(v)$, and in either case
    \begin{equation}
        d(w,q)\le \frac{K}{\delta}(3D+2)
        =\varpi\delta^5N-\varepsilon N-\frac{K}{4\delta}.
    \end{equation}

    Let $b$ be the closest point of $N\Gamma_\SE$ to $q$. If $x_q\le x_v$, it must be that $x_b\le x_v$.
    Similarly, if $y_q\ge y_v$, we have $y_b\ge y_v$. By
    \Cref{lem:dist_w_L},
    \begin{equation}
        d(q,N\Gamma_\SE)=d(q,b)\ge d(b,\mathcal{L})\ge\varpi\delta^5N.
    \end{equation}
    Now it follows that
    \begin{equation}
    d(w, N\Gamma_\SE) \ge d(q, N \Gamma_\SE) - d(w, q) \ge \varepsilon N +\frac{K}{4\delta} \ge \varepsilon N.
    \end{equation}
    Notice it follows immediately that $w \in \SE(N \Gamma_\SE)$, since $d(w, q) < d(q, N \Gamma_\SE)$ and $q \in \SE(N \Gamma_\SE).$ Thus we have shown $H$ holds, and it follows that
    \begin{equation}
    \mathbb{P}[E] \le \mathbb{P}[F]+ \mathbb{P}[G] + \mathbb{P}[H],
    \end{equation}

    and we bound the first two probabilities by \Cref{prop:p_1'_approx_tangent_p_2'} and \Cref{thm: concentration for Phi} as before. On $H$, since $w\in\sfp_2'$ and $\sfp_2'\preceq\sfp_1$, some vertex of $\sfp_1$ lies in $\SE(w)$. We conclude by the same union bound as in \Cref{cor:SE_convex_envelope_final}, with $\delta'=\varepsilon/2$.
\end{proof}

\begin{corollary} \label{cor:NW_convex_envelope_antidiag}
    Adopt the notation of \Cref{prop:NW_convex_envelope}, but with $d(N^{-1}v, \Gamma_\SE) \ge 6 \sqrt 2 C_\mathrm{anti} \delta$ and suppose instead that $d(v, \mathcal{L}_{\mathrm{anti}}) \leq C_\mathrm{anti} \delta N$. Then
    \begin{equation}
        \mathbb{P}[v \in \NW(\sfp_1)] \ge 1- \psi \exp\left\{-\tau \delta^{36}N +N^{3/4}\right\},
    \end{equation}
\end{corollary}

\begin{proof}

    Let $v'$ be the first vertex strictly to the right of $v$ in the same row such that $d(v',\mathcal{L}_\mathrm{anti})>C_\mathrm{anti}\delta N$. As in \Cref{cor:SE_convex_envelope_antidiag}, we apply \Cref{prop:NW_convex_envelope} to $v'$ with a smaller $\delta$ and use that $v'\in\NW(\sfp_1)$ implies $v\in\NW(\sfp_1)$.
\end{proof}

\begin{proof}[Proof of ~\Cref{thm:main_result}]

    The southeast case follows from \Cref{cor:SE_convex_envelope_final}. In the northwest case, apply \Cref{prop:NW_convex_envelope}  and \Cref{cor:NW_convex_envelope_antidiag} with a sufficiently small multiple of $\delta$. For vertices outside the rectangle in \Cref{prop:NW_convex_envelope}, we project the vertex onto the rectangle, moving it weakly southeast, and use that $\sfp_1$ is up-right. Taking a union bound over $v\in\Lambda_N$ concludes the proof.
\end{proof}

\subsection{Extending the limit shape result to south-west, north-west and north-east branches} \label{subs:remaining_branches}

\begin{proof}[Proof of \Cref{thm:main_intro}]
    Let $v \in \Lambda_N$ be such that $d(N^{-1}v,\Gamma)> \delta$. Suppose first that $N^{-1}v\in\SE(\Gamma_\SE)$. Applying \Cref{thm:main_result} with $\delta/2$ to the vertex $v+(-1,1)$ puts $v$ strictly southeast of $\sfp_1$ with the required probability. Thus $v$ is frozen by \Cref{def:frozen_region}.

    If $N^{-1}v \in \NW(\Gamma_\NW)$, we will consider the action of the composition of the maps of \Cref{def:antidiag_reflection} and \Cref{def:hcvr}
    \[
        (\mathrm{AD} \circ \mathrm{HCVR})^2: \Lambda_N \to \Lambda_N.
    \]
    It can be checked that the map $(\mathrm{AD} \circ \mathrm{HCVR})^2$ rotates a domain wall configuration on $\Lambda_N$ by $180^\circ$ around the centre $(\frac{N+1}{2},\frac{N+1}{2})$ and subsequently complements the occupation of every edge. As a result, if $u = (\mathrm{AD} \circ \mathrm{ HCVR})^2(v)$, then, for $N$ large enough we have $N^{-1}u \in \SE(\Gamma_\SE)$. Using
    \eqref{eq:symmetry_AD} and \eqref{eq:symmetry_HCVR}, one has
    \[
        \mathbb{P}_{N;\pzca,\pzcb,\pzcc}^{\mathrm{DW}}[v \text{ is in the northwest frozen region}]
        =
        \mathbb{P}_{N;\pzca,\pzcb,\pzcc}^{\mathrm{DW}}[u \text{ is in the southeast frozen region}]
    \]
    and the claim of \Cref{thm:main_intro} follows again from \Cref{thm:main_result} applied to $u$.

    The case when $ N^{-1}v\in \SW(\Gamma_\SW)$ can be treated similarly. Here we use instead the map $\mathrm{HCVR}$. Letting $u = \mathrm{HCVR}(v)$, we have, by \eqref{eq:symmetry_HCVR}
    \[
        \mathbb P^{\mathrm{DW}}_{N;\pzca,\pzcb,\pzcc}[v \text{ is in the southwest frozen region}]
        =
        \mathbb P^{\mathrm{DW}}_{N;\pzcb,\pzca,\pzcc} [u \text{ is in the southeast frozen region}]
    \]
    and again the result follows from \Cref{thm:main_result}. The case when $ N^{-1}v\in \NE(\Gamma_\NE)$ is analogous, using the map $\mathrm{AD} \circ \mathrm{HCVR} \circ \mathrm{AD}$.

      Finally, if $N^{-1}v$ is inside $\Gamma$, then $N^{-1}v\in[\delta,1-\delta]^2$. Applying the northwest case of \Cref{thm:main_result} with $\delta/2$ to $v$ and its three images under the above symmetries bounds the probability of each of the four events in \Cref{def:frozen_region}. A union bound completes the proof.
\end{proof}

\section{Asymptotics in the disordered phase} \label{sect: asymptotics in the disordered phase}

We remind the reader of the relevant parameters in consideration. In the disordered phase, one may parameterize the six-vertex weights by 
\begin{equation}
    \pzca(\lambda) = \sin(\eta - \lambda), \quad \pzcb(\lambda) = \sin(\eta + \lambda), \quad \pzcc =\sin(2 \eta),
    \qquad
    \text{with} 
    \qquad
    0 \le |\lambda| < \eta < \frac{\pi}{2}.
\end{equation}

\subsection{Boundary correlation function from the Izergin-Korepin determinant} \label{sect: Boundary correlation from IK}

In this subsection, we express the generating function $h_N$ of \Cref{def:H_N_and_its_MGF} in terms of orthogonal polynomials, which is convenient for asymptotic analysis. For our main result we give the following definition.

\begin{definition} \label{def:orthogonality_dis}
    Fix parameters $\eta \in (0,\pi/2)$ and $\lambda \in (-\eta,\eta)$. For $\theta \in \mathbb{R}$ define the density
    \begin{equation} \label{eq:measure}
        m(\theta) =  \frac{\sinh \left(\frac{\theta (\pi- 2\eta)}{2} \right)}{\sinh \left(\frac{\theta \pi}{2} \right)}
\end{equation}
    and the scalar product 
    \begin{equation} \label{eq:scalar_prod_dis}
        \langle f(\theta) \mid g(\theta) \rangle_\lambda = \int_{\mathbb{R}} \diff \theta \, m(\theta) e^{\lambda \theta} \, f(\theta) \, g(\theta).
    \end{equation}
We also introduce the family $\{P_k(\theta)\}_{k \ge 0}$  of monic polynomials on $\mathbb{R}$  orthogonal with respect to the density $e^{\lambda \theta} m(\theta)$. Their squared $L^2$ norms are denoted by
\begin{equation}
    \mathsf{h}_N = \left\langle P_N(\theta) \middle| P_N(\theta) \right\rangle_\lambda.
\end{equation}
\end{definition}

The main result of the subsection is given next.

\begin{proposition} \label{prop:generating_func_dis_exact}
    Fix parameters $\eta \in (0,\pi/2)$ and $\lambda \in (-\eta,\eta)$ and define
    \begin{equation} \label{eq: gamma(xi)}
        \gamma(\xi) = \frac{\sin(\eta-\lambda) \sin(\eta+\lambda+\xi)}{\sin(\eta+\lambda) \sin(\eta-\lambda-\xi)},
        \qquad
        \text{for} 
        \qquad
        \xi \in (0,\eta-\lambda).
    \end{equation}
    Then, we have
    \begin{equation} \label{eq:generating_func_dis_exact}
        h_N(\gamma(\xi)) = \frac{\sin(\eta-\lambda-\xi)}{\sin(\eta-\lambda)} \frac{(N-1)!}{\sin(\xi)^{N-1}} \left( \frac{\sin(\eta+\lambda+\xi)}{\sin(\eta+\lambda)} \right)^{N} \frac{\left\langle e^{\xi \theta} \middle| P_{N-1}(\theta) \right\rangle_\lambda}{\mathsf{h}_{N-1}}.
    \end{equation}
\end{proposition}

The identity \Cref{prop:generating_func_dis_exact} could be derived combining \cite[eq. (4.6)]{GorinLiechty} with \eqref{eq:expansion_partition_func_dis_first_row} below. See also \cite[Appendix A]{colomo2010arctic}. We provide a direct derivation for completeness.

\begin{proof}
    Consider the six-vertex model with domain-wall boundary conditions on $\Lambda_N$. At vertex $(k,i)$ we assign vertex weights 
    \begin{equation} \label{eq:weights_dis_inhom}
        \pzca_{i,k} = \sin(\eta-\lambda_i+\nu_k), 
       \quad 
       \pzcb_{i,k} = \sin(\eta + \lambda_i-\nu_k),
       \quad
       \pzcc_{i,k} = \sin (2\eta).
    \end{equation}
    Here $\lambda_1,\dots,\lambda_N,\nu_1,\dots,\nu_N$ are parameters making the above weights positive. 
    Let $\wt_{k,i}$ denote the vertex weight at $(k,i)$ and let $\sfA=\sfB=(1^N,0^N)$. We denote the partition function of the model by
    \[
        Z_N(\lambda_1,\dots,\lambda_N;\nu_1,\dots,\nu_N) = \sum_{\mathcal{C} \in \mathrm{Conf}(\Lambda_N;\sfA,\sfB)} \prod_{i,k=1}^N \mathrm{wt}_{k,i} \bigl(\mathcal{C}(k,i) \bigr).
    \]
    The proof of \eqref{eq:generating_func_dis_exact} consists in equating two equivalent expressions of a specialization of the partition function $Z_N$ and goes back to \cite{colomo2010arctic}.

    First consider the specialization of weights
    \begin{equation} \label{eq:semi_homogeneous_spec_dis}
        \nu_1,\dots,\nu_N \to 0, 
        \qquad \lambda_1 = \lambda + \xi, 
        \qquad \lambda_2,\dots,\lambda_N \to \lambda,   
    \end{equation}
     in which the model retains an inhomogeneity, parameterized by $\xi$, only in the first row. Denote the resulting partition function by $Z_N(\lambda;\xi)$ and write $Z_N(\lambda)=Z_N(\lambda;0)$. A simple computation shows that
     \begin{equation} \label{eq:expansion_partition_func_dis_first_row}
         \begin{split}
             Z_N(\lambda;\xi) &  %
              = \sum_{k = 1}^N \left(\frac{\pzcb (\lambda+\xi)}{\pzcb(\lambda)}\right)^{k-1}  \left(\frac{\pzca(\lambda+\xi)}{\pzca(\lambda)} \right)^{N-k} Z_N(\lambda) \mathbb{P}_N^{\mathrm{DW}}(K_N=k)
             \\
             & = Z_N(\lambda) \left(\frac{ \pzca(\lambda+\xi)}{\pzca(\lambda)} \right)^{N-1} h_N(\gamma(\xi)),
         \end{split}
     \end{equation}
     where in the last equality we used the definition of $\gamma(\xi)$ \eqref{eq:gamma_xi} and \Cref{def:H_N_and_its_MGF}.
     
     With the choice of vertex weights \eqref{eq:weights_dis_inhom} the fully inhomogeneous partition function can be expressed through the Izergin-Coker-Korepin formula (see \cite{AGIzergin_1992}) and we have
    \begin{equation} \label{eq:Z_N_dis_fully_inhomogeneous}
        \begin{split}
            &Z_N(\lambda_1,\ldots,\lambda_N;\nu_1,\ldots,\nu_N) 
            \\
            &=
            \frac{\prod_{i,k=1}^{N} \sin(\lambda_i - \nu_k + \eta)\sin(-\lambda_i + \nu_k + \eta)}{\prod_{1 \leqslant i < k \leqslant N} \sin(\lambda_i - \lambda_k)\sin(\nu_k - \nu_i)}
            \times \det \left[ \varphi(\lambda_i - \nu_k) \right]_{i,k=1,\dots,N},     
        \end{split}
    \end{equation}
    where
    \begin{equation} \label{eq:varphi_formula}
            \varphi(x) = \frac{\sin 2\eta}{\sin(x + \eta)\sin(\eta - x)}
            = \int_{\mathbb{R}} \diff \theta \, m(\theta) \, e^{\theta x}.
    \end{equation}
    The density $m$ was defined in \eqref{eq:measure} and the second equality holds for $|x| < \eta$ and follows from a direct calculation first observed in \cite{zinn2000six}. The semi-homogeneous limit \eqref{eq:semi_homogeneous_spec_dis} can be evaluated through some routine calculation which only use the row/column addition property of determinants as (see also \cite[Section 2.2]{colomo2010arctic})
    \begin{equation} \label{eq:partition_function_semi_hom_dis}
        Z_N(\lambda;\xi)  
        =
        \frac{\pzca(\lambda+\xi)^{N} \, \pzcb(\lambda+\xi)^{N} [\pzca(\lambda) \pzcb(\lambda)]^{N(N-1)}}{\sin(\xi)^{N-1}}
        \frac{\det\left[\Phi_N(\lambda;\xi)\right]}
        {\displaystyle\prod_{i=0}^{N-2} i! \prod_{j=0}^{N-1} j!} ,
    \end{equation}
    where
    \begin{equation} \label{eq:matrix_Phi}
        \Phi_N(\lambda;\xi) =
        \begin{bmatrix}
            \left(\varphi^{(i+j-2)}(\lambda)\right)_{i=1\ldots N-1,\, j=1\ldots N} \\[8pt]
            \left(\varphi^{(j-1)}(\lambda+\xi)\right)_{j=1\ldots N}
        \end{bmatrix}
        = 
        \begin{bmatrix}
            \left( \langle \theta^{i-1} , \theta^{j-1} \rangle_{\lambda}
            \right)_{i=1\ldots N-1,\; j=1\ldots N} \\[10pt]
            \left( \langle e^{\theta \xi} , \theta^{j-1} \rangle_{\lambda} \right)_{j=1\ldots N}
        \end{bmatrix}.
    \end{equation}
    The scalar product $\langle \, \cdot \, | \, \cdot \, \rangle_{\lambda}$ was introduced in \eqref{eq:scalar_prod_dis}. Row and column operations can now be used to transform the determinant of the matrix $\Phi_N(\lambda;\xi)$ as
    \begin{equation} \label{eq:det_Phi_N_dis}
        \begin{split}
            \det \Phi_N(\lambda;\xi) &=
            \det
            \left[
            \begin{matrix}
                \left(\langle P_{i-1}(\theta) \mid P_{j-1}(\theta) \rangle_\lambda\right)^{j=1\ldots N}_{i=1\ldots N-1} \\[10pt]
                \left(\langle e^{\xi\theta} \mid P_{j-1}(\theta) \rangle_\lambda\right)^{j=1\ldots N}
            \end{matrix}
            \right]
            \\
            &
            =
            \det
            \left[
            \begin{matrix}
                \mathsf{h}_0 & 0 & \cdots & 0 & 0 \\
                0 & \mathsf{h}_1 & \cdots & 0 & 0 \\
                \vdots & & \ddots & & \vdots \\
                0 & \cdots & & \mathsf{h}_{N-2} & 0 \\
                \langle e^{\xi\theta} \mid P_0(\theta) \rangle_\lambda & \cdots & & & \langle e^{\xi\theta} \mid P_{N-1}(\theta) \rangle_\lambda
            \end{matrix}
            \right]
            \\
            &
            = \mathsf{h}_0 \cdots \mathsf{h}_{N-2} \, \langle e^{\xi\theta} \mid P_{N-1}(\theta) \rangle_\lambda,
        \end{split}
    \end{equation}
    where $P_k$ are the orthogonal polynomials of \Cref{def:orthogonality_dis} and $\mathsf{h}_k$ are their $L^2$ squared norms. Using analogous calculations we can also evaluate the $\xi\to 0$ limit of the partition function as (see also \cite{BleherFokin2006})
    \begin{equation} \label{eq:partition_function_hom_dis}
        Z_N(\lambda) = \frac{ [\pzca(\lambda) \pzcb(\lambda)]^{N^2}}{\left(\prod_{j=0}^{N-1} j! \right)^2}
        \mathsf{h}_0 \cdots \mathsf{h}_{N-1}.
    \end{equation}
    Combining \eqref{eq:partition_function_semi_hom_dis}, \eqref{eq:det_Phi_N_dis}, \eqref{eq:partition_function_hom_dis} and \eqref{eq:expansion_partition_func_dis_first_row} yields \eqref{eq:generating_func_dis_exact}, completing the proof.
\end{proof}

\subsection{Preliminary notions} \label{subs:preliminaries}
In \Cref{prop:generating_func_dis_exact} we expressed the generating function $h_N$ in terms of real orthogonal polynomials $P_N$ introduced in \Cref{def:orthogonality_dis}. The asymptotics of these polynomials was studied in \cite{BleherFokin2006} and in this subsection we collect and elaborate their main results, which we will use as input to evaluate the large $N$ behaviour of $h_N$.

\medskip

Introduce the rescaled polynomials
\begin{equation}
    P_{n,N}(x) = \left( \frac{\eta}{N} \right)^n P_n \left( \frac{N}{\eta} x \right),
\end{equation}
the rescaled parameter
\begin{equation}\label{eq:zeta_dis}
    \zeta = \frac{\lambda}{\eta} \in (-1,1)
\end{equation}
and the so-called varying weight
\begin{equation}
    w_N(x) = e^{N \zeta x} m \left( \frac{N}{\eta} x \right).
\end{equation}
Notice that the family of polynomials $\{P_{n,N}(x)\}_{n\ge 0}$ is monic and orthogonal with respect to the measure $ w_N(x) \diff x$. Their $L^2$ squared norm is
\begin{equation} \label{eq:L2_norm_rescaled}
    \mathsf{h}_{n,N} = \left( \frac{\eta}{N} \right)^{2n+1} \mathsf{h}_{n}.
\end{equation}
In the above notation, the scalar product appearing in the right hand side of \eqref{eq:generating_func_dis_exact} becomes, upon replacing $N-1$ by $N$,
\begin{equation} \label{eq:scalar_prod_rescaled}
    \left\langle e^{\xi \theta} \middle| P_{N}(\theta) \right\rangle_\lambda = \left( \frac{N}{\eta} \right)^{N+1} \int_{\mathbb{R}} e^{N \xi x /\eta} P_{N,N}(x) w_{N}(x) \diff x.
\end{equation}

Writing $w_N(x) = e^{-NV_N(x)}$ defines the varying potential
\begin{equation}
    V_N(x) = -\frac{1}{N}\log (w_N(x)) = - \zeta x - \frac{1}{N} \log \left( \frac{\sinh \left[ N x \left( \frac{\pi}{2 \eta} -1 \right) \right]}{\sinh \left[ \frac{ \pi N x }{2 \eta} \right]} \right)
\end{equation}
and its large $N$ limit
\begin{equation} \label{eq:V_dis}
    V(x) = |x| - \zeta x.
\end{equation}
Since 
\begin{equation} \label{eq:w_N_exact}
    w_N(x) = e^{-NV(x)} \frac{1-e^{-2N |x|(\frac{\pi}{2\eta}-1)}}{1-e^{-2N |x|\frac{\pi}{2\eta}}},
\end{equation}
we derive the following useful bounds
\begin{equation} \label{eq:w_V_ineq}
    \left(1- \frac{2\eta}{\pi} \right) e^{-NV(x)} \le w_N(x) \le e^{-NV(x)},
    \qquad
    \left| w_N'(x) \right| \le 4Ne^{-NV(x)}
\end{equation}
which can be readily verified.
We denote by $\rho_N$ and $\rho$ the equilibrium densities\footnote{Recall that the equilibrium measure $\nu$ associated to a potential $W$ is a probability measure minimizing the logarithmic energy $-\int \int \log|x-y| \nu(\diff x) \nu (\diff y)  + \int W(x) \nu (\diff x)$. When $W$ is continuous and $W(x)-2\log |x| \to +\infty$ as $|x| \to \pm \infty$ such minimizer exists, it is unique, it is compactly supported; see e.g. \cite{saff2013logarithmic}.} associated to the potentials $V_N$ and $V$. Their supports are respective the intervals $[\alpha_N,\beta_N]$ and $[\alpha,\beta]$. Their resolvents are
\begin{equation} \label{eq:resolvent_as_Cauchy_trans}
    \omega_N (z) = \int_{\alpha_N}^{\beta_N} \frac{\rho_N(x)}{z-x}\diff x,
    \qquad
    \omega (z) = \int_{\alpha}^{\beta} \frac{\rho(x)}{z-x}\diff x
\end{equation}
and their so-called $g$-functions are
\begin{equation} \label{eq:g_function_dis}
    g_N (z) = \int_{\alpha_N}^{\beta_N} \rho_N(x) \log (z-x) \diff x,
    \qquad
    g (z) = \int_{\alpha}^{\beta} \rho(x) \log (z-x) \diff x.
\end{equation}
Above, the branch of the logarithm is chosen so that 
\begin{equation} \label{eq:normalization_g}
    g_N(z), g(z) = \log z + O(1/z)
    \qquad
    \text{for } z\to \infty.
\end{equation}
We finally introduce the Lagrange multipliers $l_N,l$ associated to the constrained optimization problem that $\rho_N,\rho$ solve.  The multiplier $l$ is determined by the Euler-Lagrange relation
\begin{equation}\label{eq:EL_relation}
    g_{+}(x) + g_{-}(x) - V(x) = l \qquad \text{for } x\in [\alpha,\beta].
\end{equation}
and satisfies
\begin{equation}\label{eq:EL_inequality}
    g_{+}(x) + g_{-}(x) - V(x) < l \quad \text{for } x\notin [\alpha,\beta]
\end{equation}
Above $f\pm(x) = \lim_{\varepsilon \downarrow 0} f(x \pm \mathrm{i} \varepsilon)$. The same relations hold for the multiplier $l_N$ replacing the quantities $g,V,\alpha,\beta$ by $g_N,V_N,\alpha_N,\beta_N$, although we will not make use of them. 

For the limiting potential, all the quantities described above are explicit and were determined first in \cite{zinn2000six}; see also \cite{BleherFokin2006}. The endpoints are
\begin{equation} \label{eq:endpoints_alpha_beta}
    \alpha = -\pi \tan \left[ \frac{\pi}{4} (1-\zeta) \right]
    \qquad
    \text{and}
    \qquad
    \beta = \pi \tan \left[ \frac{\pi}{4} (1+\zeta) \right].
\end{equation}
The resolvent is
\begin{equation} \label{eq:closedform_resolvent}
    \omega(z) = \frac{1-\zeta}{2} + \frac{2}{ \mathrm{i} \pi} \log \left[ \frac{\sqrt{\beta(z-\alpha)} - \mathrm{i} \sqrt{\alpha(\beta-z)} }{\sqrt{z(\beta-\alpha)}} \right],
\end{equation}
while the $g$-function is
\begin{equation} \label{eq:closedform_gfunction}
    g(z) = z \omega(z) + 2 \log\left( \sqrt{z-\alpha} + \sqrt{z-\beta} \right) - (1 + 2 \log2).
\end{equation}
The normalization at infinity of $g$ determines the branches of the logarithms and square roots. Using the continuity of $g$ at $\beta$ and \eqref{eq:EL_relation} we can also determine
\begin{equation} \label{eq:lagrange_multiplier_dis}
    l = 2 \log\left( \frac{\pi}{2 \cos\left( \frac{\pi \zeta}{2} \right)} \right) -2 = 2 \log(\beta-\alpha) - 2 -4 \log 2.
\end{equation}
An explicit computation shows that
\begin{equation}
    \omega'(x) = - \frac{1}{x \sqrt{(x-\alpha)(x-\beta)}}<0,
    \qquad
    \text{for } x>\beta
\end{equation}
and that
\begin{equation}
    \omega(\beta+) = \frac{1-\zeta}{2}, 
    \qquad 
    \omega(+\infty) = 0.
\end{equation}
As a result the resolvent, restricted to the half-line $(\beta,+\infty)$
\begin{equation}
    \omega:(\beta,+\infty) \longrightarrow \left(0, \frac{1-\zeta}{2} \right)
\end{equation}
is invertible and its inverse is
\begin{equation}\label{eq:inverse_resolvent_dis}
    \omega^{-1} (y)= \frac{\pi}{2} \left[ \cot\left( \frac{\pi}{2}y \right) + \tan\left( \frac{\pi}{2}(y+\zeta) \right)  \right],
    \qquad
    \text{for } y \in \left(0, \frac{1-\zeta}{2} \right).
\end{equation}
This formula was first given in \cite[Appendix A]{ColomoPronkoZinnJustin2010}.

In the following sections we will use estimates from \cite{BleherFokin2006} which can be stated as follows. We have
\begin{equation} \label{eq:endpoint_estimates_dis}
    \alpha_N = \alpha + O(N^{-2}),
    \qquad
    \beta_N = \beta + O(N^{-2})
    \qquad
    \text{and}
    \qquad
    l_N = l + O(N^{-2}).
\end{equation}
Moreover
\begin{equation} \label{eq:omega_g_estimates_dis}
    \omega_N(z) = \omega(z) + O(N^{-2}),
    \qquad
    g_N(z) = g(z) + O(N^{-2}),
\end{equation}
locally uniformly for $z\in \mathbb{C} \setminus [\alpha,\beta]$, where the second estimate is understood
$z\notin (-\infty,\beta]$.
The $L^2$ squared norm $\mathsf{h}_{N,N}$ also possess sharp asymptotic estimate
\begin{equation} \label{eq:h_NN formula}
    \mathsf{h}_{N,N} = \frac{\pi(\beta-\alpha)}{2} e^{N l} \left(1+ O(N^{-1})\right).
\end{equation}

Moving to asymptotics of the polynomials $P_{N,N}$. We first observe that the set of their zeroes is uniformly bounded in $N$. To see this consider the 3-terms recurrence relation of their un-scaled version
\begin{equation}
    \theta P_j(\theta) = P_{j+1}(\theta) + Q_j P_j(\theta) + R_j P_{j-1}(\theta).
\end{equation}
The coefficients $R_j$ and $Q_j$ satisfy
\begin{equation}
    R_j = \frac{\mathsf{h}_j}{\mathsf{h}_{j-1}} = O(j^2),
    \qquad
    Q_j = \frac{1}{\mathsf{h}_j} \langle \theta P_j(\theta) | P_j(\theta) \rangle_\lambda = O(j).
\end{equation}
The first equalities in both relations follow by integrating the 3-terms recurrence relation. The second equality in the first relation follows from \eqref{eq:L2_norm_rescaled}, \eqref{eq:h_NN formula}. The second equality in the second relation can be derived combining the identity
\[
    (2j+1) \mathsf{h}_j = -\int_{\mathbb{R}} \theta \frac{\diff}{\diff \theta} \left[ e^{\lambda \theta} m(\theta) \right] P_j(\theta)^2 \diff \theta,
\]
and the bound $-\theta \frac{\diff}{\diff \theta} \left[ e^{\lambda \theta} m(\theta) \right] \ge C (|\theta| -1 )e^{\lambda \theta} m(\theta)$ which holds for some $C>0$.

As a result the scaled polynomials $P_{N,N}$ can be represented as (see e.g. \cite[Thm 2.2.4]{ismailBook})
\begin{equation}
    P_{N,N}(x) = \det[xI-J]
    \qquad
    \text{with}
    \qquad
    J= \left[ \begin{matrix}
        q_0  & \sqrt{r_1} & 0 & 0 & \cdots & 0
        \\
        \sqrt{r_1} & q_1 & \sqrt{r_2} & 0 & \cdots & 0
        \\
        \vdots & \ddots & \ddots & \ddots & & \vdots
        \\
        0 & \cdots & & \sqrt{r_{n-2}} & q_{n-2} & \sqrt{r_{n-1}}
        \\
        0 & \cdots & & 0& \sqrt{r_{n-1}} & q_{n-1}
    \end{matrix}\right],
\end{equation}
where $q_j = \eta Q_j/N = O(j/N)$ and $r_j = \eta^2  R_j/N^2=O(j^2/N^2)$. Since all entries of the matrix $J$ are uniformly bounded in $N$, the eigenvalues of $J$ are also uniformly bounded in $N$ by the Perron-Frobenius theorem. As a result we can choose $K>0$ large enough and independent of $N$ such that
\begin{equation} \label{eq:simple_bound_P_NN}
    \left| P_{N,N}(z) \right| \le (|z|+K)^N,
    \qquad
    \left| P_{N,N}'(z) \right| \le N(|z|+K)^N,
    \qquad
    \text{for all } z\in \mathbb{C}.
\end{equation}
Much sharper estimates for the polynomials $P_{N,N}$ and for their Cauchy transform were derived in \cite{BleherFokin2006}, which we present now. Introduce the Cauchy transform of $P_{N,N}(x) w_N(x)$
\begin{equation} \label{eq:Cauchy_transform_Pw}
    C_N(z) = \frac{1}{2 \pi \mathrm{i}} \int_{\mathbb{R}} \frac{P_{N,N}(x) w_N(x)}{x-z} \diff x.
\end{equation}
Define the functions
\begin{equation} \label{eq:upsilon}
    \Upsilon_N(z) = \left( \frac{z-\alpha_N}{z-\beta_N} \right)^{1/4},
    \qquad
    \Upsilon(z) = \left( \frac{z-\alpha}{z-\beta} \right)^{1/4}.
\end{equation}
Then, for 
\begin{equation} \label{eq:frak_d}
    \mathfrak{d} = \min \left\{ 1 , \frac{2 \eta}{ \pi - 2 \eta} \right\}
\end{equation}
we have
\begin{equation} \label{eq:Y11_N}
    P_{N,N}(z) = e^{N g_N(z)} \frac{\Upsilon_N(z)+\Upsilon_N(z)^{-1}}{2} (1+O(N^{-\mathfrak{d}}))
\end{equation}
and 
\begin{equation} \label{eq:Y12_N}
    C_N(z) = e^{N[l_N -g_N(z)]} \frac{\Upsilon_N(z) -\Upsilon_N(z)^{-1}}{-2 \mathrm{i}} (1+O(N^{-\mathfrak{d}}))
\end{equation}
locally uniformly for $z \in \mathbb{C} \setminus[\alpha,\beta]$. Combining the estimates for endpoints and Lagrange multiplier\eqref{eq:endpoint_estimates_dis} with the convergence of resolvent and $g$-function \eqref{eq:omega_g_estimates_dis} we can make the dependence on $N$ of expressions \eqref{eq:Y11_N}, \eqref{eq:Y12_N} minimal, obtaining
\begin{equation} \label{eq:Y11}
    P_{N,N}(z) = e^{N g(z)} \frac{\Upsilon(z)+\Upsilon(z)^{-1}}{2} (1+O(N^{-\mathfrak{d}}))
\end{equation}
and 
\begin{equation} \label{eq:Y12}
    C_N(z) = e^{N[l -g(z)]} \frac{\Upsilon(z) -\Upsilon(z)^{-1}}{-2 \mathrm{i}} (1+O(N^{-\mathfrak{d}}))
\end{equation}
locally uniformly for $z \in \mathbb{C} \setminus[\alpha,\beta]$.

\subsection{Asymptotic results for $h_N$} 

The result of \Cref{prop:generating_func_dis_exact} and the asymptotic limit of the squared norms $\mathsf{h}_N(\lambda)$ of \eqref{eq:L2_norm_rescaled}, \eqref{eq:h_NN formula} determine the behaviour of generating function $h_N(\gamma(\xi))$ in terms of the asymptotic expansion of the scalar product $\langle e^{\xi\theta} \mid P_{N}(\theta) \rangle_\lambda$. The asymptotic form of the latter will be evaluated in this section. For that we will employ a saddle point analysis. It turns out that the cases 
\[
    0 <\xi < \frac{\eta- \lambda}{2}
    \qquad
    \text{and}
    \qquad
    \frac{\eta-\lambda}{2} < \xi < \eta - \lambda,
\]
will have to be handled separately. One of the reasons for this is that, as we will shortly see, the saddle point $x_{*}(\xi)$ of the integrand in the scalar product $\langle e^{\xi\theta} \mid P_{N}(\theta) \rangle_\lambda$ is equal to the right endpoint $\beta$ of the equilibrium measure when $\xi = \frac{\eta- \lambda}{2}$.

\medskip

To state our main results, let us introduce several special functions. For $\xi \in (0,\eta-\lambda)\setminus \{ \frac{\eta-\lambda}{2} \}$, set
\begin{equation} \label{eq:saddle_point_dis}
    x_*=
    \begin{dcases}
        \omega^{-1}\left( \frac{\xi}{\eta}\right),
        & 0<\xi<\frac{\eta-\lambda}{2},\\[2pt]
        \omega^{-1}\left( \frac{\eta-\lambda-\xi}{\eta} \right),
        & \frac{\eta-\lambda}{2}<\xi<\eta-\lambda,
    \end{dcases}
\end{equation}
where $\omega^{-1}$ is given in \eqref{eq:inverse_resolvent_dis} and define 
\begin{equation} \label{eq:mathcal_A}
\mathcal A(\xi)=
\begin{dcases}
\displaystyle \frac{\sqrt{x_*}}{2}\left( \sqrt{x_*-\alpha} - \sqrt{x_*-\beta}\right),
    & 0<\xi<\frac{\eta-\lambda}{2},\\[8pt]
\displaystyle \frac{\sqrt{x_*}}{2}\left( \sqrt{x_*-\alpha} + \sqrt{x_*-\beta}\right),
    & \frac{\eta-\lambda}{2}<\xi<\eta-\lambda.
\end{dcases}
\end{equation}

\begin{theorem}\label{thm: inner product for xi}
Fix $0<\eta<\pi/2$ and $|\lambda|<\eta$.
For fixed $\xi \in (0,\eta-\lambda) \setminus\{ \frac{\eta-\lambda}{2} \}$, as $N\to\infty$, we have
\begin{equation} \label{eq: inner product for xi}
    \left\langle e^{\xi\theta}\middle| P_{N-1}(\theta) \right\rangle_\lambda
    =
    \frac{\mathcal{A}(\xi)}{\eta} (N-1)!
    \left[ \frac{\pi}{2\eta}
    \frac{ \sin \left( \frac{\pi \xi}{2 \eta} \right)}{ \cos \left( \frac{\pi \lambda}{2 \eta} \right) \cos \left( \frac{\pi (\lambda+ \xi)}{2\eta} \right) } \right]^{N-1}
    \left(1+O(N^{-\mathfrak d})\right),    
\end{equation}
where $\mathfrak d$ given in \eqref{eq:frak_d}. 
\end{theorem}

As a corollary, we obtain the following theorem, which is the main result of this section. 

\begin{theorem} \label{thm:asympt_h_N_dis}
Fix $0<\eta<\pi/2$ and $|\lambda|<\eta$.
Fix also $\xi \in (0,\eta-\lambda) \setminus\{ \frac{\eta-\lambda}{2} \}$ and recall $\gamma(\xi)$ from \eqref{eq: gamma(xi)}. Then, as $N\to\infty$, we have
\begin{equation} \label{eq:generatingfunc}
    h_N(\gamma(\xi)) = \mathcal{B}(\xi) \, F(\xi)^{N-1} \left(1+O(N^{-\mathfrak d})\right),
\end{equation}
where
\begin{equation} \label{eq:rate_fn_dis}
    F_\mathrm{d}(\xi) = \frac{2 \eta}{\pi}
            \frac{ \sin(\eta+\lambda+\xi) 
            \cos\left(\frac{\pi \lambda}{2\eta}\right)  \sin\left(\frac{\pi\xi}{2\eta}\right)}
            {
            \sin(\eta+\lambda)
            \cos\left(\frac{\pi(\lambda+\xi)}{2\eta}\right)
            \sin\xi}
\end{equation}
and the constant order term is given by
\begin{equation}
    \mathcal{B}(\xi) = \mathcal{A}(\xi) \frac{2}{\pi}\cos\left( \frac{\pi \lambda}{2 \eta} \right)
    \frac{\sin(\eta-\lambda-\xi) \sin(\eta+\lambda+\xi)}{\sin(\eta-\lambda) \sin(\eta+\lambda)}
\end{equation}
Above $\mathcal{A}$ was defined in \eqref{eq:mathcal_A} and $\mathfrak{d}$ in \eqref{eq:frak_d}.
\end{theorem}

\begin{remark}
    The analysis we perform below does not allow to extend the asymptotic expansion on the right hand side of \eqref{eq:generatingfunc} to the special point $\xi=(\eta-\lambda)/2$. This is because the saddle point analysis we perform becomes singular at $\xi=(\eta-\lambda)/2$, when the saddle point $x_*$ coalesces with the edge $\beta$ of the support of the equilibrium measure $\rho$.
\end{remark}

\begin{remark} \label{rmk:rate_fn_agrees}
    The rate of the generating function in \eqref{eq:generatingfunc} agrees with the asymptotics derived by Colomo-Pronko in \cite{colomo2010arctic}, after appropriately changing the parametrisations to match theirs. The value of the rate function $F_{\mathrm{d}}(\xi)$ at the special point $\xi = \frac{\eta - \lambda}{2}$ can be recovered by continuity.
\end{remark}

\begin{proof}[Proof of \Cref{thm:asympt_h_N_dis}]
    Combining the asymptotics for $\mathsf{h}_{N-1}$ given by \eqref{eq:L2_norm_rescaled}, \eqref{eq:h_NN formula} and those for the scalar product $\left\langle e^{\xi\theta}\middle| P_{N-1}(\theta) \right\rangle_\lambda$ given by \Cref{thm: inner product for xi} yields \eqref{eq:generatingfunc} by \eqref{eq:generating_func_dis_exact}, since \eqref{eq:endpoints_alpha_beta} gives $\beta-\alpha=2\pi/\cos(\pi\zeta/2)$ and $\zeta=\lambda/\eta$.
\end{proof}

\subsection{Proof of \Cref{thm: inner product for xi} for $\xi \in \left( \frac{\eta-\lambda}{2}, \eta- \lambda \right)$} \label{subs:proof_xi_second_interval_dis}

We start with the case $\xi \in \left( \frac{\eta-\lambda}{2}, \eta- \lambda \right)$ which turns out to be less involved than the one that will be treated in \Cref{subs:proof_xi_first_interval_dis}. Recall the rescaled parameter $\zeta$ from \eqref{eq:zeta_dis} and introduce 
\begin{equation}
    \mu = \frac{\xi}{\eta}\in \left( \frac{1- \zeta}{2}, 1-\zeta \right).
\end{equation}
Using the relation \eqref{eq:scalar_prod_rescaled}, we consider the integral
\begin{equation} \label{eq:scalar_prod_xi_large_dis}
    \int_{\mathbb{R}} e^{N \mu x} P_{N,N}(x) w_N(x) \diff x = \left[ \int_{-\infty}^R + \int_{R}^r + \int_{r}^{+\infty}\right]e^{N \mu x} P_{N,N}(x) w_N(x) \diff x.
\end{equation}
We will show that, choosing 
\[
    \beta<R < x_*<r
\]
appropriately, the contribution of the integrals over the half lines $(-\infty,R)$ and $(r,+\infty)$ is negligible, and the right hand side is dominated by the integral over the segment $(R,r)$.

Using \eqref{eq:Y11} and \eqref{eq:w_N_exact}, we have
\begin{equation} \label{eq:saddle_point_xi_large_dis}
    \begin{split}
        &\int_R^r e^{N\mu x}P_{N,N}(x)w_N(x)\,\diff x
        \\
        &= \int_R^r \exp \left\{N [\mu x+g(x)-V(x)] + O(N^{-\mathfrak d}) \right\} \frac{\Upsilon(x)+\Upsilon(x)^{-1}}{2}\diff x
        \\
        & = \sqrt{\frac{2\pi}{N|g''(x^*)|}} \frac{\Upsilon(x_*)+\Upsilon(x_*)^{-1}}{2} \exp \left \{N(\mu x_*+g(x_*)-V(x_*))+O(N^{-\mathfrak{d}}) \right\}.
    \end{split}
\end{equation}
Above, the second equality is a standard application of Laplace's method where we used the fact that the equation
\[
    \frac{\diff}{\diff x} \left[ \mu x+g(x)-V(x) \right] = \omega(x) - (1-\zeta -\mu) = 0
\]
admits a unique solution for $x\in (\beta,+\infty)$ given by $x_* = \omega^{-1}(1-\zeta-\mu)$, since $1-\zeta-\mu \in (0,\frac{1-\zeta}{2})$. This was explained in \Cref{subs:preliminaries}. Moreover at such point we have $g''(x_*)<0$.

Let us now come to the estimation of the tail integrals in the right hand side of \eqref{eq:scalar_prod_xi_large_dis}. For any $R > 0$ we have the following chain of inequalities
\begin{equation} \label{eq:estimate_xi_large_remainder_1_dis}
    \begin{split}
        &\left|\int_{-\infty}^R e^{N\mu x }P_{N,N}(x) w_N(x) \diff x \right|
        \\
        &\leq  \left[\int_{-\infty}^R P_{N,N}(x)^2 w_N(x) \diff x\right]^{\frac{1}{2}} \left[\int_{-\infty}^R e^{2N \mu x} w_N(x) \diff x\right]^{\frac{1}{2}} 
        \\
        &\leq \sqrt{\mathsf{h}_{N,N}} \left[ 2\int_{-\infty}^0 e^{2N \mu x} e^{N(1+\zeta)x} \diff x + 2\int_{0}^R e^{2N \mu x} e^{-N(1-\zeta)x} \diff x \right]^{\frac{1}{2}}
        \\
        &= \sqrt{\mathsf{h}_{N,N}} \left[\frac{2}{N(2\mu+1+\zeta) } + \frac{2\left(e^{N(2\mu-1+\zeta)R}-1 \right)}{N(2\mu-1+\zeta)} \right]^{\frac{1}{2}},
        \\
        &\le \sqrt{\mathsf{h}_{N,N}} \left[ (2R + 1) e^{N(2\mu-1+\zeta)R} \right]^{\frac{1}{2}}.
    \end{split}
\end{equation}
In the first inequality we used Cauchy-Schwarz, in the second inequality we upper-bounded the $L^2$ norm of $P_{N,N}$ over $(-\infty,R)$ with that over the whole line $\mathsf{h}_{N,N}$ and in the second factor we used \eqref{eq:w_V_ineq}. Between the third and fourth line we simply evaluated the integrals, while the last inequality follows from the elementary bound $(e^{x}-1)/x \le e^{x}$ and the fact that $N\ge 1$. Using the estimate \eqref{eq:h_NN formula}, from \eqref{eq:estimate_xi_large_remainder_1_dis} we obtain
\begin{equation} \label{eq:estimate_xi_large_remainder_2_dis}
    \begin{aligned}
        &\left|\int_{-\infty}^R e^{N\mu x }P_{N,N}(x) w(x) \diff x \right| 
        \\
        & \le  \sqrt{(2R + 1)\frac{\pi (\beta - \alpha)}{2}} 
    \exp \left\{ N \left[ \left(\mu- \frac{1-\zeta}{2}  \right)R + \frac{l}{2} \right] + O(N^{-1}) \right\}.
    \end{aligned}
\end{equation}
We now aim to compare the exponential growth of the right hand side of \eqref{eq:saddle_point_xi_large_dis} with that of \eqref{eq:estimate_xi_large_remainder_2_dis}. Recall by \eqref{eq:EL_relation} that, at $x = \beta$, 
\[
2g( \beta) - V(\beta) - l =0,
\]
where we are using the continuity of $g$ at $x = \beta$. Then, setting 
\[
    R = \beta + \delta
\]
for $\delta > 0$ small, the exponential growth rate in the right-hand side of \eqref{eq:estimate_xi_large_remainder_2_dis} is given by 
\begin{align*} \label{eq: simplified growth rate of left tail innerpdt}
     N \left[ \left(\mu- \frac{1-\zeta}{2}  \right)R + \frac{l}{2} \right] + O(N^{-1}) 
     =  N \left[\mu \beta +g(\beta) - V (\beta) + \left(\mu- \frac{1-\zeta}{2} \right) \delta \right] +O(N^{-1})
\end{align*}
where we are using that $V(\beta) = (1-\zeta)\beta$. The function
\[
    x \to \mu x + g(x) - V(x) = g(x) - (1-\zeta - \mu)x
\]
is strictly increasing in $x\in (\beta,x_*)$ and as a result we can find $\delta$ small enough so that
\[
    \mu \beta + g(\beta) - V(\beta) + \left(\mu- \frac{1-\zeta}{2} \right) \delta < \mu x_*+g(x_*)-V(x_*).
\]
For such choices of $\delta$ and hence of $R$ we have, using the function $\mathcal{A}$
\begin{equation} \label{eq:saddle_point_xi_large_dis_left_tail}
    \int_{-\infty}^r e^{N\mu x}P_{N,N}(x)w_N(x)\,\diff x = \mathcal{A}(\xi) \sqrt{\frac{2 \pi}{N}} e^{N[\mu x_*+g(x_*)-V(x_*)]} (1+O(N^{-\mathfrak{d}}) ).
\end{equation}

Finally, we can estimate the integral over $(r, +\infty)$ in \eqref{eq:scalar_prod_xi_large_dis} as
\begin{equation}
    \begin{split}
        &
        \left|\int_{r}^{+\infty}e^{N \mu x} P_{N,N}(x) w_N(x) \diff x \right| 
        \le 2 \int_{r}^{+\infty} (x+K)^N e^{ -N (1-\zeta-\mu)x} \diff x
        \\
        & \le 2 K^N \int_{r}^{+\infty} e^{ -N (1-\zeta-\mu - \frac{1}{K})x} \diff x
        = \frac{2}{N (1-\zeta-\mu-\frac{1}{K})} K^N e^{ -N (1-\zeta-\mu-\frac{1}{K})r}, 
    \end{split}
\end{equation}
where we used \eqref{eq:simple_bound_P_NN} and the elementary bound $\log(x+K) \le \log (K) + x/K$. Then, choosing $K \ge 2/(1-\zeta - \mu)$ we obtain
\begin{equation}
    \left|\int_{r}^{+\infty}e^{N \mu x} P_{N,N}(x) w(x) \diff x \right| \le \frac{4}{N(1-\zeta-\mu)}K^N e^{ -N (1-\zeta-\mu)r/2}.
\end{equation}
It is clear that we can take $r$ sufficiently large, independent of $N$ such that the right hand side of the above bound becomes exponentially smaller that the right hand side of \eqref{eq:saddle_point_xi_large_dis_left_tail}.

Combining the above bound with \eqref{eq:saddle_point_xi_large_dis_left_tail} and accounting for the prefactor given by \eqref{eq:scalar_prod_rescaled} shows that
\[
    \left\langle e^{\xi \theta} \middle| P_N(\theta) \right\rangle_\lambda = \left( \frac{N}{\eta} \right)^{N+1} \mathcal{A}(\xi) \sqrt{\frac{2 \pi}{N}} e^{N[\mu x_*+g(x_*)-V(x_*)]} (1+O(N^{-\mathfrak{d}}) ).
\]
After a further explicit evaluation we get
\begin{equation}
    \mu x_*+g(x_*)-V(x_*) = 2 \log \left[ \frac{\sqrt{x_*-\alpha} + \sqrt{x_*-\beta}}{2} \right] -1,
\end{equation}
which yields the expression in the right hand side of \eqref{eq: inner product for xi} after noticing that
\begin{equation}
    \left( \sqrt{x_* - \alpha} + \sqrt{x_* - \beta} \right)^2 = 2 \pi \frac{ \sin \left( \frac{\pi}{2} \mu \right)}{ \cos \left( \frac{\pi}{2} \zeta \right) \cos \left( \frac{\pi}{2} (\zeta+ \mu) \right) },
    \qquad
    \text{for } \mu \in \left( \frac{1-\zeta}{2}, 1-\zeta \right),
\end{equation}
rescaling the value of $N$ to $N-1$ and using Stirling's approximation to make $(N-1)!$ appear. This completes the proof of \Cref{thm: inner product for xi} for $\xi \in \left( \frac{\eta-\lambda}{2}, \eta- \lambda \right)$.

\subsection{Proof of \Cref{thm: inner product for xi} for $\xi \in \left( 0, \frac{\eta-\lambda}{2} \right)$} \label{subs:proof_xi_first_interval_dis}

Consider again the rescaled parameter $\zeta$ as in \eqref{eq:zeta_dis} and
\begin{equation} \label{eq:mu_small}
    \mu = \frac{\xi}{\eta} \in \left( 0 ,\frac{1-\zeta}{2} \right).
\end{equation}
As in \eqref{eq:saddle_point_dis} define
\[
    x_* = \omega^{-1}(\mu) > \beta.
\]
We consider the following decomposition
\begin{equation} \label{eq:scalar_prod_xi_small_dis}
    \int_{\mathbb{R}} e^{N \mu x} P_{N,N}(x) w(x) \diff x = \left[ \int_{-\infty}^{-R} + \int_{-R}^{x_*} + \int_{x_*}^R + \int_{R}^{+\infty}\right]e^{N \mu x} P_{N,N}(x) w_N(x) \diff x.
\end{equation}
In \Cref{prop:scalar_prod_main_as_complex_int} and \Cref{prop:opening_lenses} below we show that we can choose $R>0$ large enough, independent of $N$, so that
\begin{equation}
    \int_{-R}^{x_*} e^{N \mu x} P_{N,N}(x) w_N(x) \diff x = \mathcal{A}(\xi) \sqrt{\frac{2 \pi}{N}} e^{N[\mu x_* - g(x_*)+l]}(1+O(N^{-\mathfrak{d}})).
\end{equation}
The remainder term is estimated in \Cref{lem:integral_x_star_R} and \Cref{lem:upper_lower_tails} and we have
\begin{equation}
    \left| \left[ \int_{-\infty}^{-R} + \int_{x_*}^R + \int_{R}^{+\infty}\right]e^{N \mu x} P_{N,N}(x) w_N(x) \diff x \right| = O\left( e^{N[\mu x_* - g(x_*)+l - c]} \right),
\end{equation}
for some constant $c>0$. To complete the proof we only need to evaluate the rate function and match it with the right hand side of \eqref{eq: inner product for xi}. For this notice that
\begin{equation}
    \mu x_* - g(x_*) + l = -1 + \log\left[ \frac{\pi^2}{\cos(\frac{\pi \zeta}{2})^2 (\sqrt{x_*-\alpha} + \sqrt{x_*-\beta})^2} \right],
\end{equation}
which implies \eqref{eq: inner product for xi} since it can be verified that
\begin{equation}
    \left( \sqrt{x_* - \alpha} + \sqrt{x_* - \beta} \right)^2 = 2 \pi \frac{ \cos \left( \frac{\pi}{2} (\zeta+ \mu) \right) }{ \sin \left( \frac{\pi}{2} \mu \right) \cos \left( \frac{\pi}{2} \zeta \right) },
    \qquad
    \text{for } \mu \in \left( 0, \frac{1-\zeta}{2} \right).
\end{equation}
This completes the proof of \Cref{thm: inner product for xi} after rescaling $N$ to $N-1$.

\subsubsection{Analysis of the dominant term in \eqref{eq:scalar_prod_xi_small_dis}}

For this and the next subsection we define for convenience
\begin{equation} \label{eq:f_N_PNNwN}
    f_N(x) = P_{N,N}(x) w_N(x).
\end{equation}
We also record the bounds 
\begin{equation} \label{eq:exponential_bounds_p_N}
    \left| f_N(y) \right| \le 2K^N \exp\left\{N\left[ \frac{|y|}{K}-V(y)\right] \right\},
    \qquad
    \left| f_N'(x) \right| \le 6 N K^N \exp\left\{N\left[ \frac{|y|}{K}-V(y)\right] \right\},
\end{equation}
where the exponent is positive by our assumption on $K$. They follow from \eqref{eq:simple_bound_P_NN}, \eqref{eq:w_V_ineq} and the elementary inequality $\log(|y|+K)\le \log(K) + |y|/K$.

\medskip

Rather than analysing the function $f_N(x)$ we consider its representation
\begin{equation}
    f_N(x) = C_{N,+}(x) - C_{N,-}(x),
\end{equation}
where $C_N$ is the Cauchy transform \eqref{eq:Cauchy_transform_Pw}. This is a basic application of the Sokhotski–Plemelj formula. Such representation allows us to turn the real integration in \eqref{eq:scalar_prod_xi_small_dis} into a complex integration as showed next.

For $\varepsilon>0$ define the complex contour
\begin{equation}
    \mathsf{\Gamma}_\varepsilon^{\pm} = \pm\mathrm{i} \varepsilon + [-R,x_*]
    \qquad
    \text{and}
    \qquad
    \mathsf{\Gamma}_\varepsilon = \mathsf{\Gamma}_\varepsilon^+ \cup \mathsf{\Gamma}_\varepsilon^-,
\end{equation}
where in $\mathsf{\Gamma}_\varepsilon^+$ is right to left oriented, while $\mathsf{\Gamma}_\varepsilon^-$ is left to right oriented.
\begin{lemma} \label{prop:scalar_prod_main_as_complex_int}
    Let $K$ be a constant realizing the bound \eqref{eq:simple_bound_P_NN} and assume that $K >  (1-|\zeta|)^{-1}$. Then, setting 
    \begin{equation}\label{eq:choice_epsilon}
        \varepsilon=(K+R)^{-2N},    
    \end{equation} 
    we have, for $f_N$ as in \eqref{eq:f_N_PNNwN},
    \begin{equation} \label{eq:scalar_prod_main_as_complex_int}
        -\int_{\mathsf{\Gamma}_\varepsilon} e^{N \mu z} C_N(z) \diff z = \int_{-R}^{x_*} e^{N \mu x} f_N(x) \diff x + O\left( N^{-1}e^{N \mu x_*}\varrho^N \right),
    \end{equation}
    where $\varrho=(1+R/K)^{-1}\in (0,1)$.
\end{lemma}

\begin{proof}
    A direct evaluation shows that
    \begin{equation} \label{eq:integral_Cauchy_transform}
        -\int_{\mathsf{\Gamma}_\varepsilon} e^{N \mu z} C_N(z) \diff z 
        = \int_{-R}^{x_* } e^{N \mu x} \int_\mathbb{R} f_N(x+\nu \varepsilon) \frac{\cos(N\mu \varepsilon) + \nu \sin(N\mu \varepsilon)}{1+\nu^2} \frac{\diff \nu}{\pi} \diff x.
    \end{equation}
    We claim that, uniformly for $x \in [-R,x_*]$ we have
    \begin{equation} \label{eq:effective_Sokhotski_Plemelj}
        \int_\mathbb{R} f_N(x+\nu \varepsilon) \frac{\cos(N\mu \varepsilon) + \nu \sin(N\mu \varepsilon)}{1+\nu^2} \frac{\diff \nu}{\pi} = f_N(x) + O\left( \varrho^N \right),
    \end{equation}
    for $\varrho$ as in the statement of the Lemma.
    Also define
    \[
        L = \varepsilon^{-1/2} =  (K+R)^N
    \]
    and let us evaluate the contribution of above integration over $|\nu| \le L$ and $|\nu|>L$. In the first case we have 
    \begin{equation} \label{eq:Sokhotski_Plemelj_bulk}
        \begin{split}
            &\left|\int_{-L}^L f_N(x + \nu \varepsilon)   \frac{\cos(N\mu \varepsilon) + \nu \sin(N\mu \varepsilon)}{1+\nu^2} \frac{\diff \nu}{\pi} - f_N(x) \right|
            \\
            & \le \int_{-L}^L \left|  f_N(x + \nu \varepsilon) - f_N(x) \right|  \frac{ | \cos(N\mu \varepsilon) + \nu \sin(N\mu \varepsilon)|}{1+\nu^2} \frac{\diff \nu}{\pi}
            \\
            & \qquad\qquad\qquad\qquad\qquad\qquad
            + \left| f_N(x) \right| \left|1-\cos(N\mu \varepsilon) \frac{2}{\pi} \arctan(L) \right|
            \\
            &
            \le \varepsilon \| f_N'\|_\infty \int_{-L}^L \frac{|\nu|+N \mu \varepsilon \nu^2}{1+\nu^2} \diff \nu + \| f_N\|_\infty O(L^{-1})
            \\
            &
            \le 2 \varepsilon N K^{N} \left[ \log(1+L^2) +2 L N \mu \varepsilon \right] + O\left( \frac{K^N}{L} \right)
            \\
            &= O\left( \varrho^N \right)
        \end{split}
    \end{equation}
    Above we used $\int_{-L}^L \frac{\diff \nu}{\pi(1+\nu^2)} = \frac{2}{\pi} \arctan(L) = 1+O(L^{-1})$, the mean value theorem, elementary trigonometric bounds and \eqref{eq:exponential_bounds_p_N}. The integral over $|\nu|>L$ in the left hand side of \eqref{eq:effective_Sokhotski_Plemelj} is exponentially small as shown by the following computation
    \begin{equation} \label{eq:Sokhotski_Plemelj_tails}
        \begin{split}
            &\int_{|\nu|>L} \left| f_N(x+\nu \varepsilon) \right|  \frac{ | \cos(N\mu \varepsilon) + \nu \sin(N\mu \varepsilon)|}{1+\nu^2} \frac{\diff \nu}{\pi}
            \\
            &
            \le 2 \| f_N \|_\infty \int_L^{\infty} \frac{\diff \nu}{\pi (1+\nu^2)} + \frac{N\mu \varepsilon}{\pi L} \int_{|\nu|>L} \left| f_N(x+\nu \varepsilon) \right|  \diff \nu
            \\
            &
            \le \frac{4}{\pi} \frac{ K^N}{L} + \frac{ N \mu }{\pi L} \int_{\mathbb{R}} \left| f_N(y) \right|  \diff y
            \\
            &
            \le \frac{4}{\pi} \frac{ K^N}{L} + \frac{4\mu}{\pi (1-|\zeta|-K^{-1})} \frac{ K^N }{ L} 
            = O(\varrho^N).
        \end{split}
    \end{equation}
    Combining \eqref{eq:Sokhotski_Plemelj_bulk} and \eqref{eq:Sokhotski_Plemelj_tails} shows \eqref{eq:effective_Sokhotski_Plemelj}, which implies \eqref{eq:scalar_prod_main_as_complex_int} thanks to \eqref{eq:integral_Cauchy_transform}.
\end{proof}

The contour integral in the left hand side of \eqref{eq:scalar_prod_main_as_complex_int} can be deformed to a steep descent one, where the saddle point method applies. We do this next.

\begin{lemma} \label{prop:opening_lenses}
    Choose $\varepsilon$ as in \eqref{eq:choice_epsilon}. We can choose $R$ large enough so that
    \begin{equation}
        -\int_{\mathsf{\Gamma}_\varepsilon} e^{N \mu z} C_N(z) \diff z = \mathcal{A}(\xi) \sqrt{\frac{2 \pi}{N}} e^{N[\mu x_* - g(x_*)+l]}(1+O(N^{-\mathfrak{d}})).
    \end{equation}
    Above we recall that $\mu=\xi/\eta$,that the function $\mathcal{A}$ was defined in \eqref{eq:mathcal_A} and $\mathfrak{d}$ was given in \eqref{eq:frak_d}.
\end{lemma}

\begin{proof}
    Let $M>0$ and define, as in \Cref{fig:deformed-contour}, the contours
    \begin{equation}
        \mathsf{\Gamma}_{\varepsilon,M}^{\pm} = [x_*\pm\mathrm{i} \varepsilon, x_*\pm\mathrm{i}M] \cup [x_*\pm\mathrm{i}M, -R\pm\mathrm{i}M] \cup [-R\pm\mathrm{i}M, -R\pm\mathrm{i}\varepsilon]
    \end{equation}
    and 
    \begin{equation}
        \mathsf{\Gamma}_{\varepsilon,M}=\mathsf{\Gamma}_{\varepsilon,M}^{+} \cup \mathsf{\Gamma}_{\varepsilon,M}^{-}.
    \end{equation}
    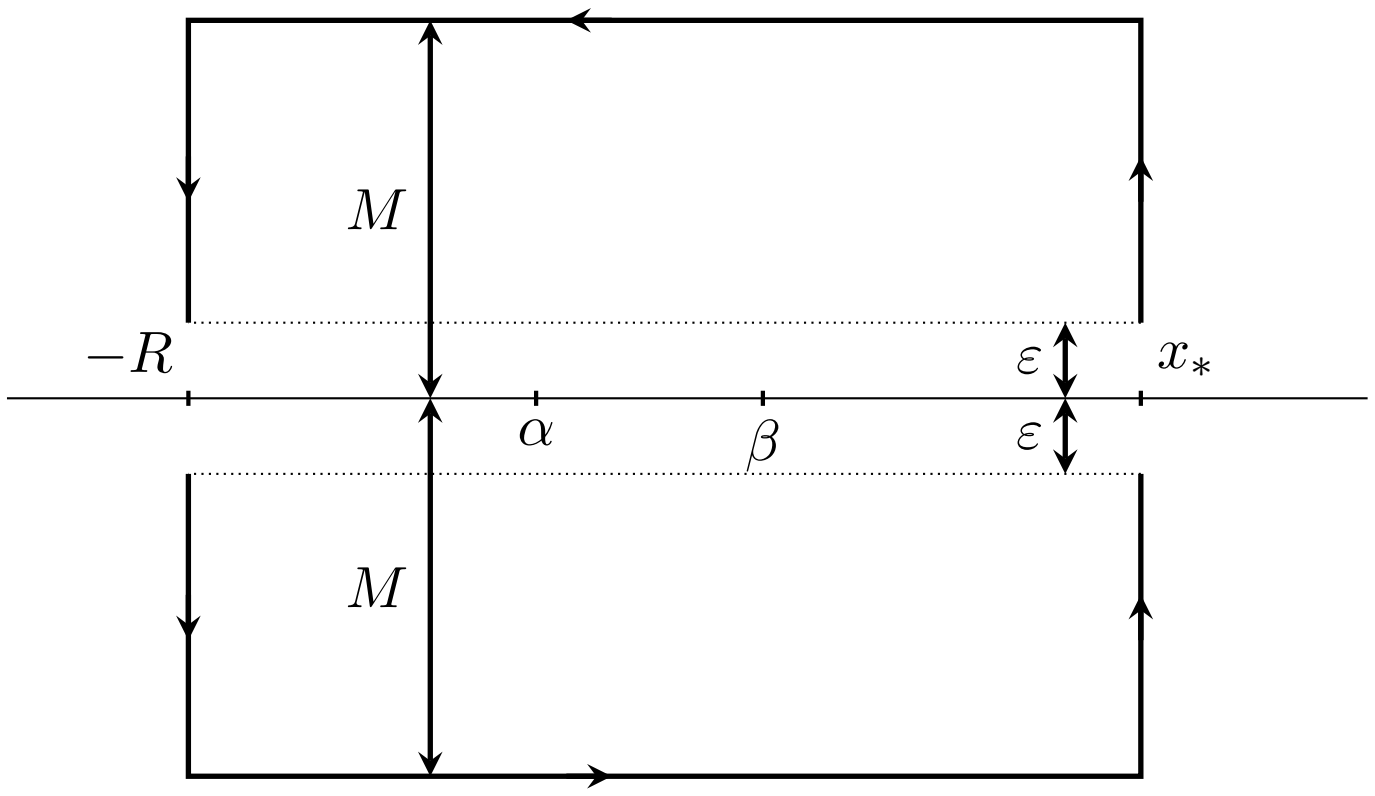
\begin{figure}[htbp]
        \centering
        \begin{tikzpicture}[>=stealth, scale=1, line width=1pt]
            
            \draw[black,thin] (-6,0) -- (3,0);

            \draw (1.5,0.5) --++ (0,2) --++ (-6.3,0) --++ (0,-2);
            \draw[->] (1.5,1.3) --++ (0,.3);
            \draw[<-] (-4.8,1.3) --++ (0,.3);
            \draw[->] (-2,2.5) --++ (-.3,0);

            \draw[thick] (-2.5,-0.05) --++ (0,0.1) node[below,yshift=-.05cm] {$\alpha$};

            \draw[thick] (-1,-0.05) --++ (0,0.1) node[below,yshift=-.05cm] {$\beta$};

            \draw[thick] (1.5,-0.05) --++ (0,0.1) node[above,xshift=.3cm,yshift=-.05cm] {$x_*$};

            \draw[<->] (-3.2,0) --++ (0,2.5) node[midway,left] {$M$};

            \draw[<->] (1,0) --++ (0,.5) node[midway,left] {$\varepsilon$};
            
            \draw[densely dotted, thin] (1.5,.5) --++ (-6.3,0); 

            \draw[thick] (-4.8,-0.05) --++ (0,0.1) node[above,xshift=-.4cm,yshift=-.05cm] {$-R$};

            \draw (1.5,-0.5) --++ (0,-2) --++ (-6.3,0) --++ (0,2);
            \draw[<-] (1.5,-1.3) --++ (0,-.3);
            \draw[->] (-4.8,-1.3) --++ (0,-.3);
            \draw[<-] (-2,-2.5) --++ (-.3,0);

             \draw[<->] (-3.2,0) --++ (0,-2.5) node[midway,left] {$M$};

            \draw[<->] (1,0) --++ (0,-.5) node[midway,left] {$\varepsilon$};

            \draw[densely dotted, thin] (1.5,-.5) --++ (-6.3,0);

        \end{tikzpicture}
        \caption{The deformed contour $\mathsf{\Gamma}_{\varepsilon,M}$.}
        \label{fig:deformed-contour}
    \end{figure}
    The orientation of the contour $\mathsf{\Gamma}_{\varepsilon,M}$ is as shown in \Cref{fig:deformed-contour}.
    Since the function $C_N$ is analytic on $\mathbb{C}\setminus \mathbb{R}$ we have
    \begin{equation}
        -\int_{\mathsf{\Gamma}_\varepsilon} e^{N \mu z} C_N(z) \diff z = -\int_{\mathsf{\Gamma}_{\varepsilon,M}} e^{N \mu z} C_N(z) \diff z,
    \end{equation}
    where $\mathsf{\Gamma}_{\varepsilon,M}$ is given a counter-clockwise orientation. The contour $\mathsf{\Gamma}_{\varepsilon,M}$ is steep descent for the function $e^{N\mu z}C_N(z)$ and that the main contribution comes from the vertical integration on segments $[x_*-\mathrm{i}M ,x_*-\mathrm{i} \varepsilon] \cup [x_*+\mathrm{i} \varepsilon ,x_*+\mathrm{i} M]$. To see this write
    \begin{equation} \label{eq:approx_e_CN}
        e^{N\mu z}C_N(z) = \frac{\Upsilon(z)-\Upsilon(z)^{-1}}{-2\mathrm{i}} \exp\left\{N \left[ \mu z - g(z) + l \right] \right\}(1+O(N^{-\mathfrak{d}})) 
    \end{equation}
    which follows from \eqref{eq:Y12}, since the contour $\mathsf{\Gamma}_{\varepsilon,M}$ is uniformly away from the cut $[\alpha,\beta]$. Observe that
    \begin{equation}
        \frac{\diff}{\diff y} \Re \left\{  \mu z - g(z) + l \right\}\big|_{z = x_*+ \mathrm{i} y} = \Im \left\{ \omega(x_*+ \mathrm{i} y)  \right\}
        =-y \int_\alpha^\beta \frac{\rho(t)}{(x_*-t)^2+y^2}\diff t,
    \end{equation}
    where we used the relation $g'(z) = \omega(z)$, \eqref{eq:resolvent_as_Cauchy_trans} and the fact that $\rho$ is a probability density. Then the real part of the rate function $\mu z -g(z)+l$ is strictly decreasing away from the real axis on the segments $[x_*\pm \mathrm{i} \varepsilon ,x_*\pm \mathrm{i}M]$ and a standard saddle point approximation yields
    \begin{equation} \label{eq:saddle_point_vertical}
        \begin{split}
            &\left[ \int_{-M}^{-\varepsilon} +\int_{\varepsilon}^M \right] e^{N \mu(x_*+\mathrm{i}y)}C_N(x_*+\mathrm{i}y)  \mathrm{i} \diff y
            \\
            &
            =-\mathcal{A}(\xi) \sqrt{\frac{2 \pi}{N}} e^{N[\mu x_* - g(x_*)+l]}(1+O(N^{-\mathfrak{d}}))  + O \left( \varepsilon e^{N[\mu x_* - g(x_*)+l]} \right)
            \\
            & = -\mathcal{A}(\xi) \sqrt{\frac{2 \pi}{N}} e^{N[\mu x_* - g(x_*)+l]}(1+O(N^{-\mathfrak{d}}))
        \end{split}
    \end{equation}
    The remainder term including $\varepsilon$ accounts for the gap $[x_*- \mathrm{i} \varepsilon ,x_*+ \mathrm{i} \varepsilon]$ in the integration contour and it is exponentially smaller than the dominating term by the choice \eqref{eq:choice_epsilon} of $\varepsilon$.

    We are left to bound the contribution coming from the integration on the remaining segments. Using again the approximation \eqref{eq:approx_e_CN} and the asymptotic condition \eqref{eq:normalization_g} for $g$, we can choose $M,R$ large enough so that for $N$ large enough we have
    \begin{equation} \label{eq:bound_horizontal_contour}
       \left|e^{N \mu z}C_N(z)\right| \le  \exp\left\{ N \left[ \mu x_* - \frac{1}{2}\log(M) + l \right]\right\} 
       \qquad
       \text{for } z\in [x_*\pm\mathrm{i}M, -R\pm\mathrm{i}M]
    \end{equation}
    and
    \begin{equation} \label{eq:bound_vertical_negative_contour}
       \left|e^{N \mu z}C_N(z)\right| \le  \exp\left\{ N \left[ -\mu R - \frac{1}{2}\log(R) + l \right]\right\} 
       \qquad
       \text{for } z\in [-R\pm\mathrm{i}M, -R\pm\mathrm{i}\varepsilon].
    \end{equation}
    It is clear that the rate functions in the right hand sides of \eqref{eq:bound_horizontal_contour}, \eqref{eq:bound_vertical_negative_contour} can be made to assume arbitrarily negative values choosing $M,R$ large and in particular such rates can be made smaller than that in the right hand side of \eqref{eq:saddle_point_vertical}. Then, combining \eqref{eq:saddle_point_vertical} with \eqref{eq:bound_horizontal_contour} \eqref{eq:bound_vertical_negative_contour} concludes the proof.
\end{proof}

Combining \Cref{prop:scalar_prod_main_as_complex_int} with \Cref{prop:opening_lenses} and taking $R$ sufficiently large, yields
\begin{equation}
    \int_{-R}^{x_*} e^{N \mu x} P_{N,N}(x) w_N(x) \diff x = \mathcal{A}(\xi) \sqrt{\frac{2 \pi}{N}} e^{N[\mu x_* - g(x_*)+l]}(1+O(N^{-\mathfrak{d}})),
\end{equation}
concluding the analysis of the integration over $[-R,x_*]$ in \eqref{eq:scalar_prod_xi_small_dis}.

\subsubsection{Analysis of the remainder terms in \eqref{eq:scalar_prod_xi_small_dis}}

\begin{lemma} \label{lem:integral_x_star_R}
    For any $R>x_*$ finite we can find a constant $C$ independent of $N$ such that
    \begin{equation}
        \left|\int_{x_*}^R e^{N \mu x} f_N(x) \diff x \right| \le  C e^{N [\mu x_* + g(x_*)-V(x_*)]}.
    \end{equation}
    Moreover 
    \begin{equation} \label{eq:ineq_exponents}
        \mu x_* + g(x_*)-V(x_*) < \mu x_* - g(x_*)+l.
    \end{equation}
\end{lemma}

\begin{proof}
    By the asymptotics \eqref{eq:Y11} and the bound \eqref{eq:w_V_ineq}, we have
    \begin{equation}
        \begin{split}
            \left|\int_{x_*}^R e^{N \mu x} f_N(x) \diff x \right|
            &
            \le 
            \int_{x_*}^R e^{ N\left[ g(x) -(1-\zeta-\mu) x \right] +O(1)} \diff x
            \\
            & \le (R-x_*) e^{ N\left[ g(x_*) -(1-\zeta -\mu) x_* \right] +O(1)}.
        \end{split}
    \end{equation}
    In the second inequality we used the fact that
    \begin{equation}
        \frac{\diff}{\diff x} [g(x) -(1-\zeta-\mu) x] = \omega(x)-(1-\zeta-\mu) < 0.
    \end{equation}
    Finally the inequality \eqref{eq:ineq_exponents} is equivalent to \eqref{eq:EL_inequality}.
\end{proof}

\begin{lemma} \label{lem:upper_lower_tails}
    We can choose $R>0$ large enough so that, for all $N>0$ we have
    \begin{equation}
        \left|\left[ \int_{-\infty}^{-R} + \int_R^\infty \right] e^{N \mu x} f_N(x) \diff x \right| \le  e^{N[\mu x_* - g(x_*)+l-1]}.
    \end{equation}
\end{lemma}
\begin{proof}
    Let $K>0$ be a constant realizing \eqref{eq:simple_bound_P_NN}. Using the bounds \eqref{eq:exponential_bounds_p_N} we have the tail estimates
    \[
        \left| e^{N \mu x} f_N(x) \right| \le 
        \begin{cases}
            2K^N\exp\left\{ N[\mu - 1+ \zeta +K^{-1}  ]x \right\}    & x\ge 0
            \\
            2K^N\exp\left\{ N[\mu + 1+ \zeta - K^{-1}  ]x \right\} & x<0
        \end{cases}
    \]
    Then, defining
    \[
        \theta = \min\{1+\mu+ \zeta,1-\mu -
        \zeta\} >0
    \]
    and taking $ K \ge 2/ \theta$, we have
    \begin{equation}
        \left|\left[ \int_{-\infty}^{-R} + \int_R^\infty \right] e^{N \mu x} f_N(x) \diff x \right|
        \le 4 K^N \int_R^\infty  e^{-N x \theta/2} \diff x
        = \frac{8 K^{N}}{N\theta} e^{-NR \theta/2}.
    \end{equation}
    The exponential decay rate in right hand side can be made arbitrarily fast taking $R$ large enough independent of $N$, which completes the proof. 
\end{proof}

\section{Asymptotics in the critical line $\Delta = -1$} \label{sect: asymptotics in crit line}

The goal of this section is to compute the asymptotic expansion of the moment generating function $h_N(z)$ for choices of vertex weights
\begin{equation}
    a= 1-\zeta,
    \qquad
    b = 1+\zeta,
    \qquad
    c= 2
    \qquad
    \text{for } \zeta \in (-1,1).
\end{equation}
Under these choices we have $\Delta=-1$. The asymptotic analysis follows the same strategy of that in \Cref{sect: asymptotics in the disordered phase} and as a result we will streamline the arguments.

To state our main result we introduce several functions similar to those described in the preceding section. Recall the inverse resolvent $\omega^{-1}$ from \eqref{eq:inverse_resolvent_dis} and for $\xi \in (0,1-\zeta)\setminus \{ \frac{1-\zeta}{2} \}$, set
\begin{equation} \label{eq:saddle_point_crit}
    x_*=
    \begin{dcases}
        \omega^{-1}\left(\xi \right),
        & 0<\xi<\frac{1-\zeta}{2},\\[2pt]
        \omega^{-1}\left( 1-\zeta-\xi\right),
        & \frac{1-\zeta}{2}<\xi<1-\zeta,
    \end{dcases}
\end{equation}
As in \eqref{eq:mathcal_A}, define
\begin{equation} \label{eq:mathcal_A_crit}
\mathcal A(\xi)=
\begin{dcases}
\displaystyle \frac{\sqrt{x_*}}{2}\left( \sqrt{x_*-\alpha} - \sqrt{x_*-\beta}\right),
    & 0<\xi<\frac{1-\zeta}{2},\\[8pt]
\displaystyle \frac{\sqrt{x_*}}{2}\left( \sqrt{x_*-\alpha} + \sqrt{x_*-\beta}\right),
    & \frac{1-\zeta}{2}<\xi<1-\zeta.
\end{dcases}
\end{equation}
where $\alpha,\beta$ are as in \eqref{eq:endpoints_alpha_beta}.

\begin{theorem} \label{thm: asympt_h_N_critical}
Fix $|\zeta|<1$.
Let $\xi \in (0,1-\zeta)
\setminus\{\frac{1-\zeta}{2}\}$ and set
\begin{equation} \label{eq:gamma_crit}
    \gamma(\xi)
    = \frac{(1-\zeta)(1+\zeta+\xi)}
           {(1+\zeta)(1-\zeta-\xi)}.
\end{equation}
Then, as $N\to\infty$, we have
\begin{equation}\label{eq:generatingfunc_critical}
    h_N(\gamma(\xi))
    = \mathcal B_\mathrm{c}(\xi)\,F_\mathrm{c}(\xi)^{N-1}
      \left(1+O(N^{-1})\right),
\end{equation}
locally uniformly in $\xi$, where
\begin{equation} \label{eq:rate_fn_crit}
    F_\mathrm{c}(\xi)
    = \frac{2}{\pi}
      \frac{(1+\zeta+\xi)
            \cos\left(\frac{\pi\zeta}{2}\right)
            \sin\left(\frac{\pi\xi}{2}\right)}
           {(1+\zeta)
            \cos\left(\frac{\pi(\zeta+\xi)}{2}\right)\xi}
\end{equation}
and the constant order term is given by
\begin{equation}
    \mathcal B_\mathrm{c}(\xi)
    = \mathcal A(\xi)\frac{2}{\pi} \cos \left( \frac{\pi \zeta}{2} \right)
      \frac{(1-\zeta-\xi)(1+\zeta+\xi)}
           {(1-\zeta)(1+\zeta)}.
\end{equation}
Here $\mathcal A$ is given by \eqref{eq:mathcal_A_crit}.
\end{theorem}

\subsection{Proof outline of \Cref{thm: asympt_h_N_critical}}

The proof strategy for \Cref{thm: asympt_h_N_critical} is identical to that of \Cref{thm:asympt_h_N_dis}. The first step is to express the generating function $h_N(z)$ in terms of quantities involving special orthogonal polynomials related to the Izergin-Korepin determinant representation of the partition function of the six vertex model.

\begin{definition} \label{def:measure_crit}
    Fix a parameter $\zeta \in (-1,1) $. For $\theta \in \mathbb{R}$, define the density
    \begin{equation} \label{eq:measure_critical}
        m^{\mathrm{c}} (\theta) = e^{-|\theta|},
    \end{equation}
    and the scalar product 
    \begin{equation} \label{eq:scalar_prod_crit}
        \langle f(\theta) | g(\theta)\rangle_\zeta^{\mathrm{c}} = 
        \int_ \mathbb{R} \diff \theta \,  m^{\mathrm{c}} (\theta) e^{\zeta \theta} f(\theta) g(\theta).
    \end{equation}
    We also introduce the family $\{ P_k^{\mathrm{c}} (\theta) \}_{k\ge 0}$ of monic polynomials on $\mathbb{R}$ orthogonal with respect to the density $m^{\mathrm{c}} (\theta) e^{\zeta \theta}$. Their squared $L^2$ norms are denoted by
    \begin{equation}
        \mathsf{h}_N^{\mathrm{c}} = \langle P_N^{\mathrm{c}}(\theta)  | P_N^{\mathrm{c}}(\theta)\rangle_\zeta^{\mathrm{c}}.
    \end{equation}
\end{definition}

Now we state an analogue of \Cref{prop:generating_func_dis_exact}. The proof is similar and omitted. 

\begin{proposition} \label{prop:generating_func_crit_exact}
    Fix a parameter $\zeta \in (-1,1)$, recall the parameter $\gamma(\xi)$ from \eqref{eq:gamma_crit}, for $\xi \in (-1-\zeta,1-\zeta)$. Then, we have
    \begin{equation} \label{eq:generating_func_crit_exact}
        h_N(\gamma(\xi)) =
        \frac{1-\zeta-\xi}{1-\zeta}
        \frac{(N-1)!}{\xi^{N-1}}
        \left(\frac{1+\zeta+\xi}{1+\zeta}\right)^{N}
        \frac{\left\langle e^{\xi\theta} \middle| P_{N-1}^{\mathrm{c}}(\theta) \right\rangle_\zeta^{\mathrm{c}}}
        {\mathsf{h}_{N-1}^{\mathrm{c}}}.
    \end{equation}
\end{proposition}

The proof of \Cref{thm: asympt_h_N_critical} goes through the asymptotic analysis of expression \eqref{eq:generating_func_crit_exact}. The orthogonal polynomials $\{P^{\mathrm{c}}_k\}_{k \ge 0}$ were studied in \cite{bleher2012exact} through Riemann-Hilbert Problem and below we collect the necessary statements. In this Section we will keep the summary more concise compared to \Cref{subs:preliminaries}.

Introduce the rescaled polynomials 
\begin{equation}
    P_{n,N}^{\mathrm{c}} (x) = \frac{1}{N^n }P_n^{\mathrm{c}} (Nx).
\end{equation}
As before, the polynomials $\{P_{n,N}^{\mathrm{c}} (x)\}_{n \ge 0}$ are monic and orthogonal with respect to the measure $w(x)\, \diff x$, where 
\begin{equation}
    w(x) = e^{-N V(x)},
    \qquad
    \text{with}
    \qquad
    V(x) = |x| -\zeta x.
\end{equation}
In this rescaling, the $L^2$ squared norms of the family $\{P_{n,N}^{\mathrm{c}}(x)\}$ is given by 
\begin{equation} \label{eq:L^2_norm_crit_rescaled}
    \mathsf{h}_{n,N}^{\mathrm{c}} = \frac{\mathsf{h}_n^{\mathrm{c}}}{N^{2n+1}}.
\end{equation}
Since the potential $V$ is equal to the limiting potential \eqref{eq:V_dis} in the disordered phase, the corresponding equilibrium measure $\rho$ is equal to the limiting equilibrium measure which was denoted by $\rho$ in \Cref{subs:preliminaries}. Its one-cut support $[\alpha, \beta]$ has endpoints $\alpha, \beta$ as in \eqref{eq:endpoints_alpha_beta}.
Similarly, the resolvent $\omega$ and the $g$-function associated to the potential $V$, defined as in \eqref{eq:resolvent_as_Cauchy_trans} and \eqref{eq:g_function_dis} respectively, have the explicit forms as in \eqref{eq:closedform_resolvent} and \eqref{eq:closedform_gfunction} respectively. The inverse of the resolvent is also identical to \eqref{eq:inverse_resolvent_dis}. The Lagrange multiplier $l$ is also as in \eqref{eq:lagrange_multiplier_dis}. 

Moreover, \cite[Theorem 1]{bleher2012exact}, together with the rescaling
of the squared norms and Stirling's formula, gives
\begin{equation} \label{eq:L^2_norm_crit_rescaled_asympt}
    \mathsf{h}_{N,N}^{\mathrm{c}}
    = \frac{\pi(\beta-\alpha)}{2} e^{Nl}
      \left(1+O(N^{-1})\right),
\end{equation}
which is the analogue of \eqref{eq:h_NN formula}. We introduce, as in \eqref{eq:Cauchy_transform_Pw}, the Cauchy transform of $P_{N,N}^{\mathrm{c}}$ given by
\begin{equation} \label{eq:Cauchy_transform_crit}
    C_N^{\mathrm{c}}(z) = \frac{1}{2\pi i} \int_\mathbb{R} \frac{P_{N,N}^{\mathrm{c}}(x) w(x)}{x-z} \diff x.
\end{equation}
Then one has, as analogues to \eqref{eq:Y11}, \eqref{eq:Y12}, 
\begin{equation} \label{eq:Y11_crit}
    P_{N,N}^{\mathrm{c}}(z) = e^{Ng(z)} \frac{\Upsilon(z) +\Upsilon(z)^{-1}}{2}(1+O(N^{-1})),
\end{equation}
and 
\begin{equation}\label{eq:Y12_crit}
     C_{N}^{\mathrm{c}}(z) = e^{N(l-g(z))} \frac{\Upsilon(z) -\Upsilon(z)^{-1}}{-2i}(1+O(N^{-1})),
\end{equation}
locally uniformly for $z \in \mathbb{C} \setminus [\alpha, \beta]$. Here the function $\Upsilon$ is as in \eqref{eq:upsilon}. 

Strictly speaking, the estimates in \cite[Equations~(9.2) and~(10.2)]{bleher2012exact} only yield an error of order $O(1/\log N)$ in \eqref{eq:Y11_crit} and \eqref{eq:Y12_crit}. It is however a simple exercise, using the explicit expressions for the jump matrices in \cite[Equations~(5.4) and~(5.5)]{bleher2012exact}, to sharpen these estimates to $O(N^{-1})$ away from the jump contour. 

Moreover the polynomials $P_{N,N}^{\mathrm{c}}$ enjoy bounds such as those in \eqref{eq:simple_bound_P_NN}, which follow by the same recurrence argument as in \Cref{subs:preliminaries}, using \eqref{eq:L^2_norm_crit_rescaled}, \eqref{eq:L^2_norm_crit_rescaled_asympt} and the bound
\[
    -\theta \frac{\diff}{\diff \theta} \log\!\left(e^{\zeta\theta-|\theta|}\right)
    =|\theta|-\zeta\theta\ge (1-|\zeta|)|\theta|.
\]

\medskip

The above estimates are sufficient to establish the following theorem.

\begin{theorem}\label{thm: inner product for xi_crit}
Fix $\zeta \in (-1,1)$ and $\xi \in (0,1-\zeta) \setminus\{ \frac{1-\zeta}{2} \}$. Then, as $N\to\infty$, we have
\begin{equation} \label{eq: inner product for xi_crit}
    \left\langle e^{\xi\theta}\middle| P_{N-1}^{\mathrm{c}}(\theta) \right\rangle_\zeta^{\mathrm{c}}
    =
    \mathcal{A}(\xi) (N-1)!
    \left[ \frac{\pi}{2}
    \frac{ \sin \left( \frac{\pi \xi}{2 } \right)}{ \cos \left( \frac{\pi \zeta}{2} \right) \cos \left( \frac{\pi (\zeta+ \xi)}{2} \right) } \right]^{N-1}
    \left(1+O(N^{-1})\right),
\end{equation}
where $\mathcal{A}(\xi)$ was defined in \eqref{eq:mathcal_A_crit}.
\end{theorem}

The proof of \Cref{thm: inner product for xi_crit} can be produced adapting that of \Cref{thm: inner product for xi}, which is described in \Cref{subs:proof_xi_second_interval_dis}, \Cref{subs:proof_xi_first_interval_dis}. In the region $\xi \in (\frac{1-\zeta}{2},1-\zeta)$ it consists in a Laplace method asymptotic approximation where the relevant estimate is given by \eqref{eq:Y11_crit}. In the region $\xi \in (0,\frac{1-\zeta}{2})$, the asymptotic analysis consists in a saddle point method where, rather than estimating the polynomial $P_{N,N}^{\mathrm{c}}$ we use the estimate \eqref{eq:Y12_crit} of its Cauchy transform. We leave the details to the reader.

Finally, combining \Cref{thm: inner product for xi_crit} with the asymptotics of the rescaled squared norms $\mathsf{h}_{N,N}^{\mathrm{c}}$ from \eqref{eq:L^2_norm_crit_rescaled_asympt}, \eqref{eq:L^2_norm_crit_rescaled} and the expression \eqref{eq:generating_func_crit_exact} proves \Cref{thm: asympt_h_N_critical}.

\section{Asymptotics in the antiferroelectric phase} \label{sect: asymptotics af}

We move on to the antiferroelectric phase; correspondingly, the goal of this section is to compute the asymptotic expansion of the moment generating function $h_N(z)$ for choices of vertex weights
\begin{equation}
    a= \sinh(\eta -\lambda),
    \qquad
    b = \sinh(\eta+\lambda),
    \qquad
    c= \sinh(2\eta)
    \qquad
    \text{for } \eta > 0, |\lambda| < \eta.
\end{equation}
Under these choices we have $\Delta=-\cosh(2\eta)$. As the analysis in the antiferroelectric phase is not exactly identical to that in \Cref{sect: asymptotics in the disordered phase}, we will follow the organisation of that section and detail the main results, though we continue to streamline arguments where appropriate.

The following is the main result of this section.

    \begin{theorem}\label{thm:h_N_asympt_af}
Fix $\eta>0$ and $|\lambda|<\eta$, and let
\[
    q=e^{-\pi^2/(2\eta)},
    \qquad
    \Omega=\frac{\pi}{2}\left(1+\frac{\lambda}{\eta}\right).
\]
All theta functions below have nome $q$.
Let
\[
    \xi\in(0,\eta-\lambda)
    \setminus\left\{\frac{\eta-\lambda}{2}\right\},
\]
and recall $\gamma(\xi)$ from \eqref{eq:gamma_xi_af}.
Then, as $N\to\infty$,
\begin{equation}\label{eq:generatingfunc_af}
    h_N(\gamma(\xi))
    =
    \mathcal B_N^{\mathrm{af}}(\xi)
    F_{\mathrm{af}}(\xi)^{N-1}
    \left(1+O(N^{-1})\right),
\end{equation}
locally uniformly in $\xi$, where
\begin{equation}\label{eq:F_af}
    F_{\mathrm{af}}(\xi)
    =
    \frac{2\eta}{\pi}
    \frac{
        \sinh(\eta+\lambda+\xi)\,
        \vartheta_2\!\left(\frac{\pi\lambda}{2\eta}\right)
        \vartheta_1\!\left(\frac{\pi\xi}{2\eta}\right)
    }{
        \sinh(\eta+\lambda)\,\sinh\xi\,
        \vartheta_1'(0)\,
        \vartheta_2\!\left(
            \frac{\pi(\lambda+\xi)}{2\eta}
        \right)
    },
\end{equation}
and
\begin{equation}\label{eq:B_af}
\begin{aligned}
    \mathcal B_N^{\mathrm{af}}(\xi)
    &=
    \frac{2\vartheta_1(\Omega)}
         {\pi\vartheta_1'(0)}
    \mathcal A_{N-1}^{\mathrm{af}}(\xi)
    \frac{\vartheta_4((N-1)\Omega)}
         {\vartheta_4(N\Omega)}
    \frac{
        \sinh(\eta-\lambda-\xi)\,
        \sinh(\eta+\lambda+\xi)
    }{
        \sinh(\eta-\lambda)\,
        \sinh(\eta+\lambda)
    }.
\end{aligned}
\end{equation}
Here $\mathcal A_{N-1}^{\mathrm{af}}(\xi)$ is given by
\eqref{eq:mathcal_A_af} with $N$ replaced by $N-1$.
\end{theorem}

\begin{remark}
    Computing $\frac{1}{N}\partial_\xi \log h_N (\gamma(\xi))$, one obtains the same expression as in \cite[Equation 3.16]{ColomoPronkoZinnJustin2010}.
\end{remark}

\subsection{Proof outline of \Cref{thm:h_N_asympt_af}}

\begin{definition}
    Fix parameters $\eta, \lambda$ such that $\eta > 0$ and $|\lambda| < \eta$. For $\theta \in \mathbb{Z},$ define the density 
    \begin{equation} \label{eq:measure_af}
        m^{\mathrm{af}}(\theta) = e^{- 2\eta |\theta|}
    \end{equation}
    and introduce the scalar product 
    \begin{equation} \label{eq:scalar_prod_af}
        \langle f(\theta) | g(\theta)\rangle_\lambda = \sum_{\theta \in \mathbb{ Z}} f(\theta) g(\theta)  m^{\mathrm{af}}(\theta) e^{2 \lambda \theta}.
    \end{equation}
    Introduce also the family $\{P_k (\theta) \}_{k \ge 0}$ of monic polynomials orthogonal on $\mathbb{Z}$ with respect to the density $ m^{\mathrm{af}}(\theta) e^{2 \lambda \theta}$. Their squared $L^2$ norms are denoted by 
    \begin{equation}
        \mathsf{h}_N(\lambda) = \langle P_N(\theta)|P_N(\theta) \rangle_\lambda.
    \end{equation}
\end{definition}

In particular, in the antiferroelectric phase, one considers orthogonal polynomials with respect to a discrete measure rather than a continuous one. Now we state a proposition analogous to \Cref{prop:generating_func_dis_exact} and \Cref{prop:generating_func_crit_exact}. The proof is similar to that for \Cref{prop:generating_func_dis_exact} and is only sketched.

\begin{proposition} \label{prop:generating_func_af_exact}
    Fix parameters $\eta > 0$ and $|\lambda| < \eta$. Define  
    \begin{equation} \label{eq:gamma_xi_af}
        \gamma(\xi) = \frac{\sinh(\eta - \lambda) \sinh(\eta + \lambda+\xi)}{\sinh(\eta + \lambda) \sinh(\eta - \lambda-\xi)}, \qquad \text{ for } \xi \in (-\eta-\lambda, \eta - \lambda). 
    \end{equation}
    For $\xi \in (0, \eta -\lambda)$, we have
    \begin{equation}
        h_N(\gamma(\xi)) = \frac{\sinh(\eta - \lambda -\xi)}{\sinh(\eta-\lambda)} \frac{(N-1)!}{(2\sinh(\xi))^{N-1}} \left(\frac{\sinh(\eta+\lambda+\xi)}{\sinh(\eta+\lambda)}\right)^N \frac{\langle e^{2\xi \theta}| P_{N-1} (\theta) \rangle_\lambda}{\mathsf{h}_{N-1}(\lambda)}.
    \end{equation}
\end{proposition}

\begin{proof}
    Recall the expression
    \[
    Z_N(\lambda; \xi) = Z_N(\lambda) \left(\frac{a(\lambda+ \xi)}{a(\lambda)} \right)^{N-1} h_N(\gamma(\xi))
    \]
    from \eqref{eq:expansion_partition_func_dis_first_row}. In the antiferroelectric case, one has 
    \begin{equation} \label{eq:varphi_af}
        \varphi(x) = \frac{\sinh(2 \eta)}{ \sinh(x+\eta) \sinh(\eta - x) } = 2\sum_{\theta \in \mathbb{Z}} e^{2x\theta} e^{-2 \eta |\theta|}, 
    \end{equation}
    and, analogous to \eqref{eq:partition_function_semi_hom_dis}, one has 
    \begin{equation} \label{eq:partition_function_semi_hom_crit}
        Z_N(\lambda;\xi)  
        =
        \frac{a(\lambda+\xi)^{N} \, b(\lambda+\xi)^{N} [a(\lambda) b(\lambda)]^{N(N-1)}}{\sinh(\xi)^{N-1}}
        \frac{\det\left[\Phi_N(\lambda;\xi)\right]}
        {\displaystyle\prod_{i=0}^{N-2} i! \prod_{j=0}^{N-1} j!} ,
    \end{equation}
    where
    \begin{equation} \label{eq:matrix_Phi_af}
        \Phi_N(\lambda;\xi) =
        \begin{bmatrix}
            \left(\varphi^{(i+j-2)}(\lambda)\right)_{i=1\ldots N-1,\, j=1\ldots N} \\[8pt]
            \left(\varphi^{(j-1)}(\lambda+\xi)\right)_{j=1\ldots N}
        \end{bmatrix}
        = 
        \begin{bmatrix}
            \left( 2^{i+j-1}\langle \theta^{i-1} | \theta^{j-1} \rangle_{\lambda}
            \right)_{i=1\ldots N-1,\; j=1\ldots N} \\[10pt]
            \left( 2^j\langle e^{2\theta \xi} | \theta^{j-1} \rangle_{\lambda} \right)_{j=1\ldots N}
        \end{bmatrix}.
    \end{equation}
    One has 
    \begin{equation}
        \frac{\det \Phi_N (\lambda; \xi)}{\det \Phi_N(\lambda)} = \frac{2^{-N+1}}{\mathsf{h}_{N-1}(\lambda)}\langle e^{2\xi\theta}| P_{N-1}(\theta)\rangle_\lambda,
    \end{equation}
    and it is easy to see that the statement of the proposition holds.
\end{proof}

As usual, we will need to introduce rescaled polynomials, whose asymptotics were studied in \cite{bleher2010exact}. These are given by 
\begin{equation}
    P_{n,N} (x) = \left(\frac{2\eta}{N} \right)^n P_n \left(\frac{N}{2\eta}x \right).
\end{equation}

We also consider the rescaled parameter 
\begin{equation}
    \zeta = \frac{\lambda}{\eta} \in (-1,1)
\end{equation}
and the weight 
\begin{equation}
    w_N(x) = e ^{-N V(x)},
\end{equation}
where 
\begin{equation}
    V(x) = |x| -\zeta x.
\end{equation}

Denote by 
\begin{equation}
    L_N = \left\{x = \frac{2\eta k }{N}: k \in \mathbb{Z} \right\}.
\end{equation}

With this rescaling, the polynomials $P_{n,N}$ are monic and orthogonal on $L_N$ with respect to the measure $w_N(x)$.

In this case, we again denote by $\rho$ the density of the equilibrium measure associated with the potential $V$; this measure has support $[\alpha, \beta]$, and
\begin{equation}
    \begin{cases}
        \rho(x) = \frac{1}{2\eta} & \text{for } x \in [\alpha', \beta'] \\
        0<\rho(x) < \frac{1}{2\eta} & \text{for } x \in (\alpha,\alpha') \cup (\beta', \beta),
    \end{cases}
\end{equation}
with $\alpha < \alpha'<0< \beta'<\beta$. Also let $\omega$, $g$ denote the resolvent and the $g$-function associated with $V$ respectively. 

As in the case of \Cref{sect: asymptotics in the disordered phase}, all quantities are explicit and were first established in \cite{zinn2000six}. To report their explicit forms, we remind the reader of the Jacobi theta functions, 
\begin{equation}
\label{eq:theta-functions}
\begin{aligned}
\vartheta_1(z)
  &= 2 \sum_{n=0}^{\infty} (-1)^n q^{\left(n+\frac12\right)^2}
     \sin\bigl((2n+1)z\bigr), \\
\vartheta_2(z)
  &= 2 \sum_{n=0}^{\infty} q^{\left(n+\frac12\right)^2}
     \cos\bigl((2n+1)z\bigr), \\
\vartheta_3(z)
  &= 1 + 2 \sum_{n=1}^{\infty} q^{n^2} \cos(2nz), \\
\vartheta_4(z)
  &= 1 + 2 \sum_{n=1}^{\infty} (-1)^n q^{n^2} \cos(2nz),
\end{aligned}
\end{equation}
where $q$ is the elliptic nome, with 
\[
q = e^{-\frac{\pi^2}{2\eta}}.
\]
Several important properties of these functions are recorded in \cite[Appendix E]{bleher2010exact}. The explicit formulas for the endpoints of the support of the equilibrium measure are
\begin{equation}\label{eq:endpoints_af}
\begin{aligned}
\alpha
&= -\pi\frac{\vartheta_1'(\Omega/2)}{\vartheta_1(\Omega/2)},
&\qquad
\alpha'
&= -\pi\frac{\vartheta_4'(\Omega/2)}{\vartheta_4(\Omega/2)}, \\
\beta'
&= -\pi\frac{\vartheta_3'(\Omega/2)}{\vartheta_3(\Omega/2)},
&\qquad
\beta
&= -\pi\frac{\vartheta_2'(\Omega/2)}{\vartheta_2(\Omega/2)}.
\end{aligned}
\end{equation}
Also, the resolvent has a slightly different expression to \eqref{eq:closedform_resolvent}, namely,
\begin{equation}
    \omega(z) = \int_z ^ \infty \frac{\diff z'}{\sqrt{(z'-\alpha)(z'-\alpha') (z'-\beta')(z'-\beta)}},
\end{equation}
and an explicit computation shows 
\begin{equation}\label{eq:resolvent_derivative_af}
\omega'(x)
= -\frac{1}{\sqrt{(x-\alpha)(x-\alpha')(x-\beta')(x-\beta)}} <0,
\qquad \text{for } x > \beta.
\end{equation}
One has 
\begin{equation}
    \omega(\beta+) = \frac{1-\zeta}{2},\qquad \omega(+\infty) =0.
\end{equation}
So the resolvent restricted to the half-line $(\beta, +\infty)$ 
\begin{equation}
    \omega: (\beta, +\infty) \to \left(0, \frac{1-\zeta}{2} \right)
\end{equation}
is invertible, and its inverse is
\begin{equation}\label{eq:inverse_resolvent_af}
\omega^{-1}(y)
=
\frac{\pi}{2}
\left[
\frac{\vartheta_1'\!\left(\frac{\pi y}{2}\right)}
     {\vartheta_1\!\left(\frac{\pi y}{2}\right)}
-
\frac{\vartheta_1'\!\left(\frac{\pi}{2}(y+1+\zeta)\right)}
     {\vartheta_1\!\left(\frac{\pi}{2}(y+1+\zeta)\right)}
\right],
\qquad
0<y<\frac{1-\zeta}{2}.
\end{equation}
This formula was first given in \cite{ColomoPronkoZinnJustin2010} (up to a rescaling).

The Euler-Lagrange variational conditions for the constrained equilibrium measure are
\begin{equation}\label{eq:EL_relation_af}
    g_{+}(x) + g_{-}(x) - V(x)
    \begin{cases}
        = l & \text{for } x\in [\alpha,\alpha']\cup[\beta',\beta],\\
        \ge l & \text{for } x\in (\alpha',\beta'),
    \end{cases}
\end{equation}
and 
\begin{equation}\label{eq:EL_inequality_af}
    g_{+}(x) + g_{-}(x) - V(x) < l \quad \text{for } x\notin [\alpha,\beta],
\end{equation}
where $g$ is the $g$-function as usual.

The Lagrange multiplier may be identified by means of the following explicit formula
\begin{equation} \label{eq:lagrange_multiplier_af}
    e^{l/2} = \frac{\pi \vartheta_1'(0)}{2 e \vartheta_1(\frac{\pi(1+ \zeta)}{2})}.
\end{equation}

The Cauchy transform of the rescaled polynomials is given by 
\begin{equation}
    C_N (z) = \frac{1}{2\pi i}
    \sum_{x \in L_N} \frac{P_{N,N}(x)\,w_N(x)}{z-x},
    \qquad z\in\mathbb C\setminus L_N.
\end{equation}

The asymptotics of $P_{N,N}$ and $C_N$ were obtained in \cite{bleher2010exact}, and are as follows
\begin{equation}\label{eq:P_NN_asymptotics_af}
\begin{aligned}
P_{N,N}(z)
&=e^{Ng(z)}
\left[
\frac{\Upsilon^{\mathrm{af}}(z)+\Upsilon^{\mathrm{af}}(z)^{-1}}{2}
\frac{\vartheta_3(0)}{\vartheta_4(N\Omega)}
\frac{\vartheta_3\!\left(\widetilde u(z)+(N+\tfrac12)\Omega\right)}
     {\vartheta_4\!\left(\widetilde u(z)+\tfrac{\Omega}{2}\right)}
\right] (1+ O(N^{-1})),\\[6pt]
\end{aligned}
\end{equation}
for $z \in \mathbb{C} \setminus [\alpha, \beta]$ locally uniformly, and 
\begin{equation}\label{eq:C_N_asymptotics_af}
\begin{aligned}
C_N(z)
&=\frac{N}{2\eta i}\,e^{N(l-g(z))}
\left[
\frac{\Upsilon^{\mathrm{af}}(z)-\Upsilon^{\mathrm{af}}(z)^{-1}}{2}
\frac{\vartheta_3(0)}{\vartheta_4(N\Omega)}
\frac{\vartheta_3\!\left(\widetilde u(z)-(N+\tfrac12)\Omega\right)}
     {\vartheta_4\!\left(\widetilde u(z)-\tfrac{\Omega}{2}\right)}
\right] (1+O(N^{-1})),
\end{aligned}
\end{equation}
locally uniformly for $z \in \mathbb{C} \setminus \mathbb{R}$. The functions and formulas used above are as follows
\begin{equation}
\begin{aligned}
\widetilde u(z)
&=\frac{\pi}{2}\int_\beta^z
\frac{\diff s}{\sqrt{(s-\alpha)(s-\alpha')(s-\beta')(s-\beta)}},\\[4pt]
\Upsilon^{\mathrm{af}}(z)
&=\left[
\frac{(z-\alpha)(z-\beta')}
     {(z-\alpha')(z-\beta)}
\right]^{1/4},
\qquad \Upsilon(\infty)=1, \\[4pt]
&\Omega = \frac{\pi}{2} (1+\zeta).
\end{aligned}
\end{equation}
Finally the asymptotic formula for $\mathsf{h}_{N-1}$ is recorded in \cite[Proposition 14.2]{bleher2010exact}, namely
\begin{equation} \label{eq:L^2_asympt_af}
    \frac{\mathsf{h}_{N-1}(\lambda)}{\left[(N-1)!\right]^2} = \left[ \frac{\pi \vartheta_1'(0)}{4\eta \vartheta_1 (\Omega) } \right]^{2N-1} \frac{\vartheta_4(N\Omega)}{\vartheta_4((N-1)\Omega)} [1+ O(N^{-2})].
\end{equation}

\medskip

With these formulas in hand, one can state a theorem analogous to \Cref{thm: inner product for xi,thm: inner product for xi_crit}. As before, we have to introduce some notation before stating the result. 

Let 
\begin{equation} \label{eq:saddle_af}
    x_* = 
    \begin{cases}
        \omega^{-1}(\frac{\xi}\eta), & 0< \xi< \frac{\eta-\lambda}{2} \\
        \omega^{-1}(\frac{\eta-\lambda-\xi}\eta), & \frac{\eta-\lambda}{2}< \xi< \eta-\lambda
    \end{cases}
\end{equation}
and
\begin{equation}\label{eq:mathcal_A_af}
\mathcal{A}_N^{\mathrm{af}}(\xi)
=
\begin{cases}
\displaystyle
\frac{\Upsilon^{\mathrm{af}}(x_*)-
      \Upsilon^{\mathrm{af}}(x_*)^{-1}}
     {2\sqrt{|g''(x_*)|}}
\frac{\vartheta_3(0)}{\vartheta_4(N\Omega)}
\frac{\vartheta_3\!\left(\widetilde u(x_*)-(N+\tfrac12)\Omega\right)}
     {\vartheta_4\!\left(\widetilde u(x_*)-\tfrac{\Omega}{2}\right)},
& \displaystyle 0<\xi<\frac{\eta-\lambda}{2},
\\[12pt]
\displaystyle
\frac{\Upsilon^{\mathrm{af}}(x_*)+
      \Upsilon^{\mathrm{af}}(x_*)^{-1}}
     {2\sqrt{|g''(x_*)|}}
\frac{\vartheta_3(0)}{\vartheta_4(N\Omega)}
\frac{\vartheta_3\!\left(\widetilde u(x_*)+(N+\tfrac12)\Omega\right)}
     {\vartheta_4\!\left(\widetilde u(x_*)+\tfrac{\Omega}{2}\right)},
& \displaystyle \frac{\eta-\lambda}{2}<\xi<\eta-\lambda.
\end{cases}
\end{equation}

\begin{theorem}\label{thm:inner product for xi_af}
Fix $\eta>0$ and $|\lambda|<\eta$.
For fixed
$\xi\in(0,\eta-\lambda)
\setminus\{\frac{\eta-\lambda}{2}\}$,
as $N\to\infty$, we have
\begin{equation}\label{eq:inner_product_af}
    \left\langle e^{2\xi\theta}
        \middle| P_{N-1}(\theta)\right\rangle_\lambda
    =
    \frac{\mathcal A^{\mathrm{af}}_{N-1}(\xi)}{2\eta}
    (N-1)!
    \left[
        \frac{\pi}{4\eta}
        \frac{
            \vartheta_1'(0)\,
            \vartheta_1\!\left(\frac{\pi\xi}{2\eta}\right)
        }{
            \vartheta_2\!\left(\frac{\pi\lambda}{2\eta}\right)
            \vartheta_2\!\left(
                \frac{\pi(\lambda+\xi)}{2\eta}
            \right)
        }
    \right]^{N-1}
    \left(1+O(N^{-1})\right).
\end{equation}
Here $\mathcal A^{\mathrm{af}}_{N-1}$ is defined by
\eqref{eq:mathcal_A_af} with $N$ replaced by $N-1$.
\end{theorem}

\begin{proof}
    We provide a sketch of the proof. For any $\xi\in(0,\eta-\lambda) \setminus\{\frac{\eta-\lambda}{2}\}$ we know 
    \[
    \langle e^{2\xi \theta}| P_{N}(\theta)\rangle_\lambda = \sum_{x \in L_N} e^{Nx \mu}P_{N,N}(x)e^{-NV(x)}\left[\frac{N}{2\eta}\right]^N,
    \]
    where here, as in \Cref{sect: asymptotics in the disordered phase}, $\mu = \frac{\xi}\eta$. 

    Suppose first that $\mu \in (0, \frac{1-\zeta}{2})$.
    Choose $s_N\in L_N+\eta/N$ with $|s_N-x_*|\le\eta/N$. By the residue theorem we can write
    \[
        \sum_{\substack{x\in L_N\\ x<s_N}} e^{N\mu x}P_{N,N}(x)w_N(x)
        =\int_{s_N-i\infty}^{s_N+i\infty} e^{N\mu z}C_N(z)\,\diff z.
    \]
    By Cauchy--Schwarz and \eqref{eq:L^2_asympt_af}, the sum over $x>s_N$ is of order $O(\sqrt N\,e^{N[\mu x_*+(l-V(x_*))/2]})$, that tis exponentially smaller than the saddle point contribution by \eqref{eq:EL_inequality_af}. Since on our contour 
    \[
        |\sin(\pi Nz/(2\eta))|\ge 1,
    \]
    the same inequality shows that the pole removal in \cite[(5.1)--(5.3), (5.18)]{bleher2010exact} gives an exponentially small relative correction to \eqref{eq:C_N_asymptotics_af} near $x_*$. The saddle point analysis then proceeds as in the proof of \Cref{prop:opening_lenses}. We omit the details and obtain
    \begin{equation} \label{eq:sum_af}
        \begin{aligned}
         &\sum_{x \in L_N} e^{Nx \mu}P_{N,N}(x)e^{-NV(x)}\left[\frac{N}{2\eta}\right]^N 
         \\
        &= \left[\frac{N}{2\eta}\right]^{N+1} \sqrt\frac{2\pi}{N}e^{N(\mu x_*+l-g(x_*))}
    \left[\mathcal{A}_N^{\mathrm{af}}(\xi) \right] (1+O(N^{-1})),
    \end{aligned}
    \end{equation}
    where $x_*$ is as in \eqref{eq:saddle_af}. We can then simplify the expression for $\mu x_* + l -g(x_*)$. To do this, we differentiate in $\mu$, yielding 
    \[
    x_*(\mu) + \mu x_*'(\mu) - \mu x_*'(\mu) = x_*(\mu) = \omega^{-1}(\mu).
    \]
    Using the explicit form of $\omega^{-1}$ given by \eqref{eq:inverse_resolvent_af}, one obtains
    \begin{align*}
        \mu x_*+l-g(x_*) &=
        \int \omega^{-1}(\mu) \, \diff \mu \\
        &= \log\left[\vartheta_1\left(\frac{\mu\pi}2 \right) \right] - \log \left[\vartheta_1\left(\frac{(1+\mu+\zeta)\pi}2 \right)\right] +C.
    \end{align*}
    To evaluate $C$, let us take a limit as $\mu \to \frac{1-\zeta}2$. We obtain
    \[
    \mu x_*(\mu) +l - g(x_*) \to \beta \left(\frac{1-\zeta}2\right) +l - g(\beta) = \frac{l}2,
    \]
    where we use \eqref{eq:EL_relation_af}, namely
    \[
    2g(\beta ) -V(\beta) = l,
    \]
    while 
    \[
     \log\left[\vartheta_1\left(\frac{\mu\pi}2 \right) \right] - \log \left[\vartheta_1\left(\frac{(1+\mu+\zeta)\pi}2 \right)\right] +C \xrightarrow[\mu \to (1-\zeta)/2]{} C,
    \]
    using the periodicity and symmetry of $\vartheta_1$. This shows that $C = l/2$ and using \eqref{eq:lagrange_multiplier_af}, one obtains 
    \[
    e^{N(\mu x_* +l - g(x_*))} = \left[\frac{\vartheta_1\left(\frac{\mu\pi}2 \right)}{\vartheta_2\left( \frac{(\mu+ \zeta)\pi}{2}\right)} \frac{\pi \vartheta_1'(0)}{2e \vartheta_2 (\frac{\pi\zeta}{2})} \right]^N.
    \]
    Applying Stirling's formula to \eqref{eq:sum_af} and using the above expression for $e^{N(\mu x_* +l - g(x_*))}$ yields the result of the theorem.
    
    Let us now turn our attention to the case where $\mu \in (\frac{1-\zeta}2, 1-\zeta)$. As in \Cref{sect: asymptotics in the disordered phase}, we obtain the following asymptotic estimate   
    \[
         \sum_{x \in L_N} e^{Nx \mu}P_{N,N}(x)e^{-NV(x)}\left[\frac{N}{2\eta}\right]^N \!=\! \left[\frac{N}{2\eta}\right]^{N+1} \sqrt\frac{2\pi}{N}e^{N(\mu x_*+g(x_*)-V(x_*))}
    \left[\mathcal{A}_N^{\mathrm{af}}(\xi) \right] (1+O(N^{-1})).
    \]
    Taking the derivative of $\mu x_* +g(x_*) -V(x_*)$ with respect to $\mu$ yields $x_*(\mu)$. A similar argument as in the preceding case gives the result of the theorem.
\end{proof}

Combining \Cref{thm:inner product for xi_af,prop:generating_func_af_exact} with \eqref{eq:L^2_asympt_af} proves \Cref{thm:h_N_asympt_af}.

\newcommand{\etalchar}[1]{$^{#1}$}

\end{document}